\documentclass[11pt]{article}
\usepackage[T1]{fontenc}
\usepackage{lmodern}
\usepackage[utf8]{inputenc}
\usepackage{amsmath,amssymb,amsthm,mathtools}
\usepackage{graphicx,enumerate,cite}
\usepackage{microtype,needspace}
\usepackage{xcolor}
\usepackage[colorlinks=true,linkcolor=blue!45!black,citecolor=blue!45!black,urlcolor=blue!45!black]{hyperref}
\numberwithin{equation}{section}
\usepackage{amsfonts,mathrsfs,etoolbox}
\input{ursfs.fd}
\DeclareFontShape{U}{rsfs}{m}{n}{<-6.5> rsfs5 <6.5-8> rsfs7 <8-> rsfs10}{}

\theoremstyle{plain}
\newtheorem{thm}{Theorem}[section]
\newtheorem{pro}{Proposition}[section]
\newtheorem{cor}[thm]{Corollary}
\newtheorem{lem}[thm]{Lemma}
\theoremstyle{definition}

\newtheorem{Remark}{Remark}[section]

\patchcmd{\paragraph}{\bfseries}{\mdseries\itshape}{}{}

\newcommand{\A}{\mathcal{A}}

\numberwithin{figure}{section}
\allowdisplaybreaks[4]
\hypersetup{
  bookmarksdepth=subsection,
  pdftitle={Scattering and soliton resolution for the L²-critical gKdV equation below and near the ground-state mass},
  pdfauthor={Jun Wang},
  pdfsubject={Scattering, threshold rigidity and one-soliton resolution for real L² data},
  pdfkeywords={Critical gKdV, soliton resolution, scattering, blowup, Airy estimates}}

\makeatletter
\newcommand{\statementspace}{\if@nobreak\else\Needspace{3\baselineskip}\fi}
\makeatother
\BeforeBeginEnvironment{thm}{\statementspace}
\BeforeBeginEnvironment{pro}{\statementspace}
\BeforeBeginEnvironment{lem}{\statementspace}

\BeforeBeginEnvironment{cor}{\statementspace}

\newcommand{\R}{\mathbb R}
\newcommand{\B}{\mathcal B}
\newcommand{\F}{\mathcal F}
\newcommand{\N}{\mathcal N}
\newcommand{\dd}{\,\mathrm d}
\newcommand{\tr}{^{\mathsf T}}
\newcommand{\mat}[1]{\begin{pmatrix}#1\end{pmatrix}}
\newcommand{\sym}{\operatorname{adj}}
\newcommand{\pos}{\succeq_{\mathrm{coef}}}

\begin{document}
\title{Scattering and soliton resolution for the \(L^2\)-critical\\
gKdV equation below and near the ground-state mass}
\author{Jun Wang}
\date{}
\maketitle

\begin{abstract}
We consider the focusing \(L^2\)-critical generalized Korteweg--de Vries (gKdV) equation
\[
 u_t+(u_{xx}+u^5)_x=0,\qquad u(0,x)=u_0(x),\qquad x\in\R .
\]
We classify the dynamics of real-valued \(L^2\) solutions \(u(t)\) with
\(\|u_0\|_{L^2}^2\le\|Q\|_{L^2}^2+\delta_0\), where \(\delta_0>0\)
is a small constant and \(Q\) is the positive ground state satisfying \(Q''+Q^5=Q\).
In each time direction, every such solution either scatters or
resolves into a single soliton and a free Airy wave.
A key step is to prove scattering in both time directions below
the ground-state mass. By transforming the nonlinear energy into
a quadratic form, we obtain a nonnegative energy density. We use
this density to construct a nonlinear interaction functional that
compares the cumulative distributions of mass and energy.
A localized monotonicity formula for this functional, together
with exterior Airy estimates, rules out the persistent mass
concentration that would arise if scattering failed.
Using this scattering result, we show that every solution at the
ground-state mass scatters in at least one time direction unless
it is a solitary wave. For initial data of slightly larger mass,
compactness and rigidity imply that the solution stays close to
the soliton orbit near any endpoint where scattering fails.
In the soliton frame, we derive a new weighted spacetime \(L^2\)
estimate for the remainder and its spatial derivative. Combined with
Airy smoothing, this estimate shows that the remainder approaches
a single free Airy wave in \(L^2\).


\end{abstract}

\clearpage
\begingroup
\small
\setlength{\baselineskip}{11.2pt}
\setcounter{tocdepth}{2}
\hypersetup{linkcolor=black}
\tableofcontents
\endgroup
\clearpage
\setlength{\abovedisplayskip}{9pt plus 2pt minus 4pt}
\setlength{\belowdisplayskip}{9pt plus 2pt minus 4pt}
\section{Introduction}\label{intro}
We study the focusing \(L^2\)-critical generalized
Korteweg--de Vries (gKdV) equation
\begin{equation}
 u_t+(u_{xx}+u^5)_x=0,\qquad
 (t,x)\in I\times\R,\qquad u(0,x)=u_0(x).
 \label{eq:pde}
\end{equation}
Here \(u(t)\) is real valued and \(I\) is its maximal lifespan.
The mass and energy are given by
\[
 M(u)=\int_{\R}u^2\dd x,\qquad
 \mathcal E(u)=\frac12\int_{\R}u_x^2\dd x-\frac16\int_{\R}u^6\dd x .
\]
The flow conserves \(M\) for \(L^2\) data and \(\mathcal E\) for \(H^1\) data.
Throughout, \(\|f\|_p=\|f\|_{L^p(\R)}\) for \(1\le p\le\infty\).

Our main result classifies all real \(L^2\) solutions \(u(t)\) with
\(M(u_0)\le M(Q)+\delta_0\). Here \(Q\) is the positive ground state solution of \(Q''+Q^5=Q\), and \(\delta_0>0\) is a small constant.
In each time direction, \(u(t)\) either scatters or resolves into
a single soliton and free radiation. Below \(M(Q)\), every
\(L^2\) solution is global and scatters in both time directions
(Theorem~\ref{thm:main}). This settles the focusing scattering conjecture
formulated by Tao \cite{Tao}, Killip et al.~\cite{KKSV}, and Dodson
and Gavrus \cite{DG}.
We also prove that every solution on the exit branch of the
classification of Martel, Merle and Rapha\"el \cite{Acta} scatters forward.

\subsection{Ground-state threshold, global existence and blowup}\label{sec:background}

Equation~\eqref{eq:pde} admits the traveling wave \(u(t,x)=Q(x-t)\),
where the ground state \(Q\) and its mass \(M_*\) are given by
\begin{equation}
 Q(x)=\frac{3^{1/4}}{\sqrt{\cosh(2x)}},\qquad
 M_*:=M(Q)=\frac{\sqrt3\,\pi}{2}.
 \label{eq:introQ}
\end{equation}
The mass \(M_*\) determines the sharp constant in the
Gagliardo--Nirenberg inequality \cite{Weinstein}. For every \(f\in H^1\),
\[
 \|f\|_6^6\le 3\left(\frac{M(f)}{M_*}\right)^2\|f_x\|_2^2 ,
\]
with equality for \(f=Q\). In terms of the energy, this reads
\begin{equation}
 2\mathcal E(f)\ge
 \left[1-\left(\frac{M(f)}{M_*}\right)^2\right]\|f_x\|_2^2 .
 \label{eq:introGN}
\end{equation}
For \(H^1\) data below \(M_*\), the conservation laws and
\eqref{eq:introGN} bound \(\|u_x(t)\|_2\) uniformly in time.
Together with the local theory \cite{KPV}, this bound ensures
global existence but leaves open the question of scattering.
For global existence at lower regularity, see \cite{FLP,Farah,MSWX}.

At mass \(M_*\), \eqref{eq:introGN} no longer controls the gradient.
Sufficient decay on the right still guarantees forward global
existence. More precisely, Martel and Merle
\cite{MMnon} proved that for \(u_0\in H^1\) with \(M(u_0)=M_*\),
\begin{equation}
 \sup_{R>0}R^3\int_R^\infty u_0^2(x)\dd x<\infty
 \quad\Longrightarrow\quad \sup I=\infty .
 \label{eq:introtail}
\end{equation}
Without this decay assumption, finite-time blowup can occur at the
same mass, so the mass threshold is sharp for global existence.
Martel, Merle and Rapha\"el \cite[Theorem~1.3]{MMR} constructed a
solution \(S(t)\) of mass \(M_*\) that blows up in finite time.
Up to symmetries, it is the unique \(H^1\) solution with these properties.
The map
\(t\mapsto S(t)\) is continuous from \((0,\infty)\) into \(H^1\).
As \(t\downarrow0\), the solution blows up with the asymptotics
(for constants \(c_0\in\R\) and \(C_*>0\))
\begin{equation}
 \left\|S(t)-t^{-1/2}Q\left(\frac{\,\cdot+1/t+c_0t\,}{t}\right)\right\|_2
       \longrightarrow0,\qquad
 \|S_x(t)\|_2\sim C_*/t\qquad(t\downarrow0).
 \label{eq:introS}
\end{equation}
For small \(t_0>0\), the reflected solution \(v(t,x)=S(t_0-t,-x)\)
blows up at \(t=t_0\). The mass of \(v(0)\) to the right of \(R\)
decays like \(R^{-2}\), too slowly to satisfy the \(O(R^{-3})\)
bound in \eqref{eq:introtail}. Indeed, the asymptotics of Combet
and Martel \cite{CM} imply that, as \(R\to\infty\),
\[
 \int_R^\infty v(0,x)^2\dd x
 =\int_{-\infty}^{-R}S(t_0,x)^2\dd x
 \sim\frac{\|Q\|_1^2}{8R^2}.
\]

For initial data with mass above \(M_*\), finite-time blowup can
occur even if the data decay rapidly on the right. Merle \cite{MerleKdV}
considered \(H^1\) data with negative energy and sufficiently small
excess mass. Under these assumptions, the solution blows up in
finite or infinite time.
Martel and Merle \cite{MMrate,MMblow} described the blowup profile
and proved finite-time blowup under the additional assumption
\(\int_R^\infty u_0^2\dd x=O(R^{-6})\).
For further results on mass concentration at blowup, including
below the energy regularity, see Pigott \cite{Pigott}.

For data close to \(Q\), the analysis of blowup led to a
classification of the forward dynamics. Building on the rigidity and instability
results of Martel and Merle \cite{MMLiou,MMInst}, Martel, Merle and
Rapha\"el \cite[Theorem~1.2]{Acta} established the blow-up/soliton/exit
trichotomy for small \(H^1\) perturbations of \(Q\) with sufficient
decay on the right. On the soliton branch, Martel, Merle, Nakanishi
and Rapha\"el \cite{MMNR} proved that the radiation scatters to a free
Airy wave. On the exit branch, solutions leave a fixed \(L^2\)
neighborhood of the soliton orbit. Whether they scatter forward
remained open. Martel, Merle and Rapha\"el
\cite[Theorem~1.4 and Corollary~1.5]{MMR} reduced this question
to proving that \(S(t)\) scatters as \(t\to+\infty\)
(see also \cite{MMRS}).

In this paper, we reduce the forward scattering of \(S(t)\)
to scattering below \(M_*\). Failure of scattering in this setting would yield
a nonzero solution whose mass remains concentrated in a moving
interval of fixed length. To rule out such persistent concentration,
we derive a localized monotonicity formula with a new interaction weight.
Using the scattering result below \(M_*\), we show that solitary
waves are the only solutions
of mass \(M_*\) that scatter in neither time direction. We then
use this rigidity result to classify the dynamics of general
\(L^2\) solutions with mass slightly above \(M_*\).

\subsection{Main results}\label{sec:results}

Let \(\A(t)=e^{-t\partial_x^3}\) denote the Airy group, with symbol \(e^{it\xi^3}\), and set
\(X(J)=L_x^5L_t^{10}(\R\times J)\), with norm
\[
 \|u\|_{X(J)}=\left(\int_\R\left(\int_J|u(t,x)|^{10}\dd t
 \right)^{1/2}\dd x\right)^{1/5}.
\]
For each real-valued \(u_0\in L^2\), the local theory of Kenig,
Ponce and Vega \cite{KPV} provides a unique strong
solution \(u(t)\) of \eqref{eq:pde}. On its lifespan \(I=(-T_-,T_+)\),
\[
 u\in C(I;L^2),\qquad
 \|u\|_{X(J)}<\infty\quad\text{for every compact interval }J\subset I.
\]
The solution conserves mass and depends continuously on \(u_0\).
If \(\|u\|_{X(I)}<\infty\) on the entire lifespan, then \(I=\R\)
and \(u(t)\) scatters in \(L^2\) in both time directions
\cite{KKSV}.

Equation~\eqref{eq:pde} is invariant under the scaling
\[
 u_\ell(t,x)=\ell^{1/2}u(\ell^3t,\ell x),\qquad \ell>0.
\]
This scaling preserves both the mass and the critical spacetime norm,
\[
 M(u_\ell)=M(u),\qquad
 \|u_\ell\|_{X(\ell^{-3}J)}=\|u\|_{X(J)}.
\]

The soliton profiles of \eqref{eq:pde} are obtained from \(Q\) by
scaling, translation and a possible change of sign. We write
\[
 Q_{\lambda,z}(x)=\lambda^{-1/2}Q\left(\frac{x-z}{\lambda}\right),
 \qquad
 \mathcal Q=\{\pm Q_{\lambda,z}:\lambda>0,\ z\in\R\}.
\]
We denote the \(L^2\) distance to the soliton orbit by
\[
 d(t)=\operatorname{dist}_{L^2}(u(t),\mathcal Q)
 =\inf_{P\in\mathcal Q}\|u(t)-P\|_2.
\]

\begin{thm}\label{thm:resolution}
There exists a constant \(\delta_0>0\) with the following
property. Let \(u(t)\) be the maximal solution of \eqref{eq:pde}
on \(I=(-T_-,T_+)\) with real-valued initial data \(u_0\in L^2\).
If \(M(u_0)\le M_*+\delta_0\), then exactly one of the following
alternatives holds forward in time.
\begin{enumerate}[\upshape(i)]
\item \emph{Scattering.} We have \(T_+=\infty\),
\(\|u\|_{X([0,\infty))}<\infty\) and
\(\|u(t)-\A(t)u_+\|_2\to0\) as \(t\to\infty\) for some \(u_+\in L^2\).
\item \emph{Soliton resolution.}
There are \(t_0\in I\), a fixed sign \(\iota\in\{-1,1\}\), continuous
parameters \(\lambda(t)>0,\ z(t)\in\R\) on \([t_0,T_+)\), and a unique
\(f_+\in L^2\) such that
\begin{equation}\label{eq:resolution}
 \lim_{t\uparrow T_+}
 \|u(t)-\iota Q_{\lambda(t),z(t)}-\A(t)f_+\|_2=0,\qquad
 \|f_+\|_2^2=M(u_0)-M_* .
\end{equation}
We may choose the parameters so that
\(\|u(t)-\iota Q_{\lambda(t),z(t)}\|_2=d(t)\) for \(t_0\le t<T_+\).
Moreover, \(u-\iota Q_{\lambda(t),z(t)}\in X([t_0,T_+))\), and
\begin{equation}\label{eq:resscales}
 \lambda(t)^3=
 \begin{cases}
 o(T_+-t) & \text{if }T_+<\infty,\\
 o(t) & \text{if }T_+=\infty .
 \end{cases}
\end{equation}
\end{enumerate}
The same conclusions hold backward in time, with possibly different
parameters and asymptotic states.
\end{thm}

\begin{Remark}\label{rem:energyspace}
Suppose \(u_0\in H^1\). In case~\textup{(i)} of
Theorem~\ref{thm:resolution}, \(u_+\in H^1\) and \(u(t)\) scatters in \(H^1\).
In case~\textup{(ii)}, Section~\ref{sec:resrad} establishes the asymptotic formula
\[
 \|u_x(t)\|_2^2
 =\frac{\|Q'\|_2^2}{\lambda(t)^2}+2\mathcal E(u_0)
  +o\bigl(1+\lambda(t)^{-2}\bigr)
 \qquad(t\uparrow T_+).
\]
If \(\|u_x(t)\|_2\) stays bounded on \([0,T_+)\), then \(T_+=\infty\),
\(f_+\in H^1\), and the convergence in \eqref{eq:resolution} holds in \(H^1\). The gradient norm tends to infinity precisely when \(\lambda(t)\to0\).
In this regime, which includes finite-time blowup by \eqref{eq:resscales},
\[
 \lambda(t)\|\partial_x(u(t)-\iota Q_{\lambda(t),z(t)})\|_2\to0,\qquad
 \lambda(t)\|u_x(t)\|_2\to\|Q'\|_2 .
\]
The same assertions hold backward in time.
\end{Remark}

Theorem~\ref{thm:resolution} and Remark~\ref{rem:energyspace} complete
the classification of the dynamics near the soliton by Martel,
Merle and Rapha\"el \cite[Theorem~1.2]{Acta}.
Indeed, if \(u_0\) is sufficiently close to \(Q\) in \(L^2\),
estimate~\eqref{eq:resreturn} keeps a solution in case~\textup{(ii)}
near the positive soliton orbit throughout its forward lifespan
(see Section~\ref{sec:resrad}). This precludes exit. Hence every
solution on the exit branch in the weighted \(H^1\) class \eqref{eq:class}
falls under case~\textup{(i)} and scatters forward in \(H^1\).

In case~\textup{(ii)}, the soliton carries the ground-state mass
\(M_*\), while the radiation carries the excess mass \(M(u_0)-M_*\).
If \(T_+<\infty\), then \(\lambda(t)\to0\) and the remainder
converges in \(L^2\) to \(u^*=\A(T_+)f_+\). For examples of different
blowup rates, see \cite{Exotic}. If \(T_+=\infty\), the remainder
approaches the free Airy wave \(\A(t)f_+\) in \(L^2\), while the
soliton may spread out indefinitely \cite{MPflatten}.

Whether \(T_+\) is finite or infinite, the mass of the remainder
in \(|x-z(t)|\le R\lambda(t)\) tends to zero as \(t\uparrow T_+\)
for every fixed \(R>0\) (see the argument leading to \eqref{eq:resquant}).
Consequently,
\[
 \lim_{R\to\infty}\lim_{t\uparrow T_+}
 \int_{|x-z(t)|\le R\lambda(t)}|u(t,x)|^2\dd x=M_* .
\]

The mass identity in \eqref{eq:resolution} rules out the soliton
alternative below \(M_*\). To prove Theorem~\ref{thm:resolution},
however, we need more than scattering for individual solutions.
For each \(0<M_0<M_*\), we need a bound on \(\|u\|_{X(J)}\)
that depends only on \(M_0\) whenever \(M(u_0)\le M_0\).
Tao \cite[Conjecture~1]{Tao} proposed such a bound for Schwartz
solutions, independent of the time interval. Killip, Kwon, Shao and Vi\c{s}an
\cite{KKSV} formulated the global conjecture for \(L^2\) data.
Our next theorem establishes this bound, which implies scattering in both time directions.

\begin{thm}[Uniform scattering below the ground-state mass]\label{thm:main}
Fix \(0<M_0<M_*\). For every real \(u_0\in L^2\) with
\(M(u_0)\le M_0\), the solution \(u(t)\) of \eqref{eq:pde} is global and satisfies
\begin{equation}
 \|u\|_{X(\R)}\le C(M_0).
 \label{eq:main}
\end{equation}
There exist \(u_\pm\in L^2\) such that
\(\|u(t)-\A(t)u_\pm\|_2\to0\) as \(t\to\pm\infty\).
If \(u_0\in H^1\), then \(u_\pm\in H^1\) and the convergence holds in \(H^1\).
\end{thm}

The constant \(C(M_0)\) in \eqref{eq:main} necessarily tends to infinity
as \(M_0\uparrow M_*\). Indeed, as \(\varepsilon\downarrow0\), the solutions
with initial data \((1-\varepsilon)Q\) converge on every fixed time interval
to the traveling wave \(Q(x-t)\), whose global critical norm is infinite
(see Remark~\ref{rem:post}).

Although the bound \eqref{eq:main} cannot extend to the threshold,
we can still use Theorem~\ref{thm:main} to characterize solutions
of mass \(M_*\) that scatter in neither time direction.

\begin{thm}[Dynamics at the ground-state mass]\label{thm:threshold}
Let \(u(t)\) be the maximal solution of \eqref{eq:pde} with
real-valued initial data \(u_0\in L^2\) satisfying \(M(u_0)=M_*\).
Then either \(u(t)\) is a solitary wave or it scatters in \(L^2\)
in at least one time direction. In the latter case, scattering
also holds in \(H^1\) if \(u_0\in H^1\).
\end{thm}

For \(t_0>0\), apply Theorem~\ref{thm:threshold} to \(S(t_0+t)\).
Since this solution blows up at \(t=-t_0\), it must scatter forward
in \(H^1\). Thus there exists \(S_+\in H^1\) such that for every \(t_0>0\),
\begin{equation}
 \|S(t)\|_{X([t_0,\infty))}<\infty
 \quad\text{and}\quad
 \lim_{t\to\infty}\|S(t)-\A(t)S_+\|_{H^1}=0 .
 \label{eq:Ssc}
\end{equation}
In Proposition~\ref{prop:exit}, we combine \eqref{eq:Ssc}
with the exit profile theorem of Martel, Merle and Rapha\"el
\cite[Theorem~1.4]{MMR} to obtain a uniform spacetime bound
after the first exit.

\subsection{Main ideas of the proofs}\label{sec:mechanism}

The proof of Theorem~\ref{thm:resolution} rests on the uniform
spacetime bound below \(M_*\) (Theorem~\ref{thm:main}) and rigidity
at \(M_*\) (Theorem~\ref{thm:threshold}). Together, these results
imply that if forward scattering fails, \(u(t)\) stays near
the soliton orbit as \(t\uparrow T_+\). We then show that
the remainder approaches a free Airy wave. The main difficulty
is to control its interaction with the soliton as the scale varies. The symmetry \(u(t,x)\mapsto u(-t,-x)\)
gives the backward result.

\paragraph{Scattering below \(M_*\).}
Suppose that the uniform bound \eqref{eq:main} fails.
Concentration compactness \cite{KM,Shao,KKSV} then produces
a minimal-mass counterexample \(v(t)\) whose orbit is precompact
in \(L^2\) modulo translation and scaling.

Our monotonicity argument requires finite energy, but \(L^2\)
compactness alone does not imply that \(v(t)\in H^1\).
We therefore combine the scale reduction of Dodson and Gavrus
\cite{DG} with a time average of the local mass identity to
extract an \(H^1\) profile. This profile generates a global
solution \(u(t)\) with the same mass and compactness property
as \(v(t)\) (Lemma~\ref{lem:sample}).

By \eqref{eq:introGN}, \(\mathcal E(u)>0\), so we may rescale
\(u(t)\) to satisfy \(2\mathcal E(u)=M(u)\).
Proposition~\ref{prop:scale} shows that nearly all the mass
remains in a moving interval of fixed length. More precisely,
we can choose a center \(x_c(t)\) so that for each \(0<\theta<1\)
there exists \(L>0\) with
\[
 \int_{x_c(t)-L}^{x_c(t)+L}|u(t,x)|^2\dd x
 \ge (1-\theta)M(u)\qquad\text{for all }t\in\R .
\]
To prove scattering, we must rule out this persistent concentration.

For the focusing mass-critical nonlinear Schr\"odinger equation
(NLS), Dodson \cite{DNLS} extended the radial scattering results
of \cite{KTV,KVZ} to general \(L^2\) data below the ground-state
mass. The proof excludes persistent concentration through an
interaction Morawetz estimate that uses Galilean invariance to
eliminate the local momentum term.

Although the gKdV equation lacks Galilean invariance, Dodson
\cite{DgKdV} derived an analogous estimate for the defocusing gKdV
equation from Tao's monotonicity formula \cite{Tao}. For nonzero
Schwartz solutions, the center of energy \(x_E\) moves to the
left faster than the center of mass \(x_M\), so \(x_M-x_E\)
is strictly increasing. In the focusing case, this monotonicity
can fail below \(M_*\). Indeed,
\(\left.\frac{\mathrm d}{\mathrm dt}(x_M-x_E)\right|_{t=0}\)
can have
opposite signs for two solutions with the same mass and energy
(see Section~\ref{sec:monotone}).

\paragraph{A localized monotonicity formula.}
To recover monotonicity, we pass from the two centers to the
full spatial distributions of mass and energy. At each point
\(x\), we compare the fractions of mass and energy to its left.
Since the usual energy density \(\tfrac12u_x^2-\tfrac16u^6\)
can be negative, the energy in \((-\infty,x]\) can decrease as
\(x\) increases. To obtain a nonnegative density for the same energy,
we adapt the change of variables used by Benguria and Loss
\cite[Section~2]{BL} in their proof of the sharp one-dimensional
interpolation inequality.
For \(u(t)\in H^1\) with \(0<M(u)\le M_*\), set
\[
 s(x)=\frac{M_*-M(u)}{\sqrt3}
       +\frac{2}{\sqrt3}\int_{-\infty}^x u(t,y)^2\dd y,\qquad
 g(s(x))=u(t,x)^2 .
\]
Extend \(g\) by zero to \((0,\pi)\). In the variable \(s\),
the nonlinear energy \(4\sqrt3\,\mathcal E(u)\) becomes the
quadratic form of the Dirichlet operator \(-\partial_s^2-1\)
on \((0,\pi)\). Factoring out its first eigenfunction \(\sin s\)
and integrating by parts, we obtain
\begin{equation}
 4\sqrt3\,\mathcal E(u)
 =\int_0^\pi(g_s^2-g^2)\dd s
 =\int_0^\pi\sin^2s\,\left|\partial_s\!\left(\frac{g}{\sin s}\right)\right|^2\dd s .
 \label{eq:introsine}
\end{equation}
In the original variable \(x\), this identity gives the
desired nonnegative energy density,
\[
 \mathcal E(u)=\int_\R\rho_u\dd x,\qquad
 \rho_u=\frac12\left(u_x-\frac{u^3}{\sqrt3}\cot s\right)^2,
\]
where we set \(u^3\cot s=0\) if \(s=0\) or \(s=\pi\).
For \(\mathcal E(u)>0\), define the energy coordinate \(r\) by
\[
 r_x=\frac{2M(u)}{\sqrt3\,\mathcal E(u)}\rho_u,\qquad
 r(-\infty)=s(-\infty).
\]
Since \(s_x=2u^2/\sqrt3\), the fractions of mass and energy
in an interval \(J=[a,b]\) satisfy
\[
 \frac{\int_J\rho_u\dd x}{\mathcal E(u)}
 -\frac{\int_J u^2\dd x}{M(u)}
 =\frac{\sqrt3}{2M(u)}\big[(r-s)(b)-(r-s)(a)\big].
\]
Thus, if \(r\) and \(s\) are close at both endpoints, an interval
containing most of the mass also contains most of the energy
measured by \(\rho_u\).
This observation leads us to construct a nonlinear interaction
functional that captures both the difference between the
distributions and their simultaneous concentration. A cubic correction to the weight
in \eqref{eq:weight} makes both contributions nonnegative in
the localized monotonicity formula
(Proposition~\ref{prop:flux} and Lemma~\ref{lem:window}).
Together with exterior Airy estimates, this formula rules out
persistent concentration and proves Theorem~\ref{thm:main}.

\paragraph{Rigidity at \(M_*\).}
Suppose \(M(u)=M_*\) and \(u(t)\) scatters in neither direction.
Theorem~\ref{thm:main} and stability rule out mass splitting.
The NLS estimate in Section~\ref{sec:osc} also excludes a single
oscillatory profile carrying the full mass. Lemma~\ref{lem:endps}
then gives precompactness of the orbit in \(L^2\) modulo translation
and scaling.

We first consider \(H^1\) solutions. At \(M_*\), the sharp
Gagliardo--Nirenberg inequality no longer controls the gradient,
so we cannot rely on a uniform speed bound for the center of
concentration. We exploit the direction of motion instead.
Local mass conservation limits motion to the left, while
rapid motion to the right yields stronger spatial decay
(Lemma~\ref{lem:trailing}). This allows us to extend the
monotonicity argument to \(M_*\) and rule out positive energy.
Since \eqref{eq:introGN} excludes negative energy, the factorization
\eqref{eq:introsine} now gives
\[
 \mathcal E(u)=0
 \quad\Longrightarrow\quad g(s)=C\sin s
 \quad\Longrightarrow\quad u(t)\in\mathcal Q .
\]

To extend this conclusion to \(L^2\) solutions, we need \(H^1\)
regularity at just one time. We apply the \(H^1\) classification
to limiting profiles to obtain a lower bound on the displacement
of the center of concentration. Together with Airy smoothing,
this bound yields the required regularity
(Section~\ref{sec:motionL2}).
This proves Theorem~\ref{thm:threshold} and hence \eqref{eq:Ssc}.

\paragraph{Proximity to the soliton orbit.}
We now return to Theorem~\ref{thm:resolution}. For masses close
to \(M_*\), rigidity implies that \(u(t)\) must lie near
\(\mathcal Q\) if the critical norm is large both before
and after \(t\).
Given \(\eta>0\), we can choose \(\delta_0>0\) and \(B<\infty\)
so that for \(M(u)\le M_*+\delta_0\) and \(t\in I=(-T_-,T_+)\),
\[
 \min\bigl\{\|u\|_{X((-T_-,t])},\|u\|_{X([t,T_+))}\bigr\}>B
 \quad\Longrightarrow\quad d(t)<\eta .
\]
Otherwise, compactness and stability would produce a solution
of mass \(M_*\) that scatters in neither direction but starts
outside \(\mathcal Q\), contrary to Theorem~\ref{thm:threshold}
(see Lemma~\ref{lem:rescompact}).

If forward scattering fails, \(\|u\|_{X([t,T_+))}=\infty\)
and \(\|u\|_{X([0,t])}\to\infty\) as \(t\uparrow T_+\).
Thus \(d(t)<\eta\) throughout some interval \([t_0,T_+)\),
with no assumption on the backward dynamics.

\paragraph{Separating the radiation.}
In this paragraph and in Section~\ref{sec:resolution}, \(r\)
denotes the remainder and \(s\) the rescaled time.
For \(t_0\le t<T_+\), choose \(\iota,\lambda(t),z(t)\) so that
\[
 r(t)=u(t)-\iota Q_{\lambda(t),z(t)},\qquad
 \|r(t)\|_2=\min_{\sigma=\pm1,\,\lambda>0,\,z\in\R}
 \|u(t)-\sigma Q_{\lambda,z}\|_2=d(t).
\]
For small \(\eta\), the minimizer is unique and \(\iota\) is
constant. The orthogonality conditions
\[
 \langle r(t),\partial_\lambda Q_{\lambda,z}\rangle
 =\langle r(t),\partial_z Q_{\lambda,z}\rangle=0,
 \qquad (\lambda,z)=(\lambda(t),z(t)),
\]
allow us to control the variation of the soliton parameters.

A small \(L^2\) remainder could still travel with the soliton.
To rule this out, we estimate \(r(t)\) in the soliton frame.
Set
\[
 s(t)=\int_{t_0}^t\lambda(v)^{-3}\dd v,\qquad
 \varepsilon(s(t),y)=\iota\lambda(t)^{1/2}r(t,z(t)+\lambda(t)y).
\]
Fix \(0<\mu<1/2\) and take \(\eta\) sufficiently small depending on \(\mu\).
For \(t_0\le t_1<t_2<T_+\), we prove the
endpoint estimate (Lemma~\ref{lem:restube})
\[
 \int_{s(t_1)}^{s(t_2)}\!\int_\R
 e^{-\mu|y|}(\varepsilon_y^2+\varepsilon^2)\dd y\dd s
 \lesssim_\mu d(t_1)^2+d(t_2)^2 .
\]
If this estimate failed, rescaling would produce a nonzero
solution of the linearized equation that stays localized near
the soliton. A virial argument rules out this possibility.

The estimate is independent of the interval length and the
variation in scale. Since \(d(t)<\eta\) on \([t_0,T_+)\), the
weighted integral remains \(O(\eta^2)\) as \(t_2\uparrow T_+\).
We combine this local bound with Airy smoothing in the soliton
frame to estimate \(r\) in \(X\). In Duhamel's formula,
the terms involving the soliton then contribute at most \(C\eta\)
to the \(X\) norm (Lemma~\ref{lem:resdualsum}). The free evolution
of \(r(t_0)\) satisfies the same bound since \(\|r(t_0)\|_2<\eta\).
Estimating the remaining term \(-\partial_x(r^5)\), we obtain
\[
 \|r\|_{X([t_0,T])}\le C\eta+C\|r\|_{X([t_0,T])}^5
 \qquad(t_0<T<T_+).
\]
For small \(\eta\), continuity in \(T\) yields
\(\|r\|_{X([t_0,T_+))}\lesssim\eta\).

As \(t_1\uparrow T_+\), both the weighted integral and the
\(X\) norm of \(r\) over \([t_1,T_+)\) tend to zero.
Applying the same estimates on \([t_1,t_2]\) now gives
(see Section~\ref{sec:resrad})
\[
 \lim_{t_1\uparrow T_+}\sup_{t_1<t_2<T_+}
 \|r(t_2)-\A(t_2-t_1)r(t_1)\|_2=0 .
\]
By unitarity, \(\A(-t)r(t)\) is Cauchy in \(L^2\). Its limit
is the radiation state \(f_+\) in \eqref{eq:resolution}.
The scale bounds \eqref{eq:resscales} imply that the soliton
converges weakly to zero under \(\A(-t)\). Hence
\(\A(-t)u(t)\rightharpoonup f_+\), which determines \(f_+\)
uniquely.

\paragraph{Notation.}
\(\langle\cdot,\cdot\rangle\) denotes the \(L^2\) inner product or the
corresponding duality pairing. We also use \((f,g)\) for the
real \(L^2\) inner product.
We write \(a\lesssim b\) if \(a\le Cb\),
\(a\gtrsim b\) for the reverse comparison, and \(a\asymp b\) if both
hold. Constants may change from line to line. Subscripts indicate
additional dependencies. Unless stated otherwise, the estimates are
uniform in the parameters under consideration. We reserve \(a\sim b\)
for \(a/b\to1\) in the stated limit. The notation \(a\ll b\) means that
\(a\) is sufficiently small relative to \(b\), and \(a\gg b\) has
the reverse meaning. We use \(o_{H^s}(1)\) for a term tending to zero
in \(H^s\), and \(o_n(1)\), \(o_R(1)\) for terms tending to zero
as \(n\to\infty\), \(R\to\infty\), respectively. We write
\(J\Subset I\) for compact inclusion and \(\mathbf1_D\) for
the indicator of a set \(D\). We set \(\mathbb N_0=\{0,1,\ldots\}\)
and denote the Schwartz space by \(\mathcal S(\R)\). The Fourier transform
\(\widehat f(\xi)=(2\pi)^{-1/2}\int_{\R}e^{-ix\xi}f(x)\dd x\)
is taken with the unitary normalization.

\section{Compactness and local estimates}\label{sec:compact}

\subsection{Oscillatory profiles and the NLS mass threshold}\label{sec:osc}
For each \(L^2\) solution \(u(t)\) of \eqref{eq:pde}, let \(I\) denote
its maximal lifespan. Given \(\mu>0\), define
\begin{equation}\label{eq:scatsize}
 \mathcal L(\mu)=\sup\bigl\{\|u\|_{X(I)}:M(u_0)\le\mu\bigr\}.
\end{equation}
To establish \eqref{eq:main}, we must show that
\(\mathcal L(\mu)<\infty\) for every \(0<\mu<M_*\).

The compactness argument in Section~\ref{sec:threshold} also requires control of
rapidly oscillating profiles up to mass \(M_*\). In a moving frame, the envelope of
such a profile evolves to leading order according to the one-dimensional
quintic NLS \cite{CCT,Tao,KKSV}.
For complex profiles \(\phi\in L^2(\R;\mathbb C)\), we write
\(M(\phi)=\int_\R|\phi|^2\dd x\). Since \(\phi^2\in L^1\), the
Riemann--Lebesgue lemma implies
\[
 M(\Re(e^{iNx}\phi))=\tfrac12\|\phi\|_2^2+
     \tfrac12\Re\int e^{2iNx}\phi^2\dd x\longrightarrow\tfrac12 M(\phi)
 \quad(N\to\infty).
\]
If the limiting mass is at most \(\mu\), with \(0<\mu\le M_*\), then
\(M(\phi)\le 2\mu\). In the normalization of \cite[Section~4]{KKSV},
the complex envelope \(v\) satisfies
\[
 -iv_t+v_{xx}=-\tfrac5{24}|v|^4v,\qquad M(v)=M(\phi).
\]
Setting \(w(t,x)=(5/24)^{1/4}v(-t,x)\), we recover the standard equation
\[
 iw_t+w_{xx}=-|w|^4w .
\]
The one-dimensional quintic NLS has the same ground state \(Q\)
as \eqref{eq:pde}. Thus the mass of \(w\) lies strictly below the NLS threshold,
\begin{equation}
 M(w)=\sqrt{5/24}\,M(\phi)\le\sqrt{5/6}\,\mu<M_*=M(Q) .
 \label{eq:envelope}
\end{equation}
Tao \cite[Theorem~1]{Tao} showed that the gKdV scattering conjecture
below \(M_*\) implies its NLS counterpart below \(\sqrt{5/6}\,M_*\).
For oscillatory profiles, the approximation theorem of Killip, Kwon,
Shao and Vi\c{s}an \cite[Section~4]{KKSV} applies in the reverse
direction. Its mass condition holds throughout the range
\(0<\mu\le M_*\), since \(M(\phi)\le2\mu<2\sqrt{6/5}\,M_*\).

It remains to check the uniform NLS bound
\[
 \sup_{M(w_0)\le\nu}\|w\|_{L^6_{t,x}(\R^2)}<\infty
 \qquad (0<\nu<M_*) .
\]
If this bound failed, the compactness theorem of Tao, Vi\c{s}an
and Zhang \cite[Theorem~1.13]{TVZ} would produce a solution \(w(t)\)
of mass at most \(\nu\) with infinite \(L^6_{t,x}\) norm in both
directions. Yet \(w(t)\) scatters forward by Dodson's theorem
\cite{DNLS}. For its scattering state \(w_+\) and \(J_T=[T,\infty)\),
the Strichartz estimate implies
\[
 \|e^{i(t-T)\partial_x^2}w(T)\|_{L^6(J_T\times\R)}
 \le C\|w(T)-e^{iT\partial_x^2}w_+\|_2
    +\|e^{it\partial_x^2}w_+\|_{L^6(J_T\times\R)}
 \longrightarrow0 .
\]
The small-data argument on \(J_T\) now contradicts divergence of
the forward norm. For \eqref{eq:envelope} we take
\(\nu=\sqrt{5/6}\,\mu\) and undo the rescaling.

Once oscillatory profiles have been excluded, the compactness
argument in Section~\ref{sec:threshold} leads to the following
notion of almost periodicity. We call \(u(t)\) \emph{almost periodic}
if there exist a center \(x_c(t)\) and a scale \(\lambda(t)>0\) such that
\begin{equation}
 K=\overline{\{\lambda(t)^{1/2}u(t,x_c(t)+\lambda(t)\,\cdot):t\in I\}}
       \quad\text{is compact in }L^2.
 \label{eq:ap}
\end{equation}
The frequency scale in \cite{KKSV} is \(1/\lambda\).

\subsection{Normalization and the sharp coercive bound}\label{sec:normalization}
To put the critical mass at \(\pi\), set
\(\widetilde u=(4/3)^{1/4}u\). This change of amplitude preserves
the compactness property \eqref{eq:ap}. In the new variables,
\begin{equation}
 \widetilde u_t+\widetilde u_{xxx}+\partial_x f(\widetilde u)=0,\qquad
 f(a)=\tfrac34a^5 .
 \label{eq:normalized}
\end{equation}
The rescaled mass is \(m=\int_\R\widetilde u^2\dd x=2M(u)/\sqrt3\).
Thus \(m\le\pi\) if and only if \(M(u)\le M_*\).
For \(H^1\) data, the rescaled energy is
\[
 E(\widetilde u)=\tfrac12\int_{\R}(\widetilde u_x^2-\widetilde u^6/4)\dd x
     =\tfrac2{\sqrt3}\mathcal E(u).
\]

For nonzero \(\widetilde u\in H^1\), fix \(0<\theta<\pi/m\) and set
\[
 s_\theta(x)=\frac{\pi}{2}+\theta\left(\int_{-\infty}^x \widetilde u^2-\frac m2\right),
 \qquad h_\theta=\theta\cot s_\theta .
\]
Differentiating the product and using \(s_\theta'=\theta\widetilde u^2\), we find
\[
 (h_\theta\widetilde u^4)_x
 =4h_\theta\widetilde u^3\widetilde u_x
   -(\theta^2+h_\theta^2)\widetilde u^6 .
\]
Completing the square, we obtain
\begin{equation}
 \left(\widetilde u_x-\tfrac12 h_\theta \widetilde u^3\right)^2
   =\widetilde u_x^2-\tfrac{\theta^2}{4}\widetilde u^6-\tfrac14(h_\theta \widetilde u^4)_x .
 \label{eq:gauge}
\end{equation}
For \(\widetilde u\in H^1\), the boundary term vanishes since
\(\|h_\theta\|_\infty\le\theta\tan(\theta m/2)\) and
\(\widetilde u(\pm\infty)=0\). Hence
\[
 0\le\|\widetilde u_x-\tfrac12h_\theta\widetilde u^3\|_2^2
 =\|\widetilde u_x\|_2^2-\tfrac{\theta^2}{4}\|\widetilde u\|_6^6 .
\]
In the limit \(\theta\uparrow\pi/m\), this becomes
\[
 \tfrac14\int \widetilde u^6\le(m/\pi)^2\int \widetilde u_x^2 .
\]
The energy therefore satisfies the sharp lower bound
\begin{equation}
 2E(\widetilde u)\ge[1-(m/\pi)^2]\|\widetilde u_x\|_2^2.
 \label{eq:coercive}
\end{equation}
The bound is trivial for \(m=0\). The identity \eqref{eq:gauge}
also holds for functions that change sign.
For \(0<m<\pi\) and \(\widetilde u_0\in H^1\), conservation and the
\(H^1\) continuation criterion \cite{KPV,KKSV} imply \(I=\R\) and
\[
 \sup_{t\in\R}\|\widetilde u_x(t)\|_2^2\le\frac{2E(\widetilde u_0)}{1-(m/\pi)^2}.
\]
Section~\ref{sec:slice} addresses the lack of a derivative in \eqref{eq:ap}.

\subsection{Airy estimates, scattering and stability}\label{sec:airy}
Define \(\N(J)=L_x^1L_t^2(\R\times J)\) and
\[
 \mathcal Y(J)=X(J)\cap L_t^\infty L_x^2(J\times\R)\cap L^8_{t,x}(J\times\R).
\]
The norm on \(\mathcal Y(J)\) is the sum of the three component norms.
We omit the time interval from \(X,\N,\mathcal Y\) when it is clear
from the context, and restrict norms by multiplying by the indicator
of the set.
Let \(t_e\) be either endpoint of a finite interval \(J\). For any Fourier
multiplier \(P\) whose symbol has modulus at most one,
\begin{gather}
 \|\A(t-t_e)P h\|_{\mathcal Y(J)}\lesssim\|h\|_2,\notag\\
 \left\|\int_{t_e}^t \A(t-\tau)P\partial_x G(\tau)\dd\tau\right\|_{\mathcal Y(J)}
      \lesssim\|G\|_{\N(J)} .
 \label{eq:linear}
\end{gather}
For the homogeneous \(X\) estimate and Kato smoothing we refer to
\cite{KPVosc,KPV} and \cite[Section~2]{KKSV}. To see the \(L^8_{t,x}\) bound,
set \(Th=\A(t)h\) and interpolate between dispersion and unitarity to find
\[
 \|\A(t-\tau)g\|_{L_x^8}
 \lesssim |t-\tau|^{-1/4}\|g\|_{L_x^{8/7}}.
\]
Applying the Hardy--Littlewood--Sobolev inequality in time, we obtain
\[
 \|TT^*F\|_{L^8_{t,x}}
 \lesssim\left\|\int |t-\tau|^{-1/4}\|F(\tau)\|_{L_x^{8/7}}\dd\tau
 \right\|_{L^8_t}\lesssim\|F\|_{L^{8/7}_{t,x}}.
\]
The homogeneous estimate follows by duality from
\[
 \|T^*F\|_2^2=\langle TT^*F,F\rangle\lesssim\|F\|_{L^{8/7}_{t,x}}^2 .
\]
Since \(\|P\|_{2\to2}\le1\), dual Kato smoothing implies
\[
 \left\|\A(t)P\int_J \A(-\tau)\partial_xG(\tau)\dd\tau\right\|_{\mathcal Y(J)}
 \lesssim\left\|\int_J\A(-\tau)\partial_xG(\tau)\dd\tau\right\|_2
 \lesssim\|G\|_{\N(J)} .
\]
For \(\tau<t\), normalize \(\|G\|_{\N(J)}=1\), set
\(g(x)=\|G(\cdot,x)\|_{L_t^2(J)}\) and define the probability measure
\[
 \dd\gamma(t)=\tfrac12\left(\frac1{|J|}+
      \int_{\{g>0\}}\frac{|G(t,x)|^2}{g(x)}\dd x\right)\dd t .
\]
For each interval \(K\subset J\), Cauchy--Schwarz shows that
\[
 \|G\|_{\N(K)}^2\le \|g\|_1
 \int_K\!\int_{\{g>0\}}\frac{|G|^2}{g}\dd x\dd t\le 2\gamma(K).
\]
We use a dyadic truncation argument in the spirit of Christ and Kiselev \cite{CK}, bisecting \(J\) recursively in this measure. At level \(j\), write
\((K^-_{jk},K^+_{jk})\) for the two halves of each of the \(2^j\)
intervals. These rectangles partition \(\{\tau<t\}\) up to a null set.
Define
\[
 T_jG(t)=\sum_k\mathbf1_{K^+_{jk}}(t)
   \int_{K^-_{jk}}\A(t-\tau)P\partial_xG(\tau)\dd\tau .
\]
The output intervals are disjoint at fixed \(j\), so
\[
 \|T_jG\|_X^5\lesssim\sum_k\|G\|_{\N(K^-_{jk})}^5
     \lesssim 2^{j-5j/2},\qquad
 \|T_jG\|_{L^8_{t,x}}^8\lesssim 2^{j-8j/2}.
\]
Summing over the levels, we find
\[
 \sum_{j\ge0}\big(\|T_jG\|_X+\|T_jG\|_{L^8_{t,x}}\big)
 \lesssim\sum_{j\ge0}(2^{-3j/10}+2^{-3j/8})<\infty .
\]
For smooth compactly supported \(G\), the sum represents the retarded
integral in distributions. The summable bounds extend this identity
by density to all \(G\in\N(J)\). Reversing the halves covers \(\tau>t\).
For \(L_t^\infty L_x^2\),
use dual smoothing at fixed \(t\),
\[
 \sup_{t\in J}\left\|\int_{t_e}^t\A(-\tau)P\partial_xG(\tau)\dd\tau\right\|_2
 \lesssim\|G\|_{\N(J)}.
\]
For the undifferentiated source \(F\), Minkowski's inequality and the homogeneous estimate imply
\[
 \left\|\int_{t_e}^t\A(t-\tau)PF(\tau)\dd\tau\right\|_{\mathcal Y(J)}
 \lesssim\int_J\|F(\tau)\|_2\dd\tau .
\]

For the Airy equation without a multiplier, we also use the
inhomogeneous smoothing estimate. Write
\[
 \|b\|_{\mathcal Z(J)}
 =\|b\|_{L_t^\infty L_x^2(J)}+\|b\|_{X(J)}
   +\|\partial_x b\|_{L_x^\infty L_t^2(J)} .
\]
If \((\partial_t+\partial_x^3)b=\partial_x B+C\) and \(t_0\in J\),
then \cite[Lemma~2.1]{KKSV} gives
\begin{equation}\label{eq:reskpv}
 \|b\|_{\mathcal Z(J)}
 \lesssim\|b(t_0)\|_2+\|B\|_{\N(J)}+\|C\|_{L_t^1L_x^2(J)} .
\end{equation}
The constants are independent of the compact interval \(J\).
Exhaustion by compact subintervals containing \(t_0\) gives the
same estimate on any interval. The bounds in \eqref{eq:linear}
extend in the same way from any finite initial time, in either direction.

The local mass of a free Airy wave tends to zero uniformly over
all intervals of a fixed length. For \(g\in L^2\) and \(R>0\),
\begin{equation}\label{eq:localdecay}
 \lim_{t\to\pm\infty}\sup_{y\in\R}
 \|\A(t)g\|_{L^2(|x-y|<R)}=0 .
\end{equation}
Indeed, for any Schwartz function \(\varphi\), unitarity and dispersion give
\[
 \sup_y\|\A(t)g\|_{L^2(|x-y|<R)}
 \le\|g-\varphi\|_2+C(2R)^{1/2}|t|^{-1/3}\|\varphi\|_1 .
\]
Let \(|t|\to\infty\) and then approximate \(g\) in \(L^2\) by \(\varphi\).

The local theory uses \eqref{eq:linear} and the bounds
\[
 \|u^5\|_\N=\|u\|_X^5,\qquad
 \|u^5-v^5\|_\N\lesssim(\|u\|_X^4+\|v\|_X^4)\|u-v\|_X.
\]
We use continuous dependence in \(C_tL_x^2\cap X\cap L^8_{t,x}\)
uniformly on compact sets of data, as well as smooth approximation
and persistence of regularity \cite{KPV,KKSV}.

We record a derivative estimate for both \eqref{eq:pde} and
\eqref{eq:normalized}. Let \(J\) be a compact time interval with
endpoint \(a\), and suppose \(u(a)\in H^1\). For \(h\ne0\), set
\(D_hu(t,x)=(u(t,x+h)-u(t,x))/h\). By H\"older's inequality and
translation invariance,
\[
 \|D_h(u^5)\|_{\N(J)}\le5\|u\|_{X(J)}^4\|D_hu\|_{X(J)} .
\]
Thus \eqref{eq:linear} implies
\[
 \|D_hu\|_{\mathcal Y(J)}
 \le C\|u_x(a)\|_2+C\|u\|_{X(J)}^4\|D_hu\|_{X(J)} .
\]
Choose \(\varepsilon>0\) so that \(C\varepsilon^4\le1/2\).
Absorbing the last term and applying Fatou's lemma as \(h\to0\), we obtain
\begin{equation}\label{eq:dxsmall}
 \|u\|_{X(J)}\le\varepsilon
 \quad\Longrightarrow\quad
 \|u_x\|_{\mathcal Y(J)}\le2C\|u_x(a)\|_2 .
\end{equation}
A finite partition into such intervals shows that \(u_x\in X(J)\)
on every compact subinterval of the lifespan of an \(H^1\) solution.

Suppose \(u(t)\) solves \eqref{eq:pde} or \eqref{eq:normalized} and
has finite \(X\) norm near an endpoint \(T\) of its time interval.
For \(s<t\) approaching \(T\), Duhamel's formula and dual smoothing give
\begin{equation}\label{eq:scattercriterion}
 \|\A(-t)u(t)-\A(-s)u(s)\|_2
 \lesssim\|u^5\|_{\N([s,t])}=\|u\|_{X([s,t])}^5\longrightarrow0 .
\end{equation}
Thus \(\A(-t)u(t)\) has a limit \(h\) in \(L^2\).
At a finite endpoint, \(u(t)\to\A(T)h\) in \(L^2\) by strong continuity,
so the solution extends across \(T\). At an infinite endpoint,
\(\|u(t)-\A(t)h\|_2\to0\) by unitarity.
Conversely, if \(u(t)\) scatters forward to \(\A(t)h\), then for
\(J_T=[T,\infty)\), \eqref{eq:linear} implies
\[
 \|\A(t-T)u(T)\|_{X(J_T)}
 \lesssim\|u(T)-\A(T)h\|_2+\|\A(t)h\|_{X(J_T)}\longrightarrow0 .
\]
The small-data argument on \(J_T\) ensures a finite forward \(X\) norm.
The backward case follows by reflection.

The same estimates control perturbations when the error in the
equation is a spatial derivative.
\begin{lem}\label{lem:perturb}
Let \(t_0\in I\). Suppose \(W\in C_tL_x^2(I)\) satisfies
\(\|W\|_{X(I)}\le B\) and the Duhamel~formula~for
\[
 W_t+W_{xxx}+\partial_x(W^5)=\partial_x G .
\]
There is \(\delta(B)>0\) such that if
\[
 \varepsilon=\|u_0-W(t_0)\|_2+\|G\|_{\N(I)}\le\delta(B),
\]
then the solution of \eqref{eq:pde} with \(u(t_0)=u_0\) exists on \(I\) and
\begin{equation}
 \|u-W\|_{\mathcal Y(I)}\le C(B)\varepsilon .
 \label{eq:perturb}
\end{equation}
\end{lem}
\begin{proof}
For disjoint intervals \(I_j\) put \(F_j(x)=\|W(\cdot,x)\|_{L_t^{10}(I_j)}^5\).
Minkowski's inequality gives
\[
 \left(\sum_j\|W\|_{X(I_j)}^{10}\right)^{1/2}
 =\left\|\int_{\R}(F_j(x))_j\dd x\right\|_{\ell^2}
 \le\int_\R\left(\sum_jF_j(x)^2\right)^{1/2}\dd x
 =\|W\|_{X(\cup_j I_j)}^5 .
\]
Fix \(0<\eta\ll1\). On each side of \(t_0\), absolute continuity and the
preceding bound allow us to divide \(I\) into at most \(N=1+\lfloor(B/\eta)^{10}\rfloor\)
intervals \(I_j\) with \(\|W\|_{X(I_j)}\le\eta\). Number them
from \(j=0\), starting at \(t_0\), and denote their initial endpoints
by \(a_j\). For \(d=u-W\) and \(e_j=\|d(a_j)\|_2\),
\[
 (\partial_t+\partial_x^3)d=-\partial_x\big((W+d)^5-W^5+G\big).
\]
On any initial subinterval \(K\subset I_j\) where the solution exists, H\"older's inequality implies
\[
 \|(W+d)^5-W^5\|_{\N(K)}
 \lesssim(\eta^4+\|d\|_{X(K)}^4)\|d\|_{X(K)} .
\]
Inserting this bound into \eqref{eq:linear} for \(d\), we obtain
\[
 \|d\|_{\mathcal Y(K)}
 \le C(e_j+\varepsilon)+C(\eta^4+\|d\|_{X(K)}^4)\|d\|_{X(K)} .
\]
Fix \(C\ge1\) and \(2C\eta^4<1/2\). If \(2C(e_j+\varepsilon)<\eta\),
continuity and continuation on \(I_j\) imply
\[
 \|d\|_{\mathcal Y(I_j)}\le 2C(e_j+\varepsilon).
\]
If another interval follows, its initial error satisfies
\[
 e_{j+1}+\varepsilon\le (2C+1)(e_j+\varepsilon).
\]
Since \(e_0\le\varepsilon\), the choice
\(\delta(B)=\eta/[8C(2C+1)^N]\) ensures by induction that
\(e_j+\varepsilon\le 2(2C+1)^j\varepsilon\). Summing over the pieces
on both sides of \(t_0\) yields
\[
 \|d\|_{\mathcal Y(I)}
 \le 8C\varepsilon\sum_{j=0}^{N-1}(2C+1)^j .
\]
For an unbounded final interval, pass to the limit over compact
initial subintervals.
\end{proof}

Only \(\|G\|_\N\) enters the argument, so no bound on the Hilbert
transform of \(G\) in \(L_x^1L_t^2\) is needed.

\subsection{A compactness principle including the endpoint}\label{sec:threshold}

The next lemma allows the masses of the approximating solutions to
approach \(\mu\) from either side. We need no bound on \(\mathcal L(\mu)\) itself.

\begin{lem}\label{lem:endps}
Let \(0<\mu\le M_*\) and suppose that \(\mathcal L(\nu)<\infty\)
for every \(0<\nu<\mu\).
Let \(u_n(t)\) be maximal solutions on \(I_n\) with \(M(u_n)\to\mu\).
Suppose there are times \(t_n\in I_n\) such that
\begin{equation}
 \min\big\{\|u_n\|_{X(I_n\cap\{t<t_n\})},\,\|u_n\|_{X(I_n\cap\{t>t_n\})}\big\}
 \longrightarrow\infty .
 \label{eq:badboth}
\end{equation}
Then a subsequence of \(u_n(t_n)\) converges strongly in \(L^2\)
modulo translations and dilations. In particular, if \(M(u)=\mu\)
and the critical norm diverges in both time directions, then
\(u(t)\) is almost periodic.
\end{lem}
\begin{proof}
Apply the real Airy profile decomposition \cite[Definition~1.3 and Theorem~1.6]{Shao}
to the bounded sequence \(u_n(t_n)\) in \(L^2\), as in
\cite[Section~2]{KKSV}. For \(g_{\lambda,x}f(\cdot)=
\lambda^{-1/2}f((\cdot-x)/\lambda)\) we can write
\begin{equation}
 u_n(t_n)=\sum_{j=1}^J g_{\lambda_n^j,x_n^j}\A(s_n^j)
     \Re(e^{i\xi_n^j\,\cdot}\phi^j)+w_n^J .
 \label{eq:airyprof}
\end{equation}
Here \(s_n^j,\xi_n^j\) are in the units of the profile.
With physical time measured from \(t_n\), the corresponding time
and frequency parameters are
\[
 a_n^j=-(\lambda_n^j)^3s_n^j,\qquad
 \omega_n^j=\xi_n^j/\lambda_n^j .
\]
The parameter quadruple in \cite[Definition~1.3]{Shao} is therefore
\((\lambda_n^j,\omega_n^j,x_n^j,a_n^j)\).
Indeed, at time \(t_n+t\) the free profile has Airy time
\(s_n^j+t/(\lambda_n^j)^3=(t-a_n^j)/(\lambda_n^j)^3\).
After absorbing
bounded modulations and passing to subsequences, set
\[
 m_j=
 \begin{cases}
 M(\phi^j), & \xi_n^j=0,\ \phi^j\ \text{real},\\
 M(\phi^j)/2, & \xi_n^j\to+\infty .
 \end{cases}
\]
We call these profiles ordinary and oscillatory, respectively. Mass decoupling reads
\[
 \mu=\sum_{j\le J}m_j+\lim_n\|w_n^J\|_2^2 .
\]
Following \cite[Section~5]{KKSV}, we show that one ordinary profile
must carry the full mass \(\mu\).

Suppose \(m_j<\mu\) for every ordinary profile. Since
\(\sum_j m_j\le\mu\), we can choose \(0<\nu_*<\mu\) such that
\(m_j\le\nu_*\) for all ordinary profiles. Passing to a subsequence,
we may assume that \(s_n^j\to s^j\) in the extended real line.
For an ordinary profile, solve the Cauchy
problem or use the wave operator to choose \(v^j\) with
\[
 \begin{cases}
 v^j(s^j)=\A(s^j)\phi^j,&s^j\in\R,\\
 \|v^j(s)-\A(s)\phi^j\|_2\to0\quad(s\to s^j),&s^j=\pm\infty .
 \end{cases}
\]
If \(s^j=\pm\infty\), the wave operator first defines \(v^j\)
near that end of time \cite[Theorem~1.3]{KKSV}. In either case
\(M(v^j)=m_j\le\nu_*\). The hypothesis on \(\mathcal L\) bounds the
critical norm on the maximal lifespan, so \eqref{eq:scattercriterion}
implies global existence.
In physical coordinates centered at time \(t_n\), put
\[
 v_n^j(t)=g_{\lambda_n^j,x_n^j}v^j\big(s_n^j+t/(\lambda_n^j)^3\big).
\]
By scaling,
\[
 \|v_n^j\|_{X(\R)}=\|v^j\|_{X(\R)}\le\mathcal L(\nu_*) .
\]
For each oscillatory profile, pass to a subsequence such that
\(3\xi_n^j s_n^j\to T^j\in[-\infty,\infty]\). Let \(V_n^j\) be
the exact gKdV solution in the profile variables and set
\[
 V_n^j(s_n^j)=\A(s_n^j)\Re(e^{i\xi_n^j\,\cdot}\phi^j),\qquad
 v_n^j(t)=g_{\lambda_n^j,x_n^j}V_n^j\big(s_n^j+t/(\lambda_n^j)^3\big).
\]
Since \(M(\phi^j)=2m_j\le2\mu<2\sqrt{6/5}\,M_*\),
\eqref{eq:envelope} allows us to apply \cite[Theorem~4.1]{KKSV}
with modulation \(\xi_n^j\) and prescribed time \(s_n^j\).
The theorem covers finite \(T^j\) as well as \(T^j=\pm\infty\).
For large \(n\), \(V_n^j\) is global and
\(\|v_n^j\|_{X(\R)}=\|V_n^j\|_{X(\R)}\lesssim_{\phi^j}1\).
Thus the initial discrepancy vanishes identically
for oscillatory profiles and tends to zero for ordinary profiles,
\[
 d_n^j:=\left\|v_n^j(0)-g_{\lambda_n^j,x_n^j}\A(s_n^j)
              \Re(e^{i\xi_n^j\,\cdot}\phi^j)\right\|_2\to0 .
\]
For large \(j\), the small-data estimate reads
\(\limsup_n\|v_n^j\|_{X(\R)}^2\lesssim m_j\). Summability of the masses now implies
\[
 C_*^2:=\sum_j \limsup_n\|v_n^j\|_{X(\R)}^2<\infty .
\]
Fix \(i\ne j\) and \(\varepsilon>0\). In the profile variables,
approximate each ordinary solution in \(X\) by a smooth compactly
supported function. For an oscillatory solution, \cite[Theorem~4.1]{KKSV}
provides an approximation of the form
\[
 \Re\!\left[e^{i(y\xi+\tau\xi^3)}
 \psi_\varepsilon(3\xi\tau,y+3\xi^2\tau)\right],
 \qquad \psi_\varepsilon\in C_c^\infty(\R^2),
\]
where \(\xi\) is the corresponding modulation. Returning to physical
coordinates preserves the \(X\) errors, which are at most
\(\varepsilon\) for large \(n\). By H\"older's inequality the error
in the product is \(O_{i,j}(\varepsilon)\) in \(L_x^{5/2}L_t^5\).

We spell out the support argument of \cite[Section~2]{KKSV} with
the time convention in \eqref{eq:airyprof}. Suppressing \(n\),
we write \(a_j,\omega_j\) for the physical parameters above.
Each approximant \(F_j\) is bounded
by \(C\lambda_j^{-1/2}\) and supported where
\[
 |t-a_j|\lesssim\frac{\lambda_j^3}{1+\xi_j},\qquad
 |x-x_j+3\omega_j^2(t-a_j)|\lesssim\lambda_j .
\]
The implicit constants may depend on \(\varepsilon\), but are uniform in \(n\). The \(x\)-projection has length \(O(\lambda_j(1+\xi_j))\)
and each time slice at fixed \(x\) has length
\(O(\lambda_j^3/(1+\xi_j)^2)\). Thus for \(Z=L_x^{5/2}L_t^5\),
\[
 \|F_j\|_Z\lesssim\lambda_j^{1/2},\qquad
 \|F_iF_j\|_Z\lesssim
 \min\{\lambda_i/\lambda_j,\lambda_j/\lambda_i\}^{1/2}.
\]
For comparable scales, use the common gKdV scaling to set
\(\lambda_i=1\). If \(|\omega_i-\omega_j|\to\infty\), the two
supports intersect in a set \(D\) of area
\(O(|\omega_i^2-\omega_j^2|^{-1})\). By Cauchy--Schwarz in \(x\),
\[
 \|F_iF_j\|_Z^5\lesssim |\operatorname{proj}_x D|\,|D|
 \lesssim \frac{1+\min(\omega_i,\omega_j)}
 {|\omega_i^2-\omega_j^2|}\longrightarrow0 .
\]
Only the second alternative in Shao's orthogonality condition
\cite[Definition~1.3]{Shao} remains. The scales coincide and the two
frequencies have a common value \(\omega\). If the supports intersected,
we would have
\[
 (1+\omega)|a_i-a_j|+|x_i-x_j+3\omega^2(a_i-a_j)|\lesssim1,
\]
contrary to orthogonality. Letting \(\varepsilon\downarrow0\)
now proves the decoupling used in \cite[Section~5]{KKSV},
\[
 \|v_n^i v_n^j\|_{L_x^{5/2}L_t^5}\longrightarrow0 .
\]
For \(V_n^{\mathrm{sum}}=\sum_{j\le J}v_n^j\), the triangle inequality applied to the square yields
\[
 \|V_n^{\mathrm{sum}}\|_X^2\le
 \sum_{j\le J}\|v_n^j\|_X^2+
 2\sum_{i<j\le J}\|v_n^iv_n^j\|_{L_x^{5/2}L_t^5}.
\]
The cross terms vanish for fixed \(J\), so
\(\sup_J\limsup_n\|V_n^{\mathrm{sum}}\|_X\le C_*\).
Adding the free evolution, set
\[
 V_n^J=\sum_{j\le J}v_n^j+\A(t)w_n^J,\qquad
 G_n^J=(V_n^J)^5-\sum_{j\le J}(v_n^j)^5 .
\]
Write \(W_n^J=\A(t)w_n^J\). By H\"older's inequality,
\begin{align*}
 \|G_n^J\|_\N
 &\lesssim\|W_n^J\|_X(\|V_n^{\mathrm{sum}}\|_X+\|W_n^J\|_X)^4\\*
 &\quad+C_J\max_{i<j\le J}\|v_n^iv_n^j\|_{L_x^{5/2}L_t^5}
                 \max_{j\le J}\|v_n^j\|_X^3 ,
\end{align*}
where the second line is absent for \(J=1\) and tends to zero for
each fixed \(J\ge2\). The first line vanishes in the iterated limit since
the Airy remainder estimate in \cite[Section~2]{KKSV} gives
\(\lim_{J\to\infty}\limsup_n\|W_n^J\|_X=0\). At time zero, comparison with \eqref{eq:airyprof} shows that
\[
 \|V_n^J(0)-u_n(t_n)\|_2\le\sum_{j\le J}d_n^j\xrightarrow[n\to\infty]{}0
 \qquad\text{for fixed }J .
\]
Hence the total error
\(\varepsilon_n^J:=\|G_n^J\|_\N+\|V_n^J(0)-u_n(t_n)\|_2\) satisfies
\[
 \lim_{J\to\infty}\limsup_n\varepsilon_n^J=0 .
\]
The approximate solution satisfies
\[
 (\partial_t+\partial_x^3)V_n^J+\partial_x(V_n^J)^5=\partial_xG_n^J .
\]
Fix \(B=C_*+1\). Taking \(J\) large and then \(n\) large, we can ensure both
\(\|V_n^J\|_X\le B\) and \(\varepsilon_n^J\le\delta(B)\).
Lemma~\ref{lem:perturb} applied to \(u_n(t_n+\,\cdot\,)\) contradicts
\eqref{eq:badboth}, since
\[
 I_n=\R,\qquad \|u_n\|_{X(\R)}\le B+C(B)\varepsilon_n^J .
\]

Thus one ordinary profile carries mass \(\mu\).
For suitable \(\lambda_n,x_n,s_n\) and real \(\phi\), mass decoupling implies
\[
 g_{\lambda_n,x_n}^{-1}u_n(t_n)=\A(s_n)\phi+o_{L^2}(1).
\]
If \(\pm s_n\to\infty\), then
\[
 \|\A(t)g_{\lambda_n,x_n}^{-1}u_n(t_n)\|_{X(\{\pm t>0\})}
 \le \|\A(t)\phi\|_{X(\{\pm(t-s_n)>0\})}+o(1)\to0.
\]
Denote the free norm by \(\eta_n\) and set
\(J_n^\pm=I_n\cap\{\pm(t-t_n)\ge0\}\). Scaling \eqref{eq:linear} on
initial subintervals \(K\subset J_n^\pm\), we find
\[
 \|u_n\|_{X(K)}\le \eta_n+C\|u_n\|_{X(K)}^5 .
\]
A continuity argument starting at \(t_n\) forces
\(\|u_n\|_{X(J_n^\pm)}\le2\eta_n\to0\), contrary to
\eqref{eq:badboth}. Thus \(s_n\) is bounded. Along a subsequence
with \(s_n\to s_\infty\in\R\), strong continuity of the Airy group gives
\[
 \|g_{\lambda_n,x_n}^{-1}u_n(t_n)-\A(s_\infty)\phi\|_2
 \le\|(\A(s_n)-\A(s_\infty))\phi\|_2+o(1)\to0 .
\]

For a single solution \(u(t)\) whose critical norm diverges in both directions, choose
\[
 \lambda(t)=\min\left\{R>0:\max_{y\in\R}
 \int_{|x-y|\le R}|u(t,x)|^2\dd x\ge\mu/2\right\}
\]
and a maximizing center \(x_c(t)\). For each \(R>0\), the integral
is continuous in \(y\) and tends to zero as \(|y|\to\infty\).
By absolute continuity of the integral, its maximum varies continuously
with \(R\), from zero to \(\mu\) as \(R\) ranges from zero to infinity.
Thus the minimum is attained. For
\(f_n=g_{\lambda_n,x_n}^{-1}u(t_n)\to f\) in \(L^2\),
\[
 \||f_n|^2-|f|^2\|_1\le2\sqrt\mu\,\|f_n-f\|_2\to0 .
\]
Choose \(0<c<C\) so that for large \(n\),
\[
 \sup_y\int_{|x-y|\le c}|f_n|^2<\mu/2,\qquad
 \int_{|x|\le C}|f_n|^2>3\mu/4 .
\]
The maximizing interval carrying half the mass must intersect
\([-C,C]\) in this frame. Thus
\[
 c\le\ell_n:=\frac{\lambda(t_n)}{\lambda_n}\le C,\qquad
 y_n:=\frac{x_c(t_n)-x_n}{\lambda_n}\in[-2C,2C] .
\]
Along a subsequence \((\ell_n,y_n)\to(\ell,y)\), so
\[
 g_{\lambda(t_n),x_c(t_n)}^{-1}u(t_n)
 =g_{\ell_n,y_n}^{-1}f_n\longrightarrow g_{\ell,y}^{-1}f
 \quad\text{in }L^2.
\]
This proves \eqref{eq:ap}.
\end{proof}

\begin{cor}\label{cor:min}
Suppose \(\mathcal L(M_0)=\infty\) for some \(M_0<M_*\).
Then there exists an almost periodic maximal solution \(u(t)\)
of mass \(\mu\in(0,M_0]\). Its critical norm diverges at both
ends of its lifespan.
\end{cor}
\begin{proof}
Set \(\mu=\inf\{\nu>0:\mathcal L(\nu)=\infty\}\).
Small-data theory ensures that \(\mu>0\), and \(\mu\le M_0\) by assumption.
The definition of \(\mu\) implies \(\mathcal L(\nu)<\infty\) for every \(0<\nu<\mu\), as required
in Lemma~\ref{lem:endps}. Since \(\mathcal L\) is nondecreasing,
\(\mathcal L(\mu+1/n)=\infty\) for every \(n\). Choose maximal
solutions and compact subintervals
\([a_n,b_n]\subset I_n\) such that
\[
 M(u_n)\le\mu+1/n,\qquad \|u_n\|_{X([a_n,b_n])}>2n .
\]
For each \(0<\nu<\mu\), the inequality \(2n>\mathcal L(\nu)\)
forces \(M(u_n)>\nu\), whence \(M(u_n)\to\mu\).
By continuity we can split the interval at \(t_n\) so that
\[
 \|u_n\|_{X([a_n,t_n])}=n,\qquad \|u_n\|_{X([t_n,b_n])}>n .
\]
Lemma~\ref{lem:endps} supplies parameters \(\lambda_n,x_n\) for which
the rescaled solutions
\[
 v_n(t):=g_{\lambda_n,x_n}^{-1}u_n(t_n+\lambda_n^3t)
\]
satisfy \(v_n(0)\to v_0\) in \(L^2\), with \(M(v_0)=\mu\).
Let \(v\) solve \eqref{eq:pde} with data \(v_0\) on its maximal
lifespan \(I\), and write \(H_\pm=\{\pm t\ge0\}\).
If \(B=\|v\|_{X(I\cap H_\pm)}<\infty\) for either sign, the continuation
criterion forces \(H_\pm\subset I\). For large \(n\), we could apply
Lemma~\ref{lem:perturb} with \(G=0\) to deduce
\[
 n\le\|v_n\|_{X(H_\pm)}
 \le B+C(B)\|v_n(0)-v_0\|_2=B+o(1),
\]
a contradiction. Both norms therefore diverge, and Lemma~\ref{lem:endps} shows that
\(v\) is almost periodic.
\end{proof}
\subsection{Local consequences of almost periodicity}\label{sec:localap}
From here until Section~\ref{sec:conclusion}, we write \(u(t)\) for
the normalized solution \(\widetilde u(t)\) of \eqref{eq:normalized}.
We use the same convention in Appendix~\ref{sec:build}.
Suppose a nonzero solution \(u(t)\) satisfies \eqref{eq:ap}. For \(t_0\in I\)
set \(\lambda_0=\lambda(t_0)\) and
\[
 v(\tau)=g_{\lambda_0,x_c(t_0)}^{-1}u(t_0+\lambda_0^3\tau).
\]
Since \(v(0)\in K\), local theory on the compact set \(K\) provides \(c>0\)
independent of \(t_0\) such that \(\|v\|_{\mathcal Y([-c,c])}\lesssim_K1\).
On \(J_0=[t_0-c\lambda_0^3,t_0+c\lambda_0^3]\subset I\), we claim
\begin{equation}
 \lambda(t)\asymp\lambda_0,\qquad |x_c(t)-x_c(t_0)|\lesssim\lambda_0 .
 \label{eq:local}
\end{equation}
Indeed, all the \(v(\tau)\) lie in the compact image of
\(K\times[-c,c]\) under the local flow. For \(t=t_0+\lambda_0^3\tau\),
write \(f=g_{\lambda(t),x_c(t)}^{-1}u(t)\in K\). Then
\(v(\tau)=g_{\ell,y}f\), where
\[
 \ell=\frac{\lambda(t)}{\lambda_0},\qquad
 y=\frac{x_c(t)-x_c(t_0)}{\lambda_0}.
\]
For \(h,k\in C_c^\infty\),
\[
 |\langle g_{\ell,y}h,k\rangle|
 \le\min\{\ell^{1/2}\|h\|_1\|k\|_\infty,
       \ell^{-1/2}\|h\|_\infty\|k\|_1\}.
\]
If \(\ell\asymp1\) and \(|y|\to\infty\), the supports separate.
Uniform approximation on \(K\) by smooth compactly supported functions shows that
\[
 \ell+\ell^{-1}+|y|\to\infty
 \quad\Longrightarrow\quad g_{\ell,y}f\rightharpoonup0
 \quad(f\in K).
\]
Precompactness and \(m>0\) exclude this limit. Interpolation in spacetime yields
\[
 \iint_{J_0\times\R}|u|^6=\lambda_0\iint_{[-c,c]\times\R}|v|^6
 \le\lambda_0\|v\|_{L^2_{\tau,x}}^{2/3}\|v\|_{L^8_{\tau,x}}^{16/3}
 \lesssim \lambda_0 .
\]

In either time direction, take consecutive points \(t_j\) with
\(|t_{j+1}-t_j|=c\lambda_j^3\), where \(\lambda_j=\lambda(t_j)\).
If \(t_j\to t_*\in I\), then \(\lambda_j\to0\). The weak convergence
above and continuity of the flow would imply, respectively,
\[
 u(t_j)\rightharpoonup0,\qquad
 \|u(t_j)-u(t_*)\|_2\to0,
\]
contradicting \(\|u(t_*)\|_2^2=m>0\). By \eqref{eq:local},
\[
 \frac{|x_c(t_{j+1})-x_c(t_j)|}{|t_{j+1}-t_j|}
 \lesssim\frac{\lambda_j}{\lambda_j^3},\qquad
 \frac{|\lambda_{j+1}^3-\lambda_j^3|}{|t_{j+1}-t_j|}
 \lesssim 1 .
\]
Linear interpolation of \(x_c\) and \(\lambda^3\) changes the normalized
profiles only by bounded translations and comparable dilations.
The new profiles therefore still have compact closure in \(L^2\).
The local estimates remain valid after decreasing \(c\) and adjusting
the implicit constants. The interpolated parameters satisfy
\begin{equation}
 |x_c'|\lesssim\lambda^{-2},\qquad |(\lambda^3)'|\lesssim 1
 \quad\text{almost everywhere}.
 \label{eq:speed}
\end{equation}

We end with a local mass identity that holds for every \(L^2\)
solution, without any compactness assumption. To cover both
normalizations, write \(u_t+u_{xxx}+\kappa(u^5)_x=0\), where
\(\kappa=3/4\) in \eqref{eq:normalized} and \(\kappa=1\) in \eqref{eq:pde}.
Let \(J=[a,b]\Subset I\) and let \(w\) be smooth and bounded with
\(w'\ge0\) compactly supported. Then
\begin{equation}\label{eq:rough}
 3\int_J\!\int w' u_x^2
 =\int w\big(u(a)^2-u(b)^2\big)
  +\int_J\!\int w'''u^2
  +\frac{5\kappa}{3}\int_J\!\int w'u^6 .
\end{equation}
In particular, the sextic coefficient is \(5/4\) in the normalized
equation and \(5/3\) in the original equation. The term involving
\(w'''\) is bounded in absolute value by \(|J|\|w'''\|_\infty\|u(a)\|_2^2\).

For smooth solutions, the local conservation law for mass reads
\begin{equation}\label{eq:currentmass}
 (u^2)_t=-j_x,\qquad
 j=2uu_{xx}-u_x^2+\tfrac{5\kappa}{3}u^6
  =(u^2)_{xx}-3u_x^2+\tfrac{5\kappa}{3}u^6 .
\end{equation}
Testing against \(w\) and integrating by parts gives \eqref{eq:rough}.
For \(L^2\) data, take smooth solutions \(u_n\to u\) in
\(C_tL_x^2\cap X(J)\cap L^8_{t,x}\) on \(J\). By \eqref{eq:reskpv},
\[
 \|\partial_x(u_n-u)\|_{L_x^\infty L_t^2(J)}
 \lesssim\|u_n(a)-u(a)\|_2+\|u_n^5-u^5\|_{\N(J)}
 \longrightarrow0
\]
by the quintic estimate in Section~\ref{sec:airy}.
The weighted derivative term therefore converges since \(w'\) has
compact support. Interpolation between \(L^2_{t,x}\) and \(L^8_{t,x}\)
shows that \(u_n\to u\) in \(L^6_{t,x}\) on \(J\times\R\).
Finally, \(u_n^2\to u^2\) in \(C_tL_x^1\), so both weighted mass
terms pass to the limit. This proves \eqref{eq:rough}.

\section{Mass coordinates and local monotonicity}\label{sec:identity}

In the mass coordinate, the energy is the integral of a square.
For \(m<\pi\), solutions of one sign satisfy a local identity whose
source has a fixed sign. To treat sign-changing solutions, we use
the nonnegative energy density to define a second coordinate.

\subsection{Mass coordinate and the first sine mode}

Let \(u(t)\) be a nonzero \(H^1\) solution with \(m\le\pi\) and \(E>0\).
Since \(u_\ell(t,x)=\ell^{1/2}u(\ell^3t,\ell x)\) satisfies
\(\|u_\ell\|_2^2=m\) and \(E(u_\ell)=\ell^2E\), the choice
\(\ell=\sqrt{m/(2E)}\) normalizes the solution to
\begin{equation}
 0<m\le\pi,\qquad 2E=m .
 \label{eq:fiber}
\end{equation}
Let \(\delta=(\pi-m)/2\). The mass coordinate
\(s(t,x)=\delta+\int_{-\infty}^x u(t,y)^2\dd y\) determines
\(h=\cot s\). We define the second coordinate by
\begin{equation}
 r(t,x)=\delta+\int_{-\infty}^x z(t,y)^2\dd y,\qquad
 z=u_x-\tfrac12 h u^3 .
 \label{eq:ranks}
\end{equation}
Where \(s=0\) or \(s=\pi\), we set \(hu^3=hu^4=0\).
In this section, \(s,r\) without a time argument refer to a single time slice.

\begin{lem}\label{lem:rank}
Let \(u\in H^1\) be real with \(0<m=\|u\|_2^2\le\pi\). No energy
normalization is needed for the change of variables.
Define \(q\) by \(q(s(x))=u(x)^2\) on the range of \(s\), and by zero
elsewhere in \([0,\pi]\). Then \(q\in H^1_0(0,\pi)\) and
\(q_s(s(x))=2u_x(x)/u(x)\) almost everywhere on \(\{u\ne0\}\).
In particular,
\begin{equation}
 \int q_s^2\dd s=4\int u_x^2\dd x,\qquad
 \int q^2\dd s=\int u^6\dd x .
 \label{eq:rank}
\end{equation}
For the remaining assertions assume \eqref{eq:fiber}.
Write \(q=k\sin s+v\), where \(v\perp\sin s\) in \(L^2(0,\pi)\).
Then \(k\ge0\), and the remainder satisfies
\begin{equation}
 \|v\|_{H^1_0(0,\pi)}\lesssim1 .
 \label{eq:sine}
\end{equation}
Moreover, \(z\in L^2\) and the two coordinates in \eqref{eq:ranks}
have the same endpoints \(\delta,\pi-\delta\). The identity
\(z^2=u_x^2-\tfrac14u^6-\tfrac14(hu^4)_x\) gives
\begin{equation}
 r(x)=\delta+\int_{-\infty}^x(u_x^2-u^6/4)-\tfrac14h(x)u(x)^4 .
 \label{eq:primitive}
\end{equation}
\end{lem}
\begin{proof}
On every interval where \(s\) is constant, \(u=0\). Thus \(q\) is
well defined. With \(x(\sigma)\) a generalized inverse of \(s\),
\[
 \int_a^b F(x)u(x)^2\dd x
 =\int_{s(a)}^{s(b)} F(x(\sigma))\dd\sigma\qquad(F\ge0).
\]
By absolute continuity, \(|s(\{u=0\})|\le\int_{\{u=0\}}s_x\dd x=0\).
Thus \(D(\sigma)=(2u_x/u)(x(\sigma))\) is defined almost everywhere
on \((\delta,\pi-\delta)\). Extend \(D\) by zero elsewhere in \((0,\pi)\).
The preceding change of variables shows that
\[
 q(s(b))-q(s(a))=\int_a^b2uu_x\dd x
       =\int_{s(a)}^{s(b)}D(\sigma)\dd\sigma .
\]
Since \(u_x=0\) almost everywhere on \(\{u=0\}\),
\[
 \int_\delta^{\pi-\delta}|D|^2\dd\sigma
 =4\int_{\{u\ne0\}}u_x^2\dd x=4\|u_x\|_2^2 .
\]
As \(u(\pm\infty)=0\), the zero extension has traces
\(q(\delta)=q(\pi-\delta)=0\). Thus \(q\in H^1_0(0,\pi)\), with
\(\int q^2\dd s=\int q(s(x))^2u(x)^2\dd x=\int u^6\dd x\).

We now impose \eqref{eq:fiber} and set
\(k=(2/\pi)\int_0^\pi q\sin s\dd s\), \(v=q-k\sin s\).
On the orthogonal complement of the first mode, the spectral bound
is \(4\|v\|_2^2\le\|v_s\|_2^2\). Hence
\[
 4m=8E=\int_0^\pi(q_s^2-q^2)\dd s
   =\int_0^\pi(v_s^2-v^2)\dd s\ge\tfrac34\|v_s\|_2^2 ,
\]
as required in \eqref{eq:sine}.

For \(m<\pi\), it suffices to take \(\theta=1\) in \eqref{eq:gauge}. At \(m=\pi\),
write \(d_s=\min(s,\pi-s)\). Applying Cauchy--Schwarz from
the nearer endpoint, we obtain
\[
 |\cot s|\,q(s)^2\le\frac{q(s)^2}{d_s}
 \le\int_{\{\min(\sigma,\pi-\sigma)\le d_s\}}q_\sigma^2\dd\sigma
 \longrightarrow0\qquad(d_s\downarrow0).
\]
Hardy's inequality on each half of the interval yields
\[
 \int h^2u^6\dd x=\int_0^\pi q^2\cot^2s\dd s
 \le\int_0^\pi q^2/d_s^2\dd s\le4\int_0^\pi q_s^2\dd s .
\]
On \(0<s<\pi\), \(h_x=-(1+h^2)u^2\).
Integration up to the endpoints shows that
\[
 \int_{-\infty}^x z^2\dd y
 =\int_{-\infty}^x (u_x^2-u^6/4)\dd y-\tfrac14h(x)u(x)^4
 \longrightarrow 2E=m\qquad(x\to+\infty).
\]
This proves \eqref{eq:primitive}. Since \(z=0\) almost everywhere
on \(\{u=0\}\), we may also write
\[
 r(x)-\delta=\int_\delta^{s(x)}
       \left(\frac{z}{u}\right)^2(x(\sigma))\dd\sigma
   =\frac14\int_\delta^{s(x)}
       \big(q_\sigma-q\cot\sigma\big)^2\dd\sigma .\qedhere
\]
\end{proof}

\paragraph{Solutions of one sign.}
For \(m<\pi\), let \(T(s)=\int_{\pi/2}^s(\sin \sigma)^{-1/2}\dd\sigma\).
With \(\mathcal R=u_{xx}+3u^5/4\), the weighted identity in \(s\) reads
\begin{equation}
 \partial_t(T(s)u)+\partial_x\big(T(s)\mathcal R+T'(s)u^2z\big)
       =3T'(s)u z^2 .
 \label{eq:onesign}
\end{equation}
Indeed, \(s_t=-j\), \(s_x=u^2\), \(2T''=-hT'\) and
\eqref{eq:currentmass} imply
\begin{align*}
 \partial_t(Tu)+\partial_x(T\mathcal R)
 &=T'\big(-u^2z_x+uz^2-\tfrac12hu^4z\big),\\
 \partial_x(T'u^2z)
 &=T'\big(u^2z_x+2uz^2+\tfrac12hu^4z\big).
\end{align*}
Adding the two identities proves \eqref{eq:onesign}. For \(H^1\) solutions,
write \(T(s)u_{xx}=(T(s)u_x)_x-T'(s)u^2u_x\) and approximate in
\(C_tH^1_x\) on compact time intervals. If \(u_n\to u\) in this space,
then \(s_n\to s\) uniformly, whence \(z_n\to z\) in \(C_tL^2_x\)
and \(u_nz_n^2\to uz^2\) in \(C_tL^1_x\).

For \(u\ge0\), the right-hand side of \eqref{eq:onesign} is
nonnegative and vanishes only where \(u=0\) or \(z=0\). For \(u\le0\)
we can apply the same identity to \(-u\). If \(u\) changes sign,
however, the contributions of \(uz^2\) from different regions may
cancel. Replacing \(u\) by \(|u|\) introduces extra flux terms at
its zeros. We avoid this cancellation by comparing the distributions
of \(u^2\) and \(z^2\) through the coordinates \(s\) and \(r\).

\subsection{Uniform estimates up to the critical mass}
\begin{lem}\label{lem:extgrad}
Every state satisfying \eqref{eq:fiber} obeys, for every bounded nonnegative Lipschitz~function~\(w\),
\begin{equation}
 \langle j,w\rangle\ge c\int w (u_x^2+u^6)\dd x
           -C(\|w\|_\infty+\|w'\|_\infty).
 \label{eq:massest}
\end{equation}
If \(\int_{x<a+1}u^2\le m/4\), then \(\|u\|_{H^1(x<a)}\lesssim1\). The reflected assertion holds on the right.
\end{lem}
\begin{proof}
Integrate in \(s\) over \((\delta,\pi-\delta)\), evaluating \(w,w'\) at \(x(s)\).
By \eqref{eq:currentmass},
\[
 \langle j,w\rangle
 =\tfrac14\int w(5q^2-3q_s^2)\dd s-\int w'q_s\dd s .
\]
To reverse the sign of the gradient term, substitute \(q-v=k\sin s\) into
\begin{align*}
 0&=k\int_{\R}(wu^2\cos s)_x\dd x\\
  &=\int w\big[q_s(q_s-v_s)-q(q-v)\big]\dd s
        +\int w'(q_s-v_s)\dd s .
\end{align*}
Adding the two identities, we obtain
\[
 \langle j,w\rangle
 =\int w\big[\tfrac14(q_s^2+q^2)-q_sv_s+qv\big]\dd s-\int w'v_s\dd s .
\]
Young's inequality bounds the mixed terms by
\[
 \int w\,|q_sv_s-qv|\dd s
 \le\tfrac18\int w(q_s^2+q^2)\dd s+2\|w\|_\infty\|v\|_{H^1}^2 .
\]
Also \(\left|\int w'v_s\dd s\right|\le\sqrt\pi\,\|w'\|_\infty\|v_s\|_2\).
Both errors are controlled by \eqref{eq:sine}.\par
Substituting \(\int w(q_s^2+q^2)\dd s=\int w(4u_x^2+u^6)\dd x\)
from \eqref{eq:rank} proves \eqref{eq:massest}.

For bounded \(k\), \(4\|u_x\|_2^2=\pi k^2/2+\|v_s\|_2^2\lesssim1\).
For large \(k\), use \(|v(s)|\le\sqrt s\,\|v_s\|_2\) to deduce
\[
 q(s)\ge (2/\pi)ks-C\sqrt s\ge cks
 \qquad(C_1/k^2\le s\le\pi/2)
\]
for fixed large \(C_1\). Since \(s(a+1)\le\delta+m/4\le\pi/2\),
the assumption \(s(a)\ge C_1/k^2\) would imply
\[
 ck\le\int_a^{a+1}\frac{s_x}{s}\dd x
 =\log\frac{s(a+1)}{s(a)}\le\log\frac{\pi k^2}{2C_1},
\]
a contradiction for large \(k\). Hence \(k^2s(a)\le C_1\), and
\[
 4\int_{x<a}u_x^2\dd x
 =\int_\delta^{s(a)}q_s^2\dd s
 \le2k^2s(a)+2\|v_s\|_2^2\lesssim1.\qedhere
\]
\end{proof}

For a solution of \eqref{eq:normalized} satisfying \eqref{eq:fiber},
fix \([t,t+\tau]\) in its lifespan and \(D,L\ge1\).
For smooth bounded \(W\) with compactly supported derivative,
approximation in \(C_tH^1_x\) gives
\(\frac{\mathrm d}{\mathrm dt}\int W u^2=\langle j,W'\rangle\).
Take \(W_D(x)=\beta((x-a)/D)\) with smooth \(\beta\) decreasing from one to zero
on \([-1,0]\). By \eqref{eq:massest}, \(\langle j,W_D'\rangle\le C(D^{-1}+D^{-2})\).
Integrating in time with
\(\mathbf1_{(-\infty,a-D)}\le W_D\le\mathbf1_{(-\infty,a)}\), we find
\begin{equation}
 \int_{x<a-D}u(t+\tau)^2\le\int_{x<a}u(t)^2+C\tau/D .
 \label{eq:leftstep}
\end{equation}
Next choose \(0\le\chi\le1\) smooth, supported on \([-2,2]\) and equal
to one on \([-1,1]\). For \(V_L(x)=\int_{-\infty}^x\chi((y-a)/L)\dd y\),
we have \(\|V_L\|_\infty\lesssim L\). Thus \eqref{eq:massest} implies
\begin{equation}
 c\int_t^{t+\tau}\!\!\int_{|x-a|\le L}(u_x^2+u^6)
 \le\int V_L\big(u(t+\tau)^2-u(t)^2\big)+C\tau
 \lesssim L+\tau .
 \label{eq:slab}
\end{equation}
In particular, on any unit spacetime box \(B\) in the lifespan,
\(\iint_B |u|^5\le(\iint_B |u|^6)^{5/6}\lesssim1\).

\subsection{From the motion of the centers to local monotonicity}\label{sec:monotone}
Let \(e_{\mathrm{n}}=u_x^2-u^6/4\) denote twice the normalized energy
density. For rapidly decaying data with \(E>0\), we compute the
centers \(x_M,x_E\) using \(u^2,e_{\mathrm{n}}\) and their respective
integrals \(m,2E\). Following Tao \cite{Tao},
we compare the first moments of \(e_{\mathrm{n}}\) and \((2E/m)u^2\).
At any fixed mass just below \(\pi\), we construct two smooth positive
profiles for which the moment difference has opposite initial derivatives.
With \(\mathcal R=u_{xx}+3u^5/4\), set
\[
 \mathcal D(u)=\int(2u_x\mathcal R_x-\mathcal R^2)-\frac{2E(u)}{m}\int j .
\]
For rapidly decaying data, \(u_t=-\mathcal R_x\) implies
\[
 (e_{\mathrm{n}})_t=2\partial_x(u_xu_t)-2\mathcal R u_t
     =-\partial_x(2u_x\mathcal R_x-\mathcal R^2).
\]
Using \((u^2)_t=-j_x\) and integrating by parts, we arrive at
\[
 \frac{\mathrm d}{\mathrm dt}\int x\left(e_{\mathrm{n}}-\frac{2E}{m}u^2\right)\dd x
 =\mathcal D(u).
\]
At \(q_0=(4/3)^{1/4}Q\), the identities \(\mathcal R(q_0)=q_0\) and \(E(q_0)=0\)
imply \(\int j(q_0)=\|q_0\|_2^2\) and \(\mathcal D(q_0)=0\).
Write \(L=\mathcal R'(q_0)=\partial_x^2+15q_0^4/4\). Using
\(E'(q_0)v=-\langle q_0,v\rangle\), we compute the first variation
\begin{align*}
 \mathcal D'(q_0)v
 &=2\langle v_x,q_0'\rangle+2\langle q_0',(Lv)_x\rangle
    -2\langle q_0,Lv\rangle+2\langle q_0,v\rangle\\
 &=-2\langle q_0''-q_0+L(q_0''+q_0),v\rangle\\
 &=\langle q_0(-4+27q_0^4-15q_0^8/2),v\rangle .
\end{align*}
Here \(q_0''=q_0-3q_0^5/4\) and \(q_0'^2=q_0^2-q_0^6/4\).
Set \(P(y)=-4+27y-15y^2/2\). Since \(q_0^4=4/\cosh^2(2x)\),
we have \(P(q_0(0)^4)=P(4)<0<P(1)\). Fix \(a>0\) with
\(q_0(a)^4=1\) and choose nonzero even functions
\(v_\pm\in C_c^\infty\) with \(v_\pm\le0\). Localize \(v_-\)
near \(0\) and \(v_+\) near \(\{-a,a\}\) so that
\(\pm P(q_0^4)>0\) on \(\operatorname{supp}v_\pm\). As~\(\varepsilon\downarrow0\),
\begin{gather*}
 \|q_0+\varepsilon v_\pm\|_2^2
   =\pi+2\varepsilon\langle q_0,v_\pm\rangle+O(\varepsilon^2),\\
 \mathcal D(q_0+\varepsilon v_\pm)
   =\varepsilon\langle q_0P(q_0^4),v_\pm\rangle+O(\varepsilon^2).
\end{gather*}
Since \(\langle q_0,v_\pm\rangle<0\), the implicit function theorem supplies
\(\varepsilon_\pm\) such that \(f_\pm=q_0+\varepsilon_\pm v_\pm\) have mass
\(\pi-\eta\) for all small \(\eta>0\). More precisely,
\[
 \varepsilon_\pm=\frac{\eta}{-2\langle q_0,v_\pm\rangle}+O(\eta^2).
\]
The second expansion now shows that \(\pm\mathcal D(f_\pm)<0\).
Both profiles remain positive for small \(\eta\) since \(v_\pm\) have
compact support. By evenness \(x_E(0)=x_M(0)=0\),
and for the solution with initial~data~\(f_\pm\),
\[
 (x_M-x_E)'(0)=-\frac{\mathcal D(f_\pm)}{2E(f_\pm)},\qquad
 \pm(x_M-x_E)'(0)>0 .
\]
Normalizing as in \eqref{eq:fiber} equalizes the energies and preserves
both signs, since
\(\mathcal D(\ell^{1/2}u(\ell\,\cdot))=\ell^4\mathcal D(u)\).

\paragraph{A nonlinear comparison of mass and energy.}
Thus mass and energy do not determine the sign of \((x_M-x_E)'(0)\).
We therefore compare the cumulative distributions \(s\) and \(r\)
defined in \eqref{eq:ranks}.
For \(0<s<\pi\) and \(0\le r\le\pi\), set
\begin{equation}
 b=(1+(r-s)\cot s)^{-1/2},\qquad
 p=\frac{b(r-s)}{1+b}.
 \label{eq:bp}
\end{equation}
The tangent line to the sine curve at \(s\) satisfies
\(\sin s+(r-s)\cos s\ge\sin r\), with strict inequality for
\(r\ne s\). Hence \(1+(r-s)\cot s>0\) for all \(r\in[0,\pi]\).
Write \(y=p^2\) and \(c=1+y/4\).
To motivate the weight, first consider a Schwartz solution of the
linear Airy equation with \mbox{\(\int u^2=\int u_x^2\)}.~Then
\[
 \frac{\mathrm d}{\mathrm dt}\int x(u^2-u_x^2)
   =3\int(u_{xx}^2-u_x^2)=3\int(u_{xx}+u)^2.
\]
For the nonlinear equation, use \(z^2\) in place of \(e_{\mathrm{n}}\).
On rapidly decaying slices,
\[
 \int x(u^2-z^2)\dd x=\int x(s-r)_x\dd x=-\int(s-r)\dd x .
\]
We seek a density that agrees with \(s-r\) to first order at \(r=s\).
Consider the tangent line to \(\sin r/\sin s\) at this point.
Integrating its reciprocal square root gives
\[
 \int_s^r b(s,\rho)\dd\rho
   =\frac{2(r-s)}{1+\sqrt{1+(r-s)\cot s}}
   =2p=(r-s)+O_s((r-s)^2).
\]
The weight \(-2p\) has the required first-order behavior, but one
of the quadratic forms in the flux identity loses positivity near
the boundary (Appendix~\ref{sec:uncorrected}). We therefore add
the cubic term chosen in Appendix~\ref{sec:cubic} and set
\begin{equation}
 \B(s,r)=-2p-p^3/6,\qquad n=-\B_r=b(1+p^2/4)=bc .
 \label{eq:weight}
\end{equation}
Here we used \(2p_r=b\).
The bound \(|p|\le|r-s|\le\pi\) implies \(|\B|\lesssim|r-s|\).
Near the endpoints we also need the estimate
\begin{equation}
 |\B|\lesssim\sqrt{\min(s,\pi-s)} .
 \label{eq:smallB}
\end{equation}
For \(0<s\le\pi/4\),
\[
 |p|\le
 \begin{cases}
 s,&r\le s,\\
 \sqrt{(r-s)/\cot s},&r>s
 \end{cases}
 \quad\lesssim\sqrt s .
\]
By the symmetry \(p(\pi-s,\pi-r)=-p(s,r)\), the same bound holds at the
other endpoint with \(s\) replaced by \(\pi-s\).
Since \eqref{eq:smallB} is uniform in \(r\), setting
\(\B(0,r)=\B(\pi,r)=0\) makes \(\B\) continuous on \([0,\pi]^2\).

Along a solution, we keep the notation
\(\B_u(t,x)=\B(s(t,x),r(t,x))\), with \(\B_u(t)=\B_u(t,\cdot)\); the partial derivatives
\(\B_s,\B_r\) always refer to the weight itself.
To localize the identity for \(\B_u\), we retain two nonnegative terms
in the interior and a divergence term in the flux near the endpoints.
\begin{pro}[Local monotonicity]\label{prop:flux}
Suppose \(m<\pi\) and \(u(t)\) satisfies \eqref{eq:normalized} and \eqref{eq:fiber}. Assume \(u\in C_tH^5_x\cap C_t^1H^2_x\). There are smooth functions \(H,J,A_0,\widehat K,\widehat C\) of \(s,r\) on the open square with \(H(s,s)=0\) such that
\begin{equation}
 -\partial_t\B_u+\partial_x\F=\Phi,
 \label{eq:production}
\end{equation}
where the flux is
\[
 \F=(nz^2)_x+3H+Juz+A_0u^4+\widehat K u^2z^2+\widehat C z^4 .
\]
For every compact \(J_0\subset(0,\pi)\) there is \(c(J_0)>0\) such that
\begin{equation}
 \Phi\ge c(J_0)\big((s-r)^2u^2+u^4z^2+z^6\big)
 \quad\text{when }s\in J_0,\quad 0<r<\pi .
 \label{eq:positive}
\end{equation}
Thus \(\Phi\ge0\) everywhere. In the region \(0<s\le s_0<\pi/2\), \(0<r<\pi\), the following estimates hold with constants depending only on \(s_0\),
\begin{equation}
 \begin{gathered}
 |H|\lesssim |r-s|/b,\qquad |J|\lesssim 1+b^{-1},\qquad
 |A_0|\lesssim(1+b^{-1})/s,\\
 n\lesssim b,\qquad |\widehat K|\lesssim b/s,\qquad
 |\widehat C|\lesssim s(b+b^4).
 \end{gathered}
 \label{eq:coeftail}
\end{equation}
The same bounds hold at the other end with \((s,r)\) replaced by \((\pi-s,\pi-r)\).
\end{pro}

Appendix~\ref{sec:build} constructs \(\F\) and decomposes \(\Phi\)
into two quadratic forms and a scalar term. Appendix~\ref{sec:sign}
establishes the positivity estimates for these terms.

\subsection{Local production and boundary flux}\label{sec:window}
Either \((s-r)^2u^2\) or \(u^4z^2\) in \eqref{eq:positive} can have
a small integral. On an interval of fixed length containing more than
\(7/8\) of the mass, the integral of their sum has a positive lower
bound uniform as \(m\uparrow\pi\).

\begin{lem}\label{lem:window}
Fix \(0<m_0<\pi\) and \(0<L<\infty\), and write \(J=[\pi/2-m_0/8,\pi/2+m_0/8]\). Suppose \eqref{eq:fiber} holds with \(m_0\le m\le\pi\). If \(I\) has length \(L\) and \(\int_I u^2>7m/8\), then
\begin{equation}
 \int_{I\cap\{s\in J\}}\big((s-r)^2u^2+u^4z^2\big)\dd x\ge c(m_0,L)>0 .
 \label{eq:price}
\end{equation}
For \(m<\pi\) this gives \(\int_I\Phi\ge c'(m_0,L)>0\) on every smooth slice.
\end{lem}
\begin{proof}
Write \(I=(x_1,x_2)\) up to endpoints. The mass assumption implies
\[
 s(x_1)\le\tfrac\pi2-\tfrac{3m}8<\inf J,\qquad
 s(x_2)\ge\tfrac\pi2+\tfrac{3m}8>\sup J .
\]
By the last identity in the proof of Lemma~\ref{lem:rank}, we may
regard \(r\) as an absolutely continuous function of \(s\).
In this coordinate the left side of \eqref{eq:price} is \(D_1+D_2\), where
\[
 D_1=\int_J(s-r(s))^2\dd s,\qquad D_2=\int_J q^2\dd r .
\]
Let \(J'\) and \(J''\) be concentric with \(J\), of lengths
\(|J|/2\) and \(3|J|/4\). If \(s_0\in J''\) and
\(\pm(r(s_0)-s_0)\ge\varepsilon\) for \(0<\varepsilon\le|J|/4\),
monotonicity of the energy coordinate implies
\[
 \pm\big(r(s_0\pm t)-(s_0\pm t)\big)\ge\varepsilon-t
 \quad(0\le t\le\varepsilon/2).
\]
Squaring and integrating over this interval, we obtain \(D_1\ge\varepsilon^3/8\).

To bound \(D_2\), we first locate a point \(s_*\in J'\) with
\(q(s_*)\ge A:=|J'|/L\). Such a point exists since
\[
 |J'|=\int_{I\cap\{s\in J'\}}u^2\dd x\le L\max_{J'}q .
\]
Put \(\kappa=\min_J\sin s\) and \(f=q/\sin s\). By Lemma~\ref{lem:rank},
\[
 \int_J\sin^2s\,|f_s|^2\dd s
 =4\int_{\{s\in J\}}z^2\dd x\le4\pi .
\]
By Cauchy--Schwarz, the quotient satisfies
\[
 |f(s)-f(t)|\le 2\sqrt\pi\,\kappa^{-1}|s-t|^{1/2}\qquad(s,t\in J).
\]
Choose \(\rho=\min\{|J|/8,\kappa^2 A^2/(16\pi)\}\).
On \([a,b]=[s_*-\rho,s_*+\rho]\subset J''\) we have \(f\ge A/2\)
and hence \(q\ge\kappa A/2\).

If \(D_1<\rho^3/64\), the first estimate with \(\varepsilon=\rho/2\)
forces \(\|r-\mathrm{id}\|_{L^\infty(J'')}<\rho/2\). Consequently,
\[
 D_2\ge(\kappa A/2)^2(r(b)-r(a))\ge(\kappa A/2)^2\rho .
\]
This proves \eqref{eq:price}. For \(m<\pi\), apply \eqref{eq:positive}
on \(J\) and use \(\Phi\ge0\) elsewhere.
\end{proof}

When we localize the monotonicity formula, the derivative of the
cutoff introduces a boundary term. We control it by the mass on
the corresponding exterior half-line.
\begin{lem}\label{lem:edge}
Let \(D\) be either exterior half-line. Fix \(m_0>0\) and \(C_0<\infty\).
On a time slice as in Proposition~\ref{prop:flux}, assume
\(m_0\le m<\pi\), \(\|u\|_{H^2(D)}\le C_0\) and \(\int_D u^2\le\varepsilon\).
For \(\varepsilon>0\) sufficiently small in terms of \(m_0,C_0\), we have
\begin{equation}
 \begin{gathered}
 \sup_D |\B_u|\lesssim\sqrt\varepsilon,\\
 \left|\int_D\psi\F\right|\lesssim\varepsilon^{1/4}
     \big(\|\psi'\|_1+\|\psi\|_1+\|\psi\|_\infty\big)
 \quad(\psi\in C_c^\infty(D)).
 \end{gathered}
 \label{eq:edge}
\end{equation}
The constants depend only on \(m_0,C_0\). The density bound holds also for \(H^2(D)\) slices of \(H^1\) states satisfying \eqref{eq:fiber}, including \(m=\pi\).
\end{lem}
\begin{proof}
It suffices to treat the left half-line \(D\). For \(x\in D\) put
\[
 d=s-\delta=\int_{-\infty}^x u^2\dd y\le\varepsilon,\qquad
 e=r-\delta=\int_{-\infty}^x z^2\dd y .
\]
If \(\varepsilon\le m_0/4\), then \(s\le s_0=\pi/2-m_0/4\).
We first show that
\begin{equation}
 |u|\lesssim d^{3/8},\qquad |u_x|+|z|\lesssim d^{1/8},\qquad
 e\le\int_{-\infty}^x u_x^2\lesssim\sqrt d .
 \label{eq:oneend}
\end{equation}
Write \(\|\cdot\|_{2,x}\) for the \(L^2\) norm on \((-\infty,x)\).
To apply interpolation on \(\R\), extend \(u\) by
\(\bar u(x+t)=3u(x-t)-2u(x-2t)\) for \(t>0\). Then \(\bar u,\bar u'\)
match at \(x\) and \(\|\bar u^{(j)}\|_2\lesssim\|u^{(j)}\|_{2,x}\)
for \(j=0,2\).
Interpolating on the line, we obtain the trace estimates
\[
 |u(x)|\lesssim\|u\|_{2,x}^{3/4}\|u_{xx}\|_{2,x}^{1/4},\qquad
 |u_x(x)|\lesssim\|u\|_{2,x}^{1/4}\|u_{xx}\|_{2,x}^{3/4}.
\]
Since \(\|u\|_{2,x}=\sqrt d\), we deduce from \eqref{eq:primitive} and interpolation that
\[
 e\le\|u_x\|_{2,x}^2\lesssim\|u\|_{2,x}\|u_{xx}\|_{2,x}\lesssim\sqrt d .
\]
For \(d>0\), the bound \(|hu^3|\lesssim d^{-1}d^{9/8}=d^{1/8}\)
controls \(z\). As for the weight,
\[
 |\B_u|\lesssim|d-e|\lesssim\sqrt d.
\]
All terms vanish when \(d=0\).

For the flux we need the additional control
\begin{equation}
 \|z_x\|_{L^2(D)}\lesssim1,\qquad z^2\lesssim\sqrt e.
 \label{eq:zm}
\end{equation}
On \(D\), let
\[
 \mathfrak M(x)=\sup_{l>0}l^{-1}\int_{x-l}^x |u_{xx}(y)|\dd y
\]
be the one-sided Hardy--Littlewood maximal function of \(|u_{xx}|\).
For \(0\le t\le l\) let \(P(t)=u(x)-tu_x(x)\). By Taylor's formula,
\[
 |u(x-t)-P(t)|\le\int_0^t(t-y)|u_{xx}(x-y)|\dd y\le l^2 \mathfrak M(x).
\]
All norms on affine functions are equivalent on the unit interval. Rescaling, we find
\[
 |u(x)|+l|u_x(x)|\lesssim l^{-1/2}\|P\|_{L^2(0,l)}
     \lesssim\sqrt{d/l}+l^2 \mathfrak M(x).
\]
Choose \(l=(d/\mathfrak M(x)^2)^{1/5}\) when \(d\mathfrak M(x)>0\). If \(\mathfrak M(x)=0\),
let \(l\to\infty\). In either case, for \(d>0\),
\[
 |u|\lesssim d^{2/5}\mathfrak M^{1/5},\qquad
 |u_x|\lesssim d^{1/5}\mathfrak M^{3/5}.
\]
Using \(s\ge d\) to bound the denominators, we see that
\[
 \frac{|u|^5}{s^2}+\frac{u^2|u_x|}{s}\lesssim \mathfrak M .
\]
To estimate the derivative of \(z\), we apply the one-sided maximal inequality \cite{Sawyer} to
\(\mathbf1_D|u_{xx}|\) and conclude that
\begin{align*}
 \|z_x\|_{L^2(D)}
 &=\|u_{xx}+\tfrac12(1+h^2)u^5-\tfrac32hu^2u_x\|_{L^2(D)}\\
 &\lesssim\|u_{xx}\|_{L^2(D)}+\|\mathfrak M\|_{L^2(D)}\lesssim1 .
\end{align*}
The second estimate in \eqref{eq:zm} follows from
\[
 z(x)^2=2\int_{-\infty}^x zz_x\dd y\le 2\sqrt e\,\|z_x\|_{L^2(D)} .
\]

For \(d>0\), the comparisons \(1-s\cot s\asymp s^2\) and
\(\cot s\asymp s^{-1}\) show that
\[
 b^{-2}=1-s\cot s+r\cot s\asymp(s^3+r)/s
      \lesssim1+\sqrt d/s\lesssim d^{-1/2}.
\]
Since \(r\ge e\), we have \(b\sqrt e\lesssim\sqrt s\).
Splitting into two ranges of \(s\), we obtain
\[
 b\sqrt e\lesssim
 \begin{cases}
 \sqrt{2d},&s\le2d,\\
 \sqrt e,&s>2d\quad(r\ge\delta>s/2)
 \end{cases}
 \lesssim d^{1/4}.
\]
From \eqref{eq:coeftail}, \eqref{eq:oneend} and \eqref{eq:zm}
we deduce the pointwise bounds
\begin{gather*}
 |nz^2|+sbz^4\lesssim b\sqrt e\,(1+s\sqrt e)\lesssim d^{1/4},\\
 |H|+|Juz|\lesssim d^{-1/4}(|d-e|+d^{1/2})\lesssim d^{1/4},\\
 |A_0u^4|+|\widehat K u^2z^2|
 \lesssim d^{5/4}/s+d^{3/4}/\sqrt s\lesssim d^{1/4}.
\end{gather*}
For the last term, use \(\dd e=z^2\dd x\) and \(s^3 e/(e+s^3)^2\le1/4\) to estimate
\[
 \int_D sb^4 z^4\dd x
 \lesssim \int_D\frac{s^3\sqrt e}{(e+s^3)^2}\dd e
 \lesssim \int_0^{C\sqrt\varepsilon}e^{-1/2}\dd e
 \lesssim \varepsilon^{1/4}.
\]
Finally we integrate the divergence term in the flux of \eqref{eq:production}
by parts to obtain
\[
 \left|\int_D\psi\F\right|
 \le\|\psi'\|_1\|nz^2\|_{L^\infty(D)}
     +C\varepsilon^{1/4}\|\psi\|_1
     +C\|\psi\|_\infty\int_D sb^4z^4\dd x .
\]
This proves \eqref{eq:edge}. For the right half-line, reflect \((s,r,z)\) to
\((\pi-s,\pi-r,-z)\).
\end{proof}

\section{Exterior estimates and finite energy}\label{sec:slice}

On the left, the Airy group velocity \(-3\zeta^2\) dictates the choice
of endpoint. We propagate slow modes forward and fast modes backward
in time. We require no prescribed rate of decay for the exterior mass.
These exterior estimates will be used in Section~\ref{sec:rigidity}.

Finally, we average the local mass identity over suitable time
intervals to extract an \(H^1\) profile from an almost
periodic solution. Below the ground-state mass, the scale
reduction of Dodson and Gavrus \cite{DG} supplies such intervals
and we obtain a global almost periodic solution of the same mass.

\subsection{Separation of two cones}
For \(A>0\), \(v>0\) write
\[
 \mathcal C(A,v)=\{(t,x): t\ge0,\ x<-A-vt\}.
\]
Fix \(0<v_{\min}<v_{\max}\) and speeds \(v_{\min}\le v_-<v_+\le v_{\max}\) with \(h=v_+-v_-\le1\). Suppose
\[
 R\le A_-<A_+\le C R,\qquad A_+-A_-\ge hR.
\]
Consider the output in \(\mathcal C(A_+,v_+)\).
For the input take a smooth cutoff \(0\le\theta(\tau,y)\le1\)
supported in \(\mathcal C(A_-,v_-)\), with bounded spatial derivatives.
Choose \(\theta=1\) for \(y\le-A_--v_-\tau-1\).
The discarded part is thus supported in \(y\ge-A_--v_-\tau-1\).

Let \(P_-\) be a smooth multiplier with symbol \(p_-\), where
\(0\le p_-\le1\), \(|\partial_\zeta^k p_-|\lesssim_k h^{-k}\), and
\[
 p_-(\zeta)=
 \begin{cases}
  1,&3\zeta^2\le v_-+h/3,\\
  0,&3\zeta^2\ge v_+-h/3 .
 \end{cases}
\]
Set \(P_+=1-P_-\). For \(a\le t\le b\) take \(t_-=a\), \(t_+=b\).
By Duhamel's formula,
\[
 u(t)=\sum_{\pm}\left[\A(t-t_\pm)P_\pm u(t_\pm)
   -\int_{t_\pm}^t\A(t-\tau)P_\pm\partial_x f(u(\tau))\dd\tau\right].
\]
Split each input \(g=u(t_\pm)\) or \(f(u(\tau))\) as
\(g=\theta g+(1-\theta)g\) before applying any spatial derivative.
\begin{lem}\label{lem:discard}
Suppose that \(R\) is sufficiently large and, at all pairs of input and output times under consideration,
\begin{equation}
 h\ge (R+\min(t,\tau))^{-\alpha},\qquad 0\le\alpha<1/2 .
 \label{eq:hypgap}
\end{equation}
A fixed positive constant on the right is harmless. Suppose also that \(\sup_t\|u(t)\|_2\lesssim1\) and that
\begin{equation}
 \sup_{a\ge0,\,b\in\R}\int_a^{a+1}\!\int_b^{b+1} |u|^5\dd x\dd t\lesssim1 ,
 \label{eq:unit}
\end{equation}
with integration restricted to the lifespan. Let \(D_{\rm out}\) denote any
discarded contribution from the endpoint data or the source.
On the output cone, for every \(J>0\),
\[
 |D_{\rm out}(t,x)|+|\partial_xD_{\rm out}(t,x)|\le C_J(R+t+|x|)^{-J}.
\]
Both terms are \(O_J(R^{-J})\) in \(X\) and \(L_t^\infty L_x^2\),
uniformly in the endpoints.
\end{lem}
\begin{proof}
The gap between the cones separates the output \((t,x)\) from the discarded input \((\tau,y)\), so
\[
 d:=x-y\le 1-hR-v_+t+v_-\tau .
\]
Consider the phase \(\phi(\zeta)=d\zeta+(t-\tau)\zeta^3\).
On the support of \(p_-\) for \(\tau\le t\) and of \(1-p_-\) for \(\tau\ge t\),
\begin{align*}
 \phi'(\zeta)&\le
 \begin{cases}
  1-h(R+\tau)-(v_+-3\zeta^2)(t-\tau), &\tau\le t,\\
  1-h(R+t)-(3\zeta^2-v_-)(\tau-t), &\tau\ge t
 \end{cases}\\
 &\le1-h(R+\min(t,\tau))-\tfrac h3|t-\tau|.
\end{align*}
On bounded frequencies the linear term dominates when
\(|d|\gg R+t+\tau\). Thus, with \(D=R+t+\tau+|d|\),
\[
 |\phi'|\gtrsim hD .
\]
Since the higher derivatives of \(\phi\) are \(O(D)\),
\[
 |\partial_\zeta^k(1/\phi')|\lesssim_k (hD)^{-1}h^{-k}.
\]
Let \(b\) be a bounded-frequency amplitude with
\(|\partial_\zeta^k b|\lesssim_k h^{-k}\) and put
\(Lb=-\partial_\zeta(b/(i\phi'))\).
The gain at each integration by parts is governed by
\eqref{eq:hypgap}, since \(h^2D\gtrsim D^{1-2\alpha}\).
After \(N\) integrations by parts,
\[
 \left|\int e^{i\phi}b\dd\zeta\right|
   =\left|\int e^{i\phi}L^N b\dd\zeta\right|
   \lesssim_N(h^2D)^{-N}\lesssim_N D^{-(1-2\alpha)N}.
\]

On a dyadic band \(|\zeta|\asymp K\) at high frequency only the backward propagator
contributes. The phase derivative in \(\zeta/K\) has magnitude at least
\[
 c K\big(|d|+h(R+t)+(\tau-t)K^2\big).
\]
Indeed \(d\le1-h(R+t)+v_-(\tau-t)\) and \(h(R+t)\gg1\). In particular
\[
 \begin{cases}
 h(R+t)\lesssim |d|+v_-(\tau-t),&d\le0,\\
 d+h(R+t)\lesssim v_-(\tau-t),&d>0.
 \end{cases}
\]
In the first case both phase terms have the same sign. In the second,
the \(K^2\) term dominates. Put \(D_K=|d|+h(R+t)+(\tau-t)K^2\gtrsim hD\).
The higher rescaled phase derivatives are \(O(KD_K)\), so
\[
 |\partial_x^j\mathcal K_K|\lesssim_{j,N}K^{1+j}(KD_K)^{-N}.
\]
Summing over the dyadic bands,
\[
 \sum_{K\ge K_0}|\partial_x^j\mathcal K_K|
 \lesssim_N \sum_{K\ge K_0}K^{4-N}(hD)^{-N}
 \lesssim_J D^{-J},\qquad 0\le j\le3 ,
\]
provided \(N>\max(4,J/(1-\alpha))\).

On the discarded region \(R+t+\tau+|x|+|y|\lesssim D\).
With \(B=R+t+|x|\), Cauchy--Schwarz gives
\[
 \int (B+|y|)^{-J-1}|u(\tau,y)|\dd y
    \lesssim_J B^{-J-1/2}\|u(\tau)\|_2 .
\]
For the source, apply \eqref{eq:unit} on each unit box and sum
\[
 \sum_{a\in\mathbb N_0,\ k\in\mathbb Z}
    (B+a+|k|)^{-J-2}\lesssim_J B^{-J}.
\]
For \(q>1\), direct integration shows that
\[
 \|B^{-q}\|_X\lesssim_q R^{3/10-q},\qquad
 \|B^{-q}\|_{L_t^\infty L_x^2}\lesssim_q R^{1/2-q}.
\]
Taking \(q=J+1\) proves the asserted bounds.
For rough inputs, truncate the frequency sum. Absolute convergence on
the output cone identifies the pointwise limit. On compact time intervals,
the truncations converge in distributions by \eqref{eq:linear} and density.
\end{proof}

For a fixed speed gap, the pointwise and norm bounds in
Lemma~\ref{lem:discard} extend to the second output derivative
\(\partial_x^2D_{\rm out}\). Indeed, the kernel bounds
above extend to \(j=3\), allowing two derivatives on the output and
one on the Duhamel source. The same argument applies in the backward
direction to a fixed smooth multiplier supported in
\(3\zeta^2\ge v_-+2\) and equal to one at high frequencies.

\subsection{Spacetime bounds on exterior cones}\label{sec:exterior}
For fixed \(V>0\) and \(R\ge1\), set \(\rho(t)=R+t\) and define
\[
 \Omega_a=\{t\ge0,\ x<-R-Vt-a\rho(t)\}\qquad(0\le a\le1).
\]
Throughout Sections~\ref{sec:exterior}--\ref{sec:exteriorHtwo},
let \(u(t)\) solve \eqref{eq:normalized} on \([0,T_*)\), where
\(0<T_*\le\infty\). Assume \(u\in C_{\rm loc}([0,T_*);H^1)\),
\(\sup_{0\le t<T_*}\|u(t)\|_2\lesssim1\), and the unit box bound
\eqref{eq:unit}. We also impose the exterior bounds
\begin{equation}
 \sup_{0\le t<T_*}\|u(t)\|_{H^1(\Omega_0(t))}\le C_0,\qquad
 \sup_{0\le t<T_*}\|u(t)\|_{L^2(\Omega_0(t))}\le\varepsilon .
 \label{eq:cone-hyp}
\end{equation}
Restrict all cones to the lifespan. The implicit constants and the
thresholds for \(\varepsilon\) and \(R\) may depend on \(C_0,V\), the
mass bound and the bound in \eqref{eq:unit}. Choose \(\varepsilon>0\)
sufficiently small and then \(R\) sufficiently large depending
on \(\varepsilon\).

We first work on short time intervals. Choose \(\beta>1/2\)
close enough to \(1/2\) that \(2\beta-1<(1-\beta)/2\), and fix
\begin{equation}
 2\beta-1<\nu<(1-\beta)/2,\qquad 1-\beta<\alpha<1/2 .
 \label{eq:exponents}
\end{equation}
The first pair controls both cutoff errors. The second makes the speed gaps
summable while preserving the phase estimates of Lemma~\ref{lem:discard}.

\begin{lem}\label{lem:short}
For \(t_0\ge0\) let \(A=R+t_0\), \(H_0=A^\beta\), \(\ell=A^\nu\). On any interval \(J=[t_0,t_0+\tau]\) inside the lifespan with \(0<\tau\le H_0\),
\[
 \|u\|_{X(J\cap\Omega_{1/2})}\lesssim\varepsilon,\qquad
 \|u_x\|_{X(J\cap\Omega_{1/2})}\lesssim1 .
\]
An intersection with a time interval restricts only the time variable.
\end{lem}
\begin{proof}
Write \(b=-R-Vt_0\). Since \(H_0=o(A)\), the strip
\(S=[b-3A/8,b-A/8]\) satisfies, throughout~\(J\),
\[
 \sup\Omega_{1/2}(t)\le b-A/2<\inf S,\qquad
 \sup S<b-A/16<\sup\Omega_0(t).
\]
We first prove the local estimate on \(J\times S\),
\begin{equation}
 \iint_{J\times S}|u_{xx}|^2\dd x\dd t\lesssim A+H_0 .
 \label{eq:localenergy}
\end{equation}
For smooth solutions, the density \(e=u_x^2-u^6/4\) satisfies
\(e_t=-\partial_x j_e\), where
\[
 j_e=2u_x\mathcal R_x-\mathcal R^2
     =e_{xx}-3u_{xx}^2+15u^4u_x^2-9u^{10}/16 .
\]
Choose \(w\) with \(0\le w'\lesssim1\), \(w'=1\) on the strip and
\(w=0\) to the right of a slightly larger strip. Arrange that
\(\operatorname{supp}w\) stays in the exterior throughout \(J\), with
\(\|w\|_\infty\lesssim A\) and \(\|w'''\|_\infty\lesssim A^{-2}\).
Test this conservation law against \(w\). The exterior bound
\eqref{eq:cone-hyp} ensures that
\(\sup_J(\|e\|_{L^1(\Omega_0(t))}+\|u\|_{L^\infty(\Omega_0(t))})\lesssim1\).
Thus, after integration by parts,
\begin{align*}
 3\iint_{J\times\R} w'u_{xx}^2
 &= -\left[\int w e\right]_{\inf J}^{\sup J}
   +\iint_{J\times\R}\big(w''' e+15 w'u^4u_x^2-\tfrac9{16}w'u^{10}\big)\\
 &\lesssim A+(A^{-2}+1)H_0 .
\end{align*}
For smooth approximants \(u_n\to u\) in \(C(J;H^1)\),
\[
 \|u_{xx}\|_{L^2(J\times S)}^2
 \le\liminf_n\|(u_n)_{xx}\|_{L^2(J\times S)}^2\lesssim A+H_0,
\]
which proves \eqref{eq:localenergy}.

Let \(\Sigma_\xi=[\xi-\ell,\xi+\ell]\) range over the strip, with
admissible centers \(\xi\in B\), \(|B|\asymp A\).
Since \(\int_B\mathbf1_{\Sigma_\xi}(x)\dd\xi\le2\ell\),
Fubini's theorem and \eqref{eq:localenergy} imply
\[
 \frac1{|B|}\int_B\!\iint_{J\times\Sigma_\xi}
 \left(\frac{A(u^2+u_x^2)}{\ell H_0}+\frac{u_{xx}^2}{\ell}\right)
 \dd x\dd t\dd\xi
 \lesssim 1+\frac{A+H_0}{A}\lesssim1 .
\]
Some \(\Sigma=\Sigma_\xi\) therefore satisfies both bounds
\begin{equation}
 \iint_{J\times\Sigma}(u^2+u_x^2)\lesssim\ell H_0/A,\qquad
 \iint_{J\times\Sigma}u_{xx}^2\lesssim\ell .
 \label{eq:strip}
\end{equation}
Take a fixed cutoff \(\zeta\) decreasing from one to zero in \(\Sigma\),
with \(|\zeta^{(j)}|\lesssim_j\ell^{-j}\). Then \(v=\zeta u\) solves
\[
 v_t+v_{xxx}+\partial_x f(v)=F_0+\partial_x G_0 ,
\]
where
\[
 F_0=\zeta'''u+\zeta'f(u),\qquad
 G_0=3\zeta'u_x+f(v)-\zeta f(u).
\]
For \(g\) supported on \(J\times\Sigma\), write
\(\|g\|_{2,2}=\|g\|_{L^2(J\times\Sigma)}\). Then
\[
 \|g\|_{L_t^1L_x^2}\le H_0^{1/2}\|g\|_{2,2},\qquad
 \|g\|_{\N(J)}\le (2\ell)^{1/2}\|g\|_{2,2}.
\]
The exterior \(H^1\) bound controls \(\|u(t)\|_{L^\infty(\Sigma)}\)
uniformly on \(J\), so
\[
 |F_0|+|\partial_x F_0|\lesssim
 (\ell^{-3}+\ell^{-1})(|u|+|u_x|).
\]
For \(G_0\), the identity \(f(v)-\zeta f(u)=(\zeta^5-\zeta)f(u)\) implies
\begin{gather*}
 |G_0|\lesssim\ell^{-1}|u_x|+|u|,\\
 |\partial_xG_0|\lesssim\ell^{-1}|u_{xx}|+(1+\ell^{-2})|u_x|+\ell^{-1}|u|.
\end{gather*}
Only the highest derivative requires the second estimate in
\eqref{eq:strip}. Indeed,
\[
 \ell^{-1}\|\mathbf1_{\Sigma}u_{xx}\|_{\N(J)}
 \lesssim\ell^{-1/2}\|u_{xx}\|_{2,2}\lesssim1 .
\]
For the lower derivatives the first estimate in \eqref{eq:strip}
suffices. This proves \(\|\partial_xG_0\|_{\N(J)}\lesssim1\).
The two error terms themselves satisfy the sharper bounds
\begin{equation}
 \begin{gathered}
 \|F_0\|_{L^1_tH_x^1}
 \lesssim H_0(\ell^{-5/2}+\ell^{-1/2})A^{-1/2}\lesssim A^{\beta-(1+\nu)/2},\\
 \|G_0\|_{\N(J)}\lesssim(1+\ell)\sqrt{H_0/A}\lesssim A^{\nu-(1-\beta)/2} .
 \end{gathered}
 \label{eq:errors}
\end{equation}
By \eqref{eq:exponents} both powers of \(A\) in \eqref{eq:errors} are negative.
Thus for large \(R\),
\[
 \|F_0\|_{L_t^1H_x^1}+\|G_0\|_{\N(J)}\le\varepsilon .
\]
As \(\|v(t_0)\|_2\le\varepsilon\) and \(\|v(t_0)\|_{H^1}\lesssim1\),
\eqref{eq:linear} on any initial subinterval \(J'\subset J\) reads
\begin{gather*}
 \|v\|_{X(J')}\le C\varepsilon+C\|v\|_{X(J')}^5,\\
 \|v_x\|_{X(J')}\le C+C\|v\|_{X(J')}^4\|v_x\|_{X(J')}.
\end{gather*}
By \eqref{eq:dxsmall} and a finite partition, \(u_x\in X(J)\).
Thus both norms of \(v=\zeta u\) on the left are finite and vary
continuously with the right endpoint of \(J'\).
If \(C(2C\varepsilon)^4\le1/4\), the first stays below \(2C\varepsilon\).
Since \(\|v\|_{X(J)}\le2C\varepsilon\), we can absorb the last term in the second inequality, so
\[
 \|v_x\|_{X(J)}\le C\big(1-C(2C\varepsilon)^4\big)^{-1}\le2C.
\]
On \(J\cap\Omega_{1/2}\), \(v=u\).
\end{proof}

We now combine the short-time bounds on \(\Omega_{1/2}\) with
the separation estimate of Lemma~\ref{lem:discard} to control
the \(X\) norms on \(\Omega_1\) over the entire forward lifespan.
\begin{pro}\label{prop:cone}
Under the assumptions at the beginning of this subsection,
\begin{equation}
 \|u\|_{X(\Omega_1)}\lesssim\varepsilon,\qquad
 \|u_x\|_{X(\Omega_1)}\lesssim1.
 \label{eq:coneX}
\end{equation}
\end{pro}
\begin{proof}
Starting with \(t_0=0\), set \(\rho_j=R+t_j\) and
\(t_{j+1}=t_j+\rho_j^\beta\). Choose the successive speed~gaps~by
\[
 h_j=\rho_j^{-\alpha},\qquad a_j=\tfrac12+\sum_{i\ge j}h_i .
\]
Since \(\rho_{j+1}/\rho_j\le2\), comparison with an integral shows that
\[
 \sum_{j\ge0}h_j=\sum_{j\ge0}(\rho_{j+1}-\rho_j)\rho_j^{-\alpha-\beta}
 \lesssim\int_R^\infty \rho^{-\alpha-\beta}\dd\rho=o_R(1)
\]
by \eqref{eq:exponents}. In particular \(a_0<1\) for large \(R\).

Fix \(L_0<T_*\) finite. On the truncated cones
\(\mathcal O_j=\Omega_{a_j}\cap\{t_j\le t\le L_0\}\), write
\[
 B_j=\|u\|_{X(\mathcal O_j)},\qquad
 D_j=\|u_x\|_{X(\mathcal O_j)} .
\]
Both norms vanish for \(t_j>L_0\). Otherwise use Lemma~\ref{lem:short}
up to \(\min(t_{j+1},L_0)\). If \(t_{j+1}<L_0\), take
\(\Omega_{a_{j+1}}\) as the input
cone and \(\Omega_{a_j}\) as the output cone. The gaps satisfy
\[
 A_+-A_-=Rh_j,\qquad v_+-v_-=h_j
   \ge (R+\min(t,\tau))^{-\alpha}\qquad(t,\tau\ge t_{j+1}).
\]
Lemma~\ref{lem:discard} thus applies with slow modes starting at
\(t_{j+1}\) and fast modes propagated backwards from \(L_0\).

At \(t_e\in\{t_{j+1},L_0\}\), \eqref{eq:cone-hyp} bounds
\(\|(\theta u)(t_e)\|_2\) by \(\varepsilon\). The product rule yields
\[
 \|\partial_x(\theta u)(t_e)\|_2
 \le\|u_x(t_e)\|_{L^2(\Omega_0(t_e))}+\|\theta_x\|_\infty\varepsilon\lesssim1.
\]
On \(\mathcal O_{j+1}\), H\"older's inequality in space and time implies
\(\|\theta f(u)\|_\N\lesssim B_{j+1}^5\).
The corresponding bound for \(\theta_x f(u)+\theta f'(u)u_x\) is
\[
 \|\partial_x(\theta f(u))\|_\N
      \lesssim B_{j+1}^4(B_{j+1}+D_{j+1}) .
\]
The discarded terms are \(O_J(R^{-J})\) for every
\(J>0\). By \eqref{eq:linear} and the short-time bounds, there are
constants independent of \(j,L_0,R,\varepsilon\) such that
\[
 B_j\le C_1\varepsilon+C_1B_{j+1}^5,\qquad
 D_j\le C_2+C_2 B_{j+1}^4(B_{j+1}+D_{j+1}).
\]
Choose \(\varepsilon\) so small that, with \(B_*=2C_1\varepsilon\),
\[
 B_*^5\le\varepsilon,\qquad B_*^4(B_*+2C_2)\le1 .
\]
Starting with \((B_j,D_j)=(0,0)\) for \(t_j>L_0\), iterate
\[
 B_{j+1}\le B_*,\quad D_{j+1}\le2C_2
 \quad\Longrightarrow\quad
 \begin{cases}
 B_j\le C_1(\varepsilon+B_*^5)\le B_*,\\
 D_j\le C_2[1+B_*^4(B_*+2C_2)]\le2C_2.
 \end{cases}
\]
Since \(\Omega_1\subset\Omega_{a_0}\), monotone convergence as
\(L_0\uparrow T_*\) proves \eqref{eq:coneX}.
\end{proof}

\subsection{An extra derivative outside the center}\label{sec:exteriorHtwo}
At the threshold, Lemma~\ref{lem:edge} requires a second spatial
derivative in the exterior. We obtain it without a moment assumption,
whether \(T_*\) is finite or infinite.

\begin{lem}\label{lem:exterior2}
In addition to the hypotheses of Proposition~\ref{prop:cone}, assume
that \(\A(-t)u(t)\rightharpoonup0\) in \(L^2\) as \(t\uparrow T_*\).
Then \(\|u(0)\|_{H^2(x<-6R)}\lesssim_V 1\), with the same dependence
on the fixed bounds as in Section~\ref{sec:exterior}.
\end{lem}
\begin{proof}
Extend the notation \(\Omega_a\) to \(a=2\). On \(\Omega_2\) we claim
\begin{equation}
 \|u_x\|_{L_x^\infty L_t^2}+\|u_{xx}\|_{L_x^\infty L_t^2}
       +\|u\|_{L_x^4L_t^\infty}\lesssim_V 1 .
 \label{eq:extrakato}
\end{equation}
Fix \(0<L_0<T_*\) finite. Split the frequencies between
speeds \(V+1\) and \(V+2\), retaining the inputs in \(\Omega_1\)
as in Lemma~\ref{lem:discard}. For the retained data \(h\) and
source \(G\), \eqref{eq:cone-hyp} and \eqref{eq:coneX} imply
\[
 \|h\|_{H^1}+\|G\|_{\N}+\|\partial_xG\|_{\N}\lesssim_V1.
\]
We apply the Airy estimates to each retained term on the whole
spatial line before restricting the resulting norms to \(\Omega_2\).
For \(v_t+v_{xxx}=\partial_x G\), the smoothing and maximal estimates
\cite[Section~2]{KKSV} give
\[
 \|v_x\|_{L_x^\infty L_t^2}+
 \||\partial_x|^{-1/4}v\|_{L_x^4L_t^\infty}
 \lesssim \|v(t_e)\|_2+\|G\|_{\N}.
\]
Apply this to \(v,\partial_x v\) and \(|\partial_x|^{1/4}v\).
The low-frequency cutoff has an integrable kernel, and the complementary
cutoff has kernel equal to a Dirac mass minus that kernel. Both are
therefore bounded on \(\N\). For the source, insert
\(\|G(\cdot,\cdot+h)-G\|_\N\le\min(2\|G\|_\N,|h|\|\partial_xG\|_\N)\)
into the difference formula to obtain
\[
 \||\partial_x|^{1/4}G\|_\N
 \lesssim\int_{\R}\frac{\|G(\cdot,\cdot+h)-G\|_\N}{|h|^{5/4}}\dd h
 \lesssim\|G\|_\N+\|\partial_xG\|_\N ,
\]
where we split at \(|h|=1\). For the discarded terms we use the
fixed-gap kernel estimate following Lemma~\ref{lem:discard},
with up to two spatial derivatives on the output.
This proves \eqref{eq:extrakato} uniformly as \(L_0\uparrow T_*\).

On \(\Omega_2\), interpolation with \eqref{eq:coneX} yields
\[
 \|u_x\|_{L_x^8L_t^4}
 \le \|u_x\|_{L_x^5L_t^{10}}^{5/8}
      \|u_x\|_{L_x^\infty L_t^2}^{3/8}\lesssim_V1 .
\]
H\"older's inequality on this cone now implies
\[
 \|u^4u_{xx}\|_{\N(\Omega_2)}+\|u^3u_x^2\|_{\N(\Omega_2)}
 \lesssim \|u\|_{L_x^4L_t^\infty}^4\|u_{xx}\|_{L_x^\infty L_t^2}
      +\|u\|_{L_x^4L_t^\infty}^3\|u_x\|_{L_x^8L_t^4}^2\lesssim_V 1 .
\]
Take a smooth cutoff
\(\theta\) supported in \(\Omega_2\), with \(\theta=1\) for
\(x\le-3R-(V+2)t-1\). Then
\[
 \partial_x^2(\theta f(u))
   =\theta_{xx}f(u)+2\theta_xf'(u)u_x
      +\theta\big(f''(u)u_x^2+f'(u)u_{xx}\big).
\]
The preceding H\"older estimate controls both terms in parentheses.
The terms in which a
derivative falls on \(\theta\) are covered by~\eqref{eq:coneX}.
Altogether,
\[
 \sum_{j=0}^2\|\partial_x^j(\theta f(u))\|_{\N}
   \lesssim_V 1+\|u\|_{X(\Omega_2)}^5
      +\|u\|_{X(\Omega_2)}^4\|u_x\|_{X(\Omega_2)}\lesssim_V1 .
\]

Let \(P\) be a fixed smooth high-frequency multiplier supported in \(3\zeta^2\ge V+4\), equal to one at large \(|\zeta|\). Use the backward formula
\[
 Pu(0)=P\A(-L_0)u(L_0)
       +\int_0^{L_0}\A(-\tau)P\partial_x f(u(\tau))\dd\tau .
\]
For \(\psi\in C_c^\infty((-\infty,-6R))\) and \(0\le j\le2\),
\[
 \langle\partial_x^j P\A(-L_0)u(L_0),\psi\rangle
 =\langle\A(-L_0)u(L_0),P^*(-\partial_x)^j\psi\rangle\to0 .
\]
Dual smoothing for the retained part and the fixed-gap kernel
estimate following Lemma~\ref{lem:discard} for the discarded part imply
\[
 \|\partial_x^j Pu(0)\|_{L^2(x<-6R)}
 \lesssim\|\partial_x^j(\theta f(u))\|_{\N}+O_J(R^{-J}),
 \qquad j=0,1,2 .
\]
Here the input boundary is \(-3R-(V+2)\tau\) and the output time is
zero. For \(j=2\) we use the kernel estimate with two output derivatives
on the discarded source and pass to the limit by weak lower
semicontinuity. Finally, \(\|(1-P)u(0)\|_{H^2}\lesssim_V\|u(0)\|_2\).
\end{proof}

\subsection{Extraction of a finite-energy profile}

Use the interpolated parameters of Section~\ref{sec:localap} and let
\(\dd\sigma=\lambda^{-2}\dd t\). By \eqref{eq:speed}, both the scale
and the center are Lipschitz in this variable, since
\[
 |\partial_\sigma\lambda|+|\partial_\sigma x_c|
   =\tfrac13|(\lambda^3)'(t)|+\lambda^2|x_c'(t)|\lesssim1 .
\]
The next lemma applies also at the ground-state mass.

\begin{lem}\label{lem:timeslice}
Let \(u(t)\) be a nonzero almost periodic solution of \eqref{eq:normalized}
or \eqref{eq:pde} on its maximal lifespan \(I\).
For \(I_j=[a_j,b_j]\Subset I\), set
\(\alpha_j=\sigma(a_j)\), \(\beta_j=\sigma(b_j)\) and
\(L_j=\beta_j-\alpha_j>0\). Suppose that
\begin{equation}
 \lambda(a_j)+\lambda(b_j)=o(L_j).
 \label{eq:goodtimes}
\end{equation}
If measurable sets \(E_j\subset I_j\) satisfy
\(\int_{E_j}\dd\sigma\ge\gamma L_j\) for some fixed \(\gamma>0\),
then there are \(t_j\in E_j\) and \(f_*\in H^1\) of the same mass
as \(u\) such that, along a subsequence,
\[
 f_j:=\lambda(t_j)^{1/2}u(t_j,x_c(t_j)+\lambda(t_j)\,\cdot)
 \longrightarrow f_*\quad\text{in }L^2 .
\]
\end{lem}
\begin{proof}
By the amplitude change in Section~\ref{sec:normalization}, it suffices
to treat \eqref{eq:normalized}. Set \(x_j=x_c(a_j)\).
By \eqref{eq:goodtimes} and Lipschitz continuity,
\[
 \sup_{I_j}(\lambda+|x_c-x_j|)\lesssim L_j .
\]
In particular, \(|I_j|=\int_{\alpha_j}^{\beta_j}\lambda^2\dd\sigma
\lesssim L_j^3\).
Partition \(I_j\) into local intervals \(J_k\) of scale \(\ell_k\)
as in \eqref{eq:local}, with at most two incomplete intervals.
On each full interval, the local spacetime estimate following
\eqref{eq:local} takes the form
\[
 \iint_{J_k\times\R}|u|^6\lesssim\ell_k
 \asymp\ell_k^{-2}|J_k|\asymp\int_{J_k}\lambda^{-2}\dd t .
\]
Each incomplete interval contributes \(O(L_j)\), whence
\[
 \iint_{I_j\times\R}|u|^6
 \lesssim L_j+\sum_{J_k\ {\rm full}}\int_{J_k}\lambda^{-2}\dd t
 \lesssim L_j .
\]

By \eqref{eq:goodtimes} and \eqref{eq:ap} we can choose \(A_j\to\infty\)
slowly enough that
\[
 \max_{t\in\{a_j,b_j\}}
   \int_{|x-x_c(t)|>L_j}|u(t,x)|^2\dd x\le A_j^{-1}.
\]
Choose a smooth weight \(w_R\) with \(w_R(0)=0\),
\(\mathbf1_{[-R,R]}\le w_R'\le\mathbf1_{[-2R,2R]}\) and
\(\|w_R'''\|_\infty\lesssim R^{-2}\).
Set \(w_j(x)=w_{A_jL_j}(x-x_j)\).
At \(t=a_j,b_j\), splitting at \(|x-x_c(t)|=L_j\) gives
\[
 \left|\int w_j u(t)^2\right|
 \lesssim m(L_j+|x_c(t)-x_j|)+A_jL_j\cdot A_j^{-1}\lesssim L_j .
\]
With these estimates, \eqref{eq:rough} becomes
\begin{equation}
 \int_{I_j}\int_{|x-x_j|\le A_jL_j}|u_x|^2\dd x\dd t
 \lesssim L_j+\frac{|I_j|}{(A_jL_j)^2}+\iint_{I_j\times\R}|u|^6
 \lesssim L_j .
 \label{eq:sample}
\end{equation}
Averaging \eqref{eq:sample} over \(E_j\) with respect to
\(\dd\sigma=\lambda^{-2}\dd t\), we choose \(t_j\in E_j\)
such that, with \(\lambda_j=\lambda(t_j)\),
\[
 \lambda_j^2\int_{|x-x_j|\le A_jL_j}|u_x(t_j,x)|^2\dd x
 \lesssim\gamma^{-1}.
\]
By \eqref{eq:ap}, a subsequence of \(f_j\) converges strongly in
\(L^2\) to some \(f_*\) of mass \(m\). For each fixed \(B>0\),
\(|x_c(t_j)-x_j|+B\lambda_j\le A_jL_j\) for large \(j\).
By weak lower semicontinuity on \([-B,B]\),
\[
 \int_{-B}^B|f_*'|^2
 \le\liminf_j\lambda_j^2
 \int_{|x-x_c(t_j)|\le B\lambda_j}|u_x(t_j,x)|^2\dd x
 \lesssim\gamma^{-1}.
\]
The bound is independent of \(B\), so \(f_*\in H^1\).
\end{proof}

Below the ground-state mass, we can choose the intervals in
Lemma~\ref{lem:timeslice} so that the limiting profile generates
a global almost periodic solution.
\begin{lem}\label{lem:sample}
Suppose \eqref{eq:normalized} admits a maximal almost periodic solution
with \(0<m<\pi\). Then it admits a global almost periodic \(H^1\)
solution of the same mass.
\end{lem}
\begin{proof}
We first undo the normalization in Section~\ref{sec:normalization}.
The resulting solution of \eqref{eq:pde} has mass \(\sqrt3\,m/2<M_*\).
Section~\ref{sec:localap} supplies continuous parameters
\(x_c(t)\) and \(1/\lambda(t)\) as in \cite[Definition~1.1]{DG}.
The reduction of Dodson and Gavrus
\cite[Theorem~4.1 and its proof]{DG} then provides an almost periodic
solution on a maximal interval \(I\) whose frequency scale satisfies
\[
 N(t)\ge1\quad(t\in I),\qquad \int_I N(t)^2\dd t=\infty .
\]
This reduction preserves mass. Indeed, time translation, spatial
translation and critical scaling preserve the \(L^2\) norm, and the
profiles in the proof converge strongly in \(L^2\).

Returning to \eqref{eq:normalized}, we obtain a solution \(u(t)\)
of mass \(m\). Interpolation on this orbit yields \eqref{eq:speed}
with \(\lambda(t)\asymp N(t)^{-1}\). Let compact intervals
\(I_j=[a_j,b_j]\) exhaust \(I\). Then
\[
 L_j=\int_{a_j}^{b_j}\lambda(t)^{-2}\dd t\longrightarrow\infty,
 \qquad \lambda(a_j)+\lambda(b_j)\lesssim1 .
\]
Since \eqref{eq:goodtimes} holds, we can apply Lemma~\ref{lem:timeslice}
with \(E_j=I_j\). Let \(f_*\in H^1\) be the resulting limit of mass
\(m\) and write \(\lambda_j=\lambda(t_j)\).

By \eqref{eq:coercive}, the solution \(u_*(t)\) with \(u_*(0)=f_*\)
exists globally. Continuous dependence on each compact time interval
containing zero implies
\[
 \lambda_j^{1/2}u(t_j+\lambda_j^3 t,x_c(t_j)+\lambda_j\,\cdot)
 \longrightarrow u_*(t)\qquad\text{in }C_t L_x^2 .
\]
Fix \(t\), put \(s_j=t_j+\lambda_j^3t\), and write the left-hand
side as \(\ell_j^{-1/2}k_j((\cdot-y_j)/\ell_j)\) with \(k_j\in K\) and
\[
 \ell_j=\frac{\lambda(s_j)}{\lambda_j},\qquad
 y_j=\frac{x_c(s_j)-x_c(t_j)}{\lambda_j}.
\]
If \(\ell_j+\ell_j^{-1}+|y_j|\to\infty\) along a subsequence,
the weak limit would be zero by Section~\ref{sec:localap}, contrary
to \(\|u_*(t)\|_2^2=m\). We may therefore pass to a convergent
subsequence in \(K\times(0,\infty)\times\R\). With the limiting
scale and translation, the rescaled profile of \(u_*(t)\) lies in \(K\).
Since the same compact set \(K\) works for every \(t\), this proves
\eqref{eq:ap} for \(u_*\).
\end{proof}

\section{Scattering and rigidity up to the ground-state mass}\label{sec:rigidity}

\begin{pro}\label{cor:rigid}
No \(H^1\) solution of \eqref{eq:normalized} satisfies both \eqref{eq:fiber} and \eqref{eq:ap} on its maximal \(L^2\) lifespan.
\end{pro}

Suppose such a solution exists. To control the boundary flux in the
local monotonicity formula, we first prove that the mass stays
localized and that \(u(t)\) is uniformly bounded in \(H^2\) away
from the center of concentration.

\subsection{Control of the length scale and the exterior}\label{sec:scale}

\begin{pro}\label{prop:scale}
Let \(u(t)\) be an \(H^1\) solution satisfying \eqref{eq:ap} and
\eqref{eq:fiber} on its maximal \(L^2\) lifespan \(I\).
Choose the locally absolutely continuous parameters \(x_c(t)\) and
\(\lambda(t)>0\) obtained by interpolating \(x_c\) and \(\lambda^3\)
in Section~\ref{sec:localap}, so that \eqref{eq:speed} holds.
Then \(\sup_I\lambda<\infty\), and the mass remains uniformly
localized around \(x_c(t)\),
\[
 \eta(A):=\sup_{t\in I}\int_{|x-x_c(t)|>A}u(t,x)^2\dd x
    \longrightarrow0\quad(A\to\infty).
\]
The center satisfies the one-sided bound
\begin{equation}
 x_c(t)\ge x_c(a)-C(1+t-a) \qquad (a\le t,\ a,t\in I).
 \label{eq:Stight}
\end{equation}
Moreover, for some fixed \(R_0\),
\begin{equation}
 \sup_{t\in I}\|u(t)\|_{H^2(|x-x_c(t)|>R_0)}<\infty .
 \label{eq:uniformext2}
\end{equation}
Together with local smoothing and persistence of regularity, this
exterior estimate implies \(u\in C_{\rm loc}(I;H^2)\).
If \(m<\pi\), then \(\inf_I\lambda>0\) as well, and \(x_c\) is Lipschitz.
\end{pro}
\begin{proof}
For \(t,t+\tau\in I\), \(\tau\ge0\), integration of \eqref{eq:speed}
gives \(\lambda(t+\tau)^3\le\lambda(t)^3+C\tau\). In particular,
\[
 \lambda(t+\tau)\le\lambda(t)+C^{1/3}\tau^{1/3}.
\]
We claim that the displacement to the left satisfies
\begin{equation}
 x_c(t+\tau)\ge x_c(t)-C_0(1+\lambda(t)+\tau).
 \label{eq:motion}
\end{equation}
By compactness we can fix \(A_0\) so that
\(\int_{|x-x_c(t)|\le A_0\lambda(t)}u(t,x)^2\dd x\ge7m/8\) for all \(t\).
Put \mbox{\(a=x_c(t)-A_0\lambda(t)\)} and \(D=C_1(1+\tau)\).
Choose \(C_1\ge\max(1,8C/m)\) in \eqref{eq:leftstep}. Then
\[
 \int_{x<a-D}u(t+\tau,x)^2\dd x
 \le m/8+C\tau/D\le m/4 .
\]
Since \(7m/8>m/4\), the interval about \(x_c(t+\tau)\) of radius
\(A_0\lambda(t+\tau)\) meets \([a-D,\infty)\). Thus
\begin{align*}
 x_c(t+\tau)&\ge a-D-A_0\lambda(t+\tau)\\
 &\ge x_c(t)-2A_0\lambda(t)-C_1(1+\tau)-CA_0\tau^{1/3}.
\end{align*}
This proves \eqref{eq:motion} for both the solution and its space-time reflection.

At both ends of \(I\),
\begin{equation}
 \A(-t)u(t)\rightharpoonup0\quad\text{in }L^2.
 \label{eq:weak}
\end{equation}
Let \(t_n\to T\in\partial I\) in the extended real line and write
\(u(t_n)=g_{\lambda_n,x_c(t_n)}f_n\), where \(\lambda_n=\lambda(t_n)\).
By \eqref{eq:ap}, along a subsequence,
\[
 f_n\to f\text{ in }L^2,\qquad \lambda_n\to\ell\in[0,\infty].
\]
If \(T\) is finite, the local lifespan bound forces
\(c\lambda_n^3\le |T-t_n|\), hence \(\ell=0\).
For \(\ell\in\{0,\infty\}\) and \(0<a<b<\infty\),
\[
 \int_{a<|\xi|<b}|\widehat u(t_n,\xi)|^2\dd\xi
 =\int_{a\lambda_n<|\zeta|<b\lambda_n}|\widehat f_n(\zeta)|^2\dd\zeta
 \longrightarrow0 .
\]
Indeed, the last integral is at most
\(2\|f_n-f\|_2^2+2\int_{a\lambda_n<|\zeta|<b\lambda_n}|\widehat f|^2\dd\zeta\).\par
For tests with \mbox{\(\operatorname{supp}\widehat\varphi\subset\{a<|\xi|<b\}\)},
\[
 |\langle\A(-t_n)u(t_n),\varphi\rangle|
 \le\|\widehat u(t_n)\|_{L^2(a<|\xi|<b)}\|\varphi\|_2\to0 .
\]
If \(0<\ell<\infty\), then \(|t_n|\to\infty\) and
\(u(t_n,\cdot+x_c(t_n))\to g_{\ell,0}f\) in \(L^2\).
Choose \(g\in C_c^\infty\) with \(\|g-g_{\ell,0}f\|_2<\varepsilon\).
For \(\varphi\in\mathcal S(\R)\) and large \(n\), the dispersive estimate gives
\[
 |\langle u(t_n),\A(t_n)\varphi\rangle|
 \le 2\varepsilon\|\varphi\|_2+
 C|t_n|^{-1/3}\|\varphi\|_1\|g\|_1 .
\]
Let \(n\to\infty\) and then \(\varepsilon\downarrow0\).
Since \(\|u(t_n)\|_2=\sqrt m\), density completes the proof of \eqref{eq:weak}.

Fix \(V=C_0+2\). Take \(\varepsilon\) as in Proposition~\ref{prop:cone}
with \(\varepsilon^2\le m/4\). By Lemma~\ref{lem:extgrad} the exterior
\(H^1\) bound is independent of \(\varepsilon\). Choose \(A\) so that
\[
 \sup_{t\in I}\int_{|x-x_c(t)|>A\lambda(t)}u(t,x)^2\dd x
  \le\varepsilon^2 .
\]
Set \(R=\tfrac K6(1+\lambda(t))\). Since
\(AC^{1/3}\tau^{1/3}\le\tau+C_A\), a fixed large \(K\) ensures
\[
 R+V\tau\ge 1+C_0(1+\lambda(t)+\tau)+A\lambda(t+\tau).
\]
For \(v(\tau,x)=u(t+\tau,x_c(t)+x)\), the inclusion
\[
 x<-R-V\tau+1
 \ \Longrightarrow\
 x_c(t)+x<x_c(t+\tau)-A\lambda(t+\tau)
\]
follows from \eqref{eq:motion}. For \(D_\tau=(-\infty,-R-V\tau)\),
the mass bound and Lemma~\ref{lem:extgrad} imply
\[
 \int_{D_\tau+1}v^2\le\varepsilon^2
 \qquad\text{and}\qquad
 \|v(\tau)\|_{H^1(D_\tau)}\lesssim1 .
\]
This verifies \eqref{eq:cone-hyp}. The unit box estimate \eqref{eq:unit}
follows from \eqref{eq:slab}. With \(T_y f(x)=f(x+y)\),
\[
 \A(-\tau)v(\tau)=T_{x_c(t)}\A(t)\big[\A(-t-\tau)u(t+\tau)\big]
 \rightharpoonup0\qquad(\tau\uparrow\sup I-t).
\]
Apply Lemma~\ref{lem:exterior2} to \(v\) and to its reflection
\(v(-\tau,-x)\). Since \(6R=K(1+\lambda(t))\),
\[
 \sup_{t\in I}\|u(t)\|_{H^2(|x-x_c(t)|>K(1+\lambda(t)))}<\infty .
\]
For \(B\ge K\), write \(D_B(t)=\{|x-x_c(t)|>B(1+\lambda(t))\}\).
By interpolation on each half-line and \eqref{eq:ap},
\begin{align*}
 \|u_x(t)\|_{L^2(D_B(t))}^2
 &\lesssim \|u(t)\|_{L^2(D_B(t))}\|u_{xx}(t)\|_{L^2(D_B(t))}\\
 &\lesssim\sup_{f\in K_{\rm orb}}\|f\|_{L^2(|x|>B)}
 \xrightarrow[B\to\infty]{}0 ,
\end{align*}
where \(K_{\rm orb}\) is the compact set of normalized profiles in
\eqref{eq:ap}. The bound is uniform in time, so
\begin{equation}
 \lim_{B\to\infty}\sup_{t\in I}
  \int_{|x-x_c(t)|>B(1+\lambda(t))}|u_x(t,x)|^2\dd x=0 .
 \label{eq:derivativetail}
\end{equation}

Suppose \(\lambda_j=\lambda(t_j)\to\infty\) and set
\(I_j=[t_j,t_j+c\lambda_j^3]\). For \(t\in I_j\), \eqref{eq:local}
ensures
\[
 |x_c(t)-x_c(t_j)|+B(1+\lambda(t))\le K_1\lambda_j
\]
for \(B\) fixed and \(K_1=K_1(B)\) large. Choose \(B\) by
\eqref{eq:derivativetail} and put \(D_j=\{|x-x_c(t_j)|\le K_1\lambda_j\}\).
The energy identity then ensures that
\[
 \inf_{I_j}\int_{D_j}u_x^2
 \ge \inf_{I_j}\big(2E+\tfrac14\|u\|_6^6\big)
       -\sup_{I_j}\int_{D_B(t)}u_x^2\ge m/2 .
\]
Take \(w(x)=\lambda_j W((x-x_c(t_j))/\lambda_j)\) in \eqref{eq:rough},
with \(\mathbf1_{[-K_1,K_1]}\le W'\le\mathbf1_{[-2K_1,2K_1]}\)
smooth. Since \(\|w\|_\infty\lesssim\lambda_j\) and
\(\|w'''\|_\infty\lesssim\lambda_j^{-2}\),
\begin{align*}
 \tfrac12 m c\lambda_j^3
 &\le\int_{I_j}\int_{|x-x_c(t_j)|\le K_1\lambda_j}u_x^2\dd x\dd t\\
 &\lesssim \lambda_j+|I_j|\lambda_j^{-2}+\iint_{I_j\times\R}|u|^6
 \lesssim\lambda_j .
\end{align*}
After division by \(\lambda_j\), the left side diverges as \(\lambda_j\to\infty\)
while the right side stays bounded. We may therefore set \(\Lambda_0=\sup_I\lambda<\infty\)
and take \(R_0=K(1+\Lambda_0)\) in \eqref{eq:uniformext2}. By compactness,
\[
 \eta(A)\le\sup_{f\in K_{\rm orb}}\int_{|y|>A/\Lambda_0}|f(y)|^2\dd y
 \longrightarrow0\qquad(A\to\infty).
\]
By \eqref{eq:motion}, \(x_c(t+\tau)-x_c(t)\ge-C_0(1+\Lambda_0+\tau)\),
which proves \eqref{eq:Stight}.

Now suppose \(m<\pi\) and \(\lambda_j\to0\). For the profiles
\(f_j(y)=\lambda_j^{1/2}u(t_j,x_c(t_j)+\lambda_j y)\),
\eqref{eq:ap} supplies a subsequence on which
\[
 f_j\longrightarrow f\quad\text{in }L^2,\qquad \|f\|_2^2=m .
\]
On the other hand, \eqref{eq:coercive} forces
\(\|f_j'\|_2=\lambda_j\|u_x(t_j)\|_2\to0\).
Since \(f'=0\) in distributions and \(f\in L^2\), the limit vanishes,
contrary to \(m>0\). Since \(\inf_I\lambda>0\), local absolute
continuity and \eqref{eq:speed} imply
\[
 |x_c(t)-x_c(a)|\le\int_a^t |x_c'(v)|\dd v
 \lesssim (\inf_I\lambda)^{-2}(t-a)\qquad (a\le t,\ a,t\in I).
\]

Returning to the full range \(0<m\le\pi\), fix \([a,d]\Subset I\)
and choose \(B>R_0+\sup_{[a,d]}|x_c|\).
On \([-B,B]\), the \(H^1\) bound on \([a,d]\) justifies the local energy
calculation of Lemma~\ref{lem:short}. The exterior estimate covers
the two remaining half-lines, so
\[
 \int_a^d\|u_{xx}\|_2^2\dd t
 \le\int_a^d\int_{-B}^B u_{xx}^2\dd x\dd t+
 (d-a)\sup_{[a,d]}\|u\|_{H^2(|x-x_c(t)|>R_0)}^2<\infty .
\]
In particular \(u(t_*)\in H^2\) for a.e. \(t_*\in[a,d]\).
Starting from any such \(t_*\), persistence of regularity in both
directions ensures that \(u\in C([a,d];H^2)\).
\end{proof}

\subsection{Exclusion of persistent concentration at positive energy}

We retain the notation of Proposition~\ref{prop:scale}. To prove
Proposition~\ref{cor:rigid}, we first estimate the growth of the
localized integral. On each compact time interval we choose a
fixed spatial cutoff that covers the path of the center of concentration.

\begin{lem}\label{lem:bdflux}
Fix \(C_1>0\). There exist \(A_0,c>0\) and a function
\(\omega(A)\to0\) as \(A\to\infty\) such that the following holds
for every \(A\ge A_0\) and every \([a,d]\Subset I\).
Let \(\chi\in C_c^\infty(\R)\) satisfy \(0\le\chi\le1\) and
\[
 \|\chi'\|_1+\|\chi''\|_1+\|\chi'\|_\infty\le C_1,\qquad
 \chi=1\quad\text{on }\bigcup_{t\in[a,d]}[x_c(t)-A,x_c(t)+A].
\]
Then \(\mathcal I_\chi(t)=-\int\chi(x)\B_u(t,x)\dd x\) satisfies
\begin{equation}
 \mathcal I_\chi(d)-\mathcal I_\chi(a)\ge(c-\omega(A))(d-a).
 \label{eq:cutlinear}
\end{equation}
\end{lem}
\begin{proof}
Fix \([a,d]\Subset I\) and choose \(h_j\in C_c^\infty\) with
\(h_j\to u(a)\) in \(H^2\). For \(j\ge2\) sufficiently large, set
\[
 f_j=(1-j^{-1})\frac{\sqrt m}{\|h_j\|_2}h_j,\qquad
 m_j=\|f_j\|_2^2=(1-j^{-1})^2m<\pi .
\]
Since \(f_j\to u(a)\) in \(H^2\), \(E(f_j)\to m/2>0\).
To enforce \(2E(u_j)=m_j\), set
\[
 u_j(a,x)=\ell_j^{1/2}f_j(\ell_jx),\qquad
 \ell_j=\sqrt{\frac{m_j}{2E(f_j)}}\longrightarrow1 .
\]
By continuous dependence in \(H^2\) and persistence of regularity,
\(u_j\in C([a,d];H^5)\cap C^1([a,d];H^2)\) for large \(j\), and
\(e_j:=\sup_{[a,d]}\|u_j-u\|_{H^2}\to0\). Hence
\[
 \sup_{[a,d]}\|u_j^2-u^2\|_1\le(\sqrt{m_j}+\sqrt m)e_j\to0 .
\]
Choose \(L\) with \(\eta(L/2)\le m/16\) and let
\(D_t=\{|x-x_c(t)|\le L/2\}\). As \(\inf_{t\in I}\int_{D_t}u^2\ge15m/16\),
for large \(j\) we have
\[
 \inf_{a\le t\le d}\int_{D_t}u_j^2>7m_j/8 .
\]
Choose \(A_0>\max\{L,2R_0,1\}\) and take \(A\ge A_0\).
We use \(\Phi_j\ge0\) and
Lemma~\ref{lem:window} with \(m_0=m/2\) to deduce
\[
 \int\chi\Phi_j\ge\int_{D_t}\Phi_j\ge c(m/2,L)>0 .
\]
Let \(D\) be either component of \(\{|x-x_c(t)|>A/2\}\).
For \(j\) large enough that \(2e_j^2\le A^{-1}\),
\[
 \int_D u_j^2\le 2\eta(A/2)+2e_j^2,\qquad
 \|u_j\|_{H^2(D)}\le\|u\|_{H^2(D)}+e_j\lesssim1
\]
by \eqref{eq:uniformext2}. Take \(A_0\) large enough that
\(2\eta(A_0/2)+A_0^{-1}\) meets the smallness condition in
Lemma~\ref{lem:edge}. Since \(\chi'=0\) for \(|x-x_c(t)|\le A\),
that lemma applies on each side with \(\psi=\chi'|_D\), giving
\[
 \left|\int\chi'\F_j\right|
 \le C(u,C_1)\big(2\eta(A/2)+A^{-1}\big)^{1/4}=:\omega(A).
\]
The choice of \(j\) may depend on \(A\) and \([a,d]\), whereas
\(c\) and \(\omega\) are uniform over all admissible cutoffs and intervals.
Testing \eqref{eq:production} against \(\chi\) and integrating in time, we obtain
\[
 \left[-\int\chi\B(s_j,r_j)\right]_a^d
   =\int_a^d\left(\int\chi\Phi_j+\int\chi'\F_j\right)\dd t
   \ge(c-\omega(A))(d-a).
\]
Let \(\delta_j=(\pi-m_j)/2\). At \(t=a,d\),
\[
 \|s_j-s\|_\infty
 \le|\delta_j-\delta|+\|u_j^2-u^2\|_1\longrightarrow0 .
\]
Convergence in \(H^2\) also ensures that
\[
 \|u_{j,x}^2-u_x^2\|_1+\|u_j^6-u^6\|_1+\|u_j-u\|_\infty\to0 .
\]
Where \(0<s(x)<\pi\), \eqref{eq:primitive} implies \(r_j(x)\to r(x)\).
By \eqref{eq:bp} and \eqref{eq:weight}, \(\B\) is continuous on
\((0,\pi)\times[0,\pi]\), so \(\B(s_j,r_j)\to\B(s,r)\).
At \(s=0\) or \(s=\pi\), \eqref{eq:smallB} gives
\[
 |\B(s_j,r_j)|\lesssim\min(s_j,\pi-s_j)^{1/2}\to0=\B(s,r).
\]
Since \(\B\) is bounded on the closed square, dominated convergence
at \(t=a,d\) proves \eqref{eq:cutlinear}.
\end{proof}

\paragraph{Rapid motion to the right.}
At the critical mass, the center may travel too far for a cutoff
of width comparable to the length of the time interval. We show
that sustained motion to the right implies enough spatial decay
to remove the cutoff.
\begin{lem}\label{lem:trailing}
Assume \(m=\pi\). Suppose that for all \(T\in I\) and \(\tau\ge0\) with \(T+\tau\in I\) we have
\begin{equation}
 x_c(T+\tau)\ge x_c(T)+2\tau-C_2 .
 \label{eq:future}
\end{equation}
Then uniformly in \(T\) and for all sufficiently large \(R\),
\begin{equation}
 \int_{|x-x_c(T)|>R}u(T,x)^2\dd x\lesssim R^{-4},\qquad
 \int_{|x-x_c(T)|>R}|\B_u(T,x)|\dd x\lesssim R^{-1}.
 \label{eq:trailingtails}
\end{equation}
\end{lem}
\begin{proof}
For a nonnegative weight \(\phi\) with \(C^1\) square root supported in a strip of mass at most \(\varepsilon\),
\begin{equation}
 \int\phi u^6\le8\varepsilon^2\int\phi u_x^2+
                        2\varepsilon^2\int|(\sqrt{\phi})_x|^2u^2 .
 \label{eq:smallstrip}
\end{equation}
To see this, put \(D=\operatorname{supp}\phi\). Integrating from the
left and applying Cauchy--Schwarz, we find
\begin{align*}
 \|\sqrt\phi\,u^2\|_\infty
 &\le\int_D |u|\big(2\sqrt\phi\,|u_x|+|(\sqrt\phi)_x u|\big)\\
 &\le\sqrt\varepsilon\big(2\|\sqrt\phi\,u_x\|_2+\|(\sqrt\phi)_x u\|_2\big).
\end{align*}
A second use of the mass bound yields
\[
 \int\phi u^6
 \le\|u\|_{L^2(D)}^2\|\sqrt\phi\,u^2\|_\infty^2
 \le\varepsilon^2\big(8\|\sqrt\phi\,u_x\|_2^2+2\|(\sqrt\phi)_x u\|_2^2\big).
\]

Translate \((T,x_c(T))\) to \((0,0)\). Take \(g(y)=c(1-y^2)_+^8\)
with integral one and \(\psi(y)=\int_y^\infty g\). For
\(W=(R+t)/4\) and \(y=(x-t+R)/W\), define
\[
 \chi=\psi(y),\qquad \phi=-\chi_x=g(y)/W,\qquad J(t)=\int\chi u^2 .
\]
For \(R\ge4C_2\), the support of \(\chi\) lies to the left of the
center. Indeed, by \eqref{eq:future},
\[
 x_c(t)-\sup\operatorname{supp}\chi(t)
 \ge2t-C_2-(5t/4-3R/4)\ge(t+R)/2 .
\]
Write \(T_+=\sup I\) in the translated coordinates and set
\(\eta_*(b)=\sup_{t\in I}\int_{|x-x_c(t)|>b\lambda(t)}u(t,x)^2\dd x\).
By \eqref{eq:ap} and Proposition~\ref{prop:scale}, \(\eta_*(b)+\eta(b)\to0\) as
\(b\to\infty\). Hence
\[
 0\le J(t)\le
 \begin{cases}
  \eta((t+R)/2),&T_+=\infty,\\
  \eta_*(R/(2\lambda(t))),&T_+<\infty
 \end{cases}
 \quad\xrightarrow[t\uparrow T_+]{}0 ,
\]
since \(c\lambda(t)^3\le T_+-t\) in the second case.
On \(\operatorname{supp}\phi\) we have \(|y|\le1\) and
\(\chi_t=(1+y/4)\phi\ge3\phi/4\). By \eqref{eq:currentmass},
\[
 J'=\int \big(\chi_t+\chi_{xxx}\big)u^2+
                     3\int\phi u_x^2-\tfrac54\int\phi u^6 .
\]
Set \(\varepsilon=\eta(R/2)\). Inserting \eqref{eq:smallstrip} leaves
\(\int\phi u_x^2\) with coefficient \(3-10\varepsilon^2\ge0\)
for large \(R\). To bound the errors we use
\(|g''|+|(\sqrt g)'|^2\lesssim\sqrt g\) and Young's inequality,
\[
 |\chi_{xxx}|+\tfrac52\eta(R/2)^2|(\sqrt\phi)_x|^2
 \le C_0 W^{-3}\sqrt g\le \tfrac12\phi+C W^{-5},
\]
so \(J'\ge\frac14\int\phi u^2-CmW^{-5}\). Integrating up to \(T_+\),
\[
 \int_{x<-5R/4}u(0,x)^2\dd x
 \le J(0)\le Cm\int_0^{T_+}W^{-5}\dd t
 \lesssim\int_0^\infty(R+t)^{-5}\dd t=\frac1{4R^4}.
\]
The reflected center \(\widetilde x_c(t)=-x_c(-t)\) satisfies
\[
 \widetilde x_c(t+\tau)-\widetilde x_c(t)
 =x_c(-t)-x_c(-t-\tau)\ge2\tau-C_2 .
\]
Apply the estimate with \(4R/5\) in place of \(R\) to both
\(u(t,x)\) and \(u(-t,-x)\) to obtain the mass bound in \eqref{eq:trailingtails}.
For \(\delta=0\) the estimate \eqref{eq:smallB} now reads
\[
 |\B_u(0,x)|\lesssim\min(s,\pi-s)^{1/2}
 \le C\left(\int_{|y|\ge |x|}u(0,y)^2\dd y\right)^{1/2}
 \lesssim |x|^{-2}\quad(|x|>R).
\]
Integration over both tails proves \eqref{eq:trailingtails}.
\end{proof}

\begin{proof}[Proof of Proposition~\ref{cor:rigid}]
For \(m<\pi\), Proposition~\ref{prop:scale} ensures \(\inf_I\lambda>0\).
Hence \eqref{eq:local} implies
\[
 [t-c(\inf_I\lambda)^3,t+c(\inf_I\lambda)^3]\subset I\quad(t\in I).
\]
Consequently \(I=\R\). Set \(v_0=1+\|x_c'\|_\infty\) in this case and
\(v_0=2\) when \(m=\pi\).

First suppose there are intervals \([a_j,d_j]\Subset I\) of lengths \(L_j\to\infty\) with
\[
 x_c(d_j)-x_c(a_j)\le v_0 L_j .
\]
This covers \(m<\pi\). For \(a_j\le t\le d_j\),
\eqref{eq:Stight} on \([a_j,t]\) and \([t,d_j]\) implies
\[
 -C(1+L_j)\le x_c(t)-x_c(a_j)
 \le x_c(d_j)-x_c(a_j)+C(1+L_j)\le C_3 L_j
\]
for large \(j\). Choose \(0\le\chi\le1\) smooth and compactly supported,
equal to one on \([-C_3-1,C_3+1]\), increasing \(C_3\) if necessary.
Write \(\chi_j(x)=\chi((x-x_c(a_j))/L_j)\). Then
\[
 \|\chi_j'\|_1=\|\chi'\|_1,\qquad
 \|\chi_j''\|_1+\|\chi_j'\|_\infty
 =L_j^{-1}(\|\chi''\|_1+\|\chi'\|_\infty).
\]
For \(t=a_j,d_j\), split at a sufficiently large fixed distance \(B>R_0\) from \(x_c(t)\).
By \eqref{eq:smallB}, \eqref{eq:uniformext2} and Lemma~\ref{lem:edge},
\[
 |\mathcal I_{\chi_j}(t)|
 \le 2B\|\B_u(t)\|_\infty+\|\chi_j\|_1\sup_{|x-x_c(t)|>B}|\B_u(t,x)|
 \lesssim B+L_j\sqrt{\eta(B)} .
\]
Comparing these bounds with Lemma~\ref{lem:bdflux} for \(A=L_j\), we find
\[
 \tfrac c2\le
 \frac{\mathcal I_{\chi_j}(d_j)-\mathcal I_{\chi_j}(a_j)}{L_j}
 \lesssim \frac B{L_j}+\sqrt{\eta(B)} .
\]
Letting \(j\to\infty\) with \(B\) fixed, we arrive at
\(\tfrac c2\lesssim\sqrt{\eta(B)}\to0\) as \(B\to\infty\), a contradiction.

It remains to treat \(m=\pi\) when \(x_c(t+\tau)-x_c(t)>2\tau\)
for every \(\tau\ge L_0\) with \(t,t+\tau\in I\). Using
\eqref{eq:Stight} for shorter intervals, we have
\[
 x_c(t+\tau)-x_c(t)-2\tau\ge
 \begin{cases}
  0,&\tau\ge L_0,\\
  -C(1+L_0)-2L_0,&0\le\tau<L_0 .
 \end{cases}
\]
For bounded \(I\), simply take \(L_0>|I|\). In either case
\eqref{eq:future} holds. For fixed large \(R\), \eqref{eq:trailingtails}
implies
\[
 \sup_{t\in I}\int_\R|\B_u(t,x)|\dd x\lesssim R+R^{-1} .
\]
In particular \(\mathcal I(t)=-\int_\R\B_u(t,x)\dd x\) is uniformly bounded on \(I\).
To remove the cutoff on \([a,d]\Subset I\), take
\(\chi_A(x)=\chi_0(x/A)\) with \(0\le\chi_0\le1\) smooth, compactly
supported and equal to one on \([-2,2]\). The derivative bounds in
Lemma~\ref{lem:bdflux} are uniform for \(A\ge1\). Thus the lemma
applies for all sufficiently large \(A>\sup_{[a,d]}|x_c|\).
By dominated convergence,
\[
 c(d-a)\le\lim_{A\to\infty}
 [\mathcal I_{\chi_A}(d)-\mathcal I_{\chi_A}(a)]
 =\mathcal I(d)-\mathcal I(a)\le2\|\mathcal I\|_{L^\infty(I)} .
\]
Since the interval was arbitrary, \(|I|<\infty\). Near either endpoint \(T\),
fix \(0<\rho<1<R\) with \(R\) large. Splitting the integral at distances
\(\rho,R\) from the center and using \eqref{eq:smallB} and
\eqref{eq:trailingtails} with \(m=\pi\), we~find
\[
 |\mathcal I(t)|\lesssim \rho+
 R\left(\int_{|x-x_c(t)|>\rho}u(t,x)^2\dd x\right)^{1/2}+R^{-1}.
\]
The middle term vanishes by \eqref{eq:ap}, since
\(\rho/\lambda(t)\to\infty\). Hence
\[
 \limsup_{t\to T}|\mathcal I(t)|\lesssim\rho+R^{-1}.
\]
As \(\rho\) and \(R^{-1}\) tend to zero, we find \(\mathcal I(t)\to0\)
at both endpoints. This is impossible since
\[
 0<c|I|\le\lim_{a\downarrow\inf I,\ d\uparrow\sup I}
       [\mathcal I(d)-\mathcal I(a)]=0 .\qedhere
\]
\end{proof}

\subsection{Scattering below \texorpdfstring{\(M_*\)}{M*} and threshold rigidity in \texorpdfstring{\(H^1\)}{H1}}\label{sec:conclusion}
We return to \eqref{eq:pde}. The uniform bound in
Theorem~\ref{thm:main} will also allow us to apply
Lemma~\ref{lem:endps} at mass \(M_*\).
\begin{proof}[Proof of Theorem~\ref{thm:main}]
In the focusing case, Tao's monotonicity formula \cite{Tao}
can fail below \(M_*\) (see Section~\ref{sec:monotone}).
To rule out persistent concentration, we rely instead on
Proposition~\ref{cor:rigid}, proved using the localized
monotonicity estimate \eqref{eq:cutlinear}.

Suppose \(\mathcal L(M_0)=\infty\) for some \(M_0<M_*\).
After the normalization \eqref{eq:normalized}, the almost periodic
solution of Corollary~\ref{cor:min} has mass
\(m=2\mu/\sqrt3\in(0,\pi)\). Lemma~\ref{lem:sample} furnishes a
global almost periodic \(H^1\) solution \(v\) of the same mass.
The coercive bound \eqref{eq:coercive} ensures that
\[
 2E(v)\ge [1-(m/\pi)^2]\|v_x\|_2^2>0 .
\]
For \(\ell=\sqrt{m/(2E(v))}\), put \(v_\ell(t,x)=\ell^{1/2}v(\ell^3t,\ell x)\).
Then
\[
 \|v_\ell\|_2^2=m,\qquad 2E(v_\ell)=2\ell^2E(v)=m .
\]
The orbit still satisfies \eqref{eq:ap}, contrary to
Proposition~\ref{cor:rigid}.

Thus \(\mathcal L(M_0)<\infty\) for every \(M_0<M_*\).
For \(M(u_0)\le M_0\), the criterion \eqref{eq:scattercriterion}
now implies \(I=\R\) and the existence of
\(u_\pm=\lim_{t\to\pm\infty}\A(-t)u(t)\) in \(L^2\).

For \(H^1\) data, partition either half-line into finitely many
intervals \(I_j\) with \(\|u\|_{X(I_j)}\le\varepsilon\), ordered away
from zero. Let \(t_j\) denote the endpoint closer to zero.
Applying \eqref{eq:dxsmall} on compact subintervals starting at
\(t_j\) and passing to the limit, we obtain
\[
 \|u_x\|_{\mathcal Y(I_j)}
 \le 2C\|u_x(t_j)\|_2\le (2C)^j\|u_0'\|_2
 \qquad(1\le j\le N).
\]
In particular \(u_x\in X(\R)\). Applying dual smoothing to the derivative, we find
\[
 \|\partial_x(\A(-t)u(t)-\A(-s)u(s))\|_2
 \lesssim \|u\|_{X([s,t])}^4\|u_x\|_{X([s,t])}
 \longrightarrow0
\]
as \(s,t\to+\infty\) or \(s,t\to-\infty\).
Thus \(u_\pm\in H^1\) and \(\|u(t)-\A(t)u_\pm\|_{H^1}\to0\).
\end{proof}

We now use the spacetime bound below \(M_*\) to classify
\(H^1\) solutions at the ground-state mass.
\begin{pro}\label{prop:Hone}
Let \(u_0\in H^1\) satisfy \(M(u_0)=M_*\).
Then \(u(t)\) is a solitary wave or scatters in \(H^1\) in at least
one time direction.
\end{pro}
\begin{proof}
Let \(M(u_0)=M_*\) and assume
\[
 \|u\|_{X(I\cap(-\infty,0])}=\|u\|_{X(I\cap[0,\infty))}=\infty .
\]
Write \(\widetilde u=(4/3)^{1/4}u\), so that \(m=\pi\) and
\(E(\widetilde u)=2\mathcal E(u_0)/\sqrt3\ge0\) by \eqref{eq:introGN}.
If \(E=0\), the first part of Lemma~\ref{lem:rank} applies directly
to \(\widetilde u_0\). By \eqref{eq:rank},
\[
 \int_0^\pi(q_s^2-q^2)\dd s=8E=0 .
\]
Equality in the Dirichlet Poincar\'e inequality implies
\(q(s)=k\sin s\), with \(k>0\) since \(q\ge0\) and \(q\not\equiv0\).
Choose \(y\) with \(s(y)=\pi/2\). Wherever \(0<s(x)<\pi\),
\[
 \frac{\dd}{\dd x}\log\tan\frac{s(x)}2
   =\frac{s_x}{\sin s}=k .
\]
Integration from \(y\) gives \(\tan(s(x)/2)=e^{k(x-y)}\).
A finite endpoint would force \(e^{k(x-y)}\) to approach
\(0\) or \(+\infty\), which is impossible. The interval is therefore \(\R\), and
\[
 \widetilde u_0(x)^2=k\sin s(x)=k\,\operatorname{sech}(k(x-y)).
\]
Continuity fixes the sign. In the original variables,
\[
 u_0(x)^2=\frac{\sqrt3\, k}{2\cosh(k(x-y))}
          =Q_{2/k,y}(x)^2,\qquad u_0=\pm Q_{2/k,y}.
\]

Suppose instead that \(E>0\). Theorem~\ref{thm:main} ensures
\[
 \mathcal L(\nu)\le C(\nu)<\infty\qquad(0<\nu<M_*).
\]
Lemma~\ref{lem:endps} now applies at \(\mu=M_*\), so the orbit is precompact
modulo the symmetries. This property is invariant under the rescaling
\[
 v(t,x)=\ell^{1/2}\widetilde u(\ell^3t,\ell x),
 \qquad \ell=\sqrt{\pi/(2E)} .
\]
Since \(2E(v)=\pi=\|v\|_2^2\), this contradicts Proposition~\ref{cor:rigid}.

Every solution outside \(\mathcal Q\) therefore has finite \(X\) norm
in at least one direction. By \eqref{eq:scattercriterion} and the
derivative estimate in the proof of Theorem~\ref{thm:main}, it
scatters in \(H^1\) in that direction. Conversely, for a solitary wave
\(P(t)=\pm Q_{\lambda,y+t/\lambda^2}\),
\[
 \int_{|x-y-t/\lambda^2|<\lambda} P(t,x)^2\dd x
 =\int_{-1}^1Q^2\dd x>0 .
\]
By \eqref{eq:localdecay}, \(P(t)\) scatters in neither direction.
\end{proof}

For even data outside \(\mathcal Q\) under the same hypotheses,
uniqueness implies \(u(-t,-x)=u(t,x)\). The two critical norms
are equal, so the solution scatters in both directions.

\subsection{Rigidity at the ground-state mass for \texorpdfstring{\(L^2\)}{L2} data}\label{sec:motionL2}

To apply Proposition~\ref{prop:Hone} to an \(L^2\) solution, we need
one time at which \(u(t)\in H^1\). We first derive a lower bound
on the displacement of the center of concentration in terms of
the spatial scale. We then use this bound to recover a derivative
on both spatial tails.

Suppose that \(M(u)=M_*\) and that both critical norms are infinite.
Theorem~\ref{thm:main} and Lemma~\ref{lem:endps} give \eqref{eq:ap}.
Use the interpolated parameters of Section~\ref{sec:localap} and write
\[
 \sigma(t)=\int_0^t\lambda(\tau)^{-2}\dd\tau,\qquad
 d(t)=\operatorname{dist}_{L^2}(u(t),\mathcal Q) .
\]
A solitary wave of scale \(\lambda\) travels at speed \(\lambda^{-2}\).
To compare its motion with that of \(u(t)\), we first specify the
soliton parameters whenever \(d(t)\) is small.

\paragraph{Choice of soliton parameters.}
When \(f\) lies close to \(\mathcal Q\) in \(L^2\), we choose
\((\iota,\lambda,z)\) to minimize \(\|f-\iota Q_{\lambda,z}\|_2\).
This is equivalent to maximizing the signed inner product, since
\[
 \|f-\iota Q_{\lambda,z}\|_2^2=\|f\|_2^2+M_*-2\iota(f,Q_{\lambda,z}),
 \qquad \iota\in\{-1,1\}.
\]
At \(f=Q\), equality in Cauchy--Schwarz singles out \((1,1,0)\)
in the variables \((\iota,\lambda,z)\). The correlation tends to zero
as \(\lambda+\lambda^{-1}+|z|\to\infty\), first for bounded functions
of compact support and then by density. Thus there is a strict gap
outside any neighborhood of the unique maximizer.

Set \(T_{\lambda,z}f(y)=\lambda^{1/2}f(z+\lambda y)\) and
\(\Lambda f=\tfrac12 f+yf'\). The two stationarity conditions are
\begin{equation}\label{eq:minorth}
 (\varepsilon,\Lambda Q)=(\varepsilon,Q')=0,\qquad
 \varepsilon=\iota T_{\lambda,z}f-Q .
\end{equation}
These pairings depend smoothly on \((\log\lambda,z)\), since the
change of variables transfers the parameters to the Schwartz test
functions. At \(f=Q\) and \((\iota,\lambda,z)=(1,1,0)\), the
Jacobian is the invertible Gram matrix of \(\Lambda Q,Q'\).
The implicit function theorem gives a unique critical point near
\((1,1,0)\) for \(f\) close to \(Q\). The strict gap and the bound
\(\big|(f-Q,Q_{\lambda,z})\big|\le\|f-Q\|_2\|Q\|_2\)
force the minimum to occur there. By symmetry the parameters are unique
and continuous throughout a fixed \(L^2\) neighborhood of
\(\mathcal Q\). In particular, the sign is constant along any
continuous path in this neighborhood.

\paragraph{Displacement of the center.}
Constants may depend on the compact set \(K\) in \eqref{eq:ap}.

\begin{lem}\label{lem:advance}
For some \(c,C>0\) and all \(a<b\) in \(I\),
\begin{equation}
 x_c(b)-x_c(a)\ge c\big(\sigma(b)-\sigma(a)\big)
                  -C\big(\lambda(a)+\lambda(b)\big).
 \label{eq:advance}
\end{equation}
\end{lem}
\begin{proof}
For \([a,b]\Subset I\), write
\[
 L=\sigma(b)-\sigma(a),\qquad S_0=\lambda(a)+\lambda(b),\qquad
 G_\delta=\int_a^b\mathbf1_{\{d(t)\ge\delta\}}\,\dd\sigma(t).
\]
We first bound the time spent away from the soliton orbit. For
any sequence \([a_j,b_j]\) with \(S_{0,j}=o(L_j)\), we claim that
\begin{equation}
 G_{\delta,j}=o(L_j)\qquad\text{for each fixed }\delta>0 .
 \label{eq:badtime}
\end{equation}
Otherwise, along a subsequence the sets
\(E_j=\{t\in[a_j,b_j]:d(t)\ge\delta\}\) satisfy
\(\int_{E_j}\dd\sigma\ge\gamma L_j\) for some \(\gamma>0\).
Since \(S_{0,j}=o(L_j)\) is precisely \eqref{eq:goodtimes},
Lemma~\ref{lem:timeslice} gives \(t_j\in E_j\) and rescaled profiles
\(f_j\to f_*\) in \(L^2\), with \(f_*\in H^1\) and \(M(f_*)=M_*\).
Translation and critical scaling preserve the distance to \(\mathcal Q\).
Hence
\[
 \operatorname{dist}_{L^2}(f_*,\mathcal Q)
 =\lim_j d(t_j)\ge\delta .
\]
By Proposition~\ref{prop:Hone}, the solution with data \(f_*\)
scatters in at least one time direction. Stability on that half-line
(Lemma~\ref{lem:perturb}) would then bound the corresponding critical
norms for the data \(f_j\). Yet both norms are infinite at every
\(t_j\) and are invariant under rescaling and translation.
This proves \eqref{eq:badtime}.

We now convert \eqref{eq:badtime} into a displacement estimate.
For \(d(t)\le\delta_0'\) with \(\delta_0'>0\) sufficiently small,
choose \(\iota(t),\ell(t),z_0(t)\) so that
\(\|u(t)-\iota(t)Q_{\ell(t),z_0(t)}\|_2=d(t)\)
as above. Compactness implies
\[
 |z_0(t)-x_c(t)|\lesssim\lambda(t),\qquad
 \ell(t)\asymp\lambda(t),
\]
since escaping parameters would make the soliton weakly orthogonal
to the normalized data in \(K\). Elsewhere set \(z_0=x_c\).

Starting at \(a\), take steps \(t'=t+c_1\lambda(t)^3\) as in
\eqref{eq:local}. Write \(\Delta z_0=z_0(t')-z_0(t)\) and
\(\Delta\sigma=\sigma(t')-\sigma(t)\). On each full step,
\[
 \Delta\sigma\asymp\lambda(t),\qquad
 |\Delta z_0|\lesssim\Delta\sigma,\qquad
 d(t)<\delta\ \Longrightarrow\ \Delta z_0\ge c\Delta\sigma
\]
for some fixed \(0<\delta<\delta_0'\).
Indeed, if \(d(t)<\delta\), rescale by \(\ell(t)\) about \(z_0(t)\).
The soliton now moves at unit speed for a time
\(\tau=c_1(\lambda(t)/\ell(t))^3\) in a fixed compact subinterval
of \((0,\infty)\). By stability and continuity of the minimizing
parameters, \(d(t')<\delta_0'\) and
\(\Delta z_0/\ell(t)=\tau+o(1)\) uniformly as \(\delta\to0\).
Since \(\tau\) is bounded away from zero and
\(\ell(t)\asymp\Delta\sigma\), the claimed lower bound follows.

On a step starting with \(d(t)\ge\delta\), uniform continuity of the
local flow on \(K\) keeps \(d\ge\delta/2\) on a fixed initial fraction
of the step. Such steps thus have total \(\sigma\)-length
\(O(G_{\delta/2})\). The last incomplete step and the two endpoint
adjustments cost \(O(S_0)\) by \eqref{eq:local}. Summing, we obtain
\[
 x_c(b)-x_c(a)\ge cL-C(G_{\delta/2}+S_0).
\]
For every \(\epsilon>0\), \eqref{eq:badtime} implies
\(G_{\delta/2}\le\epsilon L+C_\epsilon S_0\).
Otherwise \(\epsilon L_j+jS_{0,j}<G_{\delta/2,j}\le L_j\)
along a sequence. Then \(S_{0,j}=o(L_j)\), in contradiction
with \eqref{eq:badtime}.
Choosing \(C\epsilon<c/2\) proves \eqref{eq:advance}.
\end{proof}

\paragraph{Exterior regularity.}
The displacement estimate keeps the mass small in a distant left
cone. For \(L^2\) data we use only the recursion for \(B_j\) in the
proof of Proposition~\ref{prop:cone}. The following half-line estimate
replaces the short-time \(H^1\) argument of Lemma~\ref{lem:short}.

\begin{lem}\label{lem:halfline}
Let \(J\Subset I\) be an interval of length at most \(A^3\), with \(A>0\).
For sufficiently small \(\varepsilon>0\),
\begin{equation}
 \sup_{t\in J}\|u(t)\|_{L^2(x<b)}\le\varepsilon
 \quad\Longrightarrow\quad
 \|u\|_{X(J\times\{x<b-A\})}\lesssim\varepsilon .
 \label{eq:halfline}
\end{equation}
The reflected assertion holds on the right.
\end{lem}
\begin{proof}
Normalize \(A=1,\ b=0\). At each step we halve the spatial gap,
so the Airy scaling dictates a subdivision into eight time intervals.
With \(\mathcal P_n\) the partition of \(J\) into \(8^n\) equal parts, set
\[
 b_n=-2^{-n},\qquad l_n=b_{n+1}-b_n,\qquad
 B_n=\max_{K\in\mathcal P_n}\|u\|_{X(K\times\{x<b_n\})}.
\]
On \(K\in\mathcal P_n\) introduce \(v(t,x)=l_n^{1/2}
u(\inf K+l_n^3t,b_n+l_n x)\) for \(t\in J'=[0,|K|/l_n^3]\).
By scaling and subadditivity of the square root,
\[
 |J'|\le8,\qquad \sup_{J'}\|v\|_{L^2(x<1)}\le\varepsilon,\qquad
 \|v\|_{X(J'\times\{x<1\})}^5\le8B_{n+1}^5 .
\]

Choose a smooth cutoff \(\zeta\) equal to one for \(x\le0\) and zero
for \(x\ge1\), with \(\operatorname{supp}\zeta'\Subset(0,1)\).
Take \(0\le\varphi\in C_c^\infty(0,1)\) equal to one on a neighborhood
of the convex hull of this support and let \(w(x)=-\int_x^\infty\varphi^2\).
Since \(w\) and \(w'''\) vanish for \(x\ge1\) and \(|J'|\le8\),
\[
 \sup_{t\in J'}\left|\int wv(t)^2\right|
 +\left|\iint_{J'\times\R}w'''v^2\right|
 \lesssim\varepsilon^2 .
\]
By \eqref{eq:reskpv}, \(v\in L_t^2(J';H^1(0,1))\). Since
\(\operatorname{supp}\varphi\Subset(0,1)\), we can apply
\eqref{eq:smallstrip} with \(\phi=\varphi^2\) at almost every time.
The mass on this support is at most \(\varepsilon^2\). Combining
the resulting estimate with \eqref{eq:rough} for \(\kappa=1\), we obtain
\[
 D:=\iint_{J'\times\R}\varphi^2v_x^2
 \lesssim\varepsilon^2+\iint_{J'\times\R}\varphi^2v^6
 \lesssim\varepsilon^2+\varepsilon^4D .
\]
For small \(\varepsilon\) we conclude that \(D\lesssim\varepsilon^2\).
On the interval where \(\varphi=1\), Sobolev interpolation gives
\[
 \|\zeta' v^5\|_{L_t^1L_x^2(J')}
 \lesssim \varepsilon^3\int_{J'}
  \big(\|\varphi v_x\|_2^2+\varepsilon^2\big)\dd t
 \lesssim \varepsilon^5 .
\]
The distributional identity
\[
 (\partial_t+\partial_x^3)(\zeta v)
 =\partial_x(3\zeta' v_x-\zeta v^5)+\zeta'''v+\zeta'v^5
\]
also holds in Duhamel form by uniqueness in \(C_tL^2\).
Apply \eqref{eq:linear} to the divergence term and Minkowski's
inequality to the remaining sources. Since
\(\|\zeta'v_x\|_\N\lesssim D^{1/2}\lesssim\varepsilon\) uniformly in \(K\),
\[
 B_n\le C\big(\varepsilon+B_{n+1}^5\big).
\]
Since \(\|u\|_{X(J)}<\infty\), absolute continuity implies \(B_n\to0\).
For small \(\varepsilon\), the bound \(B_{n+1}\le2C\varepsilon\)
propagates to \(B_n\), and hence to \(B_0\). Reflection in both variables
proves the right half-line estimate.
\end{proof}

\begin{pro}[Rigidity at the ground-state mass]\label{prop:Ltwo}
Every \(L^2\) solution of mass \(M_*\) whose critical norm is infinite
in both time directions is a signed solitary wave.
\end{pro}
\begin{proof}
Continue with the solution in Lemma~\ref{lem:advance}. We verify the
two inputs to the exterior argument and then recover a derivative
by taking spatial differences in the backward Airy formula.

\paragraph{Uniform bounds on unit boxes.}
Fix a closed \(J\Subset I\) of length at most one and \(D=[b,b+1]\).
If the scale exceeds a sufficiently large constant \(K_1\) anywhere
on \(J\), then \eqref{eq:local} covers all of \(J\), whence
\(\iint_{J\times D}|u|^5\le |J|^{1/2}\|u\|_{X(J)}^5\lesssim1\).

Suppose \(\lambda\le K_1\) on \(J\). By \eqref{eq:ap}, for large \(B\),
\[
 \begin{aligned}
 x_c(t)>b+B &\quad\Longrightarrow\quad \|u(t)\|_{L^2(x<b+2)}\le\varepsilon,\\
 x_c(t)<b-B &\quad\Longrightarrow\quad \|u(t)\|_{L^2(x>b-1)}\le\varepsilon .
 \end{aligned}
\]
Let \(a,d\) be the first and last times in \(J\) with
\(|x_c(t)-b|\le B\). Then \eqref{eq:advance} bounds
\(\sigma(d)-\sigma(a)\lesssim B+K_1\).
A full local step \(K_j\) of scale \(\lambda_j\) contributes at most
\[
 |K_j|^{1/2}\|u\|_{X(K_j)}^5
 \lesssim \lambda_j^{3/2}
 \lesssim K_1^{1/2}\int_{K_j}\dd\sigma .
\]
Allowing for the last incomplete step,
\[
 \iint_{[a,d]\times\R}|u|^5
 \lesssim K_1^{1/2}\big(\sigma(d)-\sigma(a)\big)+K_1^{3/2}.
\]
On either remaining interval the center stays on one side of \(D\).
Apply Lemma~\ref{lem:halfline} with \(A=1\) there, or on all of \(J\)
if there is no visit. This proves \eqref{eq:unit} by exhaustion.

\paragraph{Small critical norm in an exterior cone.}
Keep the constant in \eqref{eq:unit} fixed. We may now take a smaller
\(\varepsilon\) in the cone estimates by increasing \(R\).
Fix \(t_0\in I\), set \(v(t,x)=u(t_0+t,x_c(t_0)+x)\) and
\(T_*=T_+-t_0\). Equations \eqref{eq:advance} and \eqref{eq:speed} imply
\[
 \lambda(t_0+t)\le\lambda(t_0)+C t^{1/3},\qquad
 x_c(t_0+t)-x_c(t_0)\ge-C\big(\lambda(t_0)+t^{1/3}\big).
\]
Use \(\Omega_a=\{0\le t<T_*,\ x<-R-t-a(R+t)\}\) for \(0\le a\le3\).
For any fixed \(A\), \(R+t\ge A(\lambda(t_0)+t^{1/3})\) for \(R\)
sufficiently large. Thus \eqref{eq:ap} makes
\(\sup_t\|v(t)\|_{L^2(\Omega_0(t))}\le\varepsilon\).
On a time interval \([t_1,t_1+\tau]\) of length
\(\tau\le(R+t_1)^\beta\), with \(\beta\) as in \eqref{eq:exponents},
use \eqref{eq:halfline} with \(b=-R-t_1-\tau\) and \(A=(R+t_1)/4\).
For large \(R\), the interval has length at most \(A^3\) and
\(\Omega_{1/2}(t)\subset\{x<b-A\}\) throughout it. This proves the
first estimate of Lemma~\ref{lem:short} without any a priori derivative.

We now repeat the \(B_j\) recursion from the proof of Proposition~\ref{prop:cone}.
It uses only the preceding short-time bound, the small exterior
\(L^2\) norm at the two propagation times, \eqref{eq:unit} and
Lemma~\ref{lem:discard}. The coefficient of \(v^5\) only changes a constant.
On each finite truncation, \(B_j\le C\varepsilon+C B_{j+1}^5\)
and \(B_j=0\) for large \(j\). Consequently
\begin{equation}
 \|v\|_{X(\Omega_1)}\lesssim\varepsilon .
 \label{eq:smallrough}
\end{equation}

\paragraph{A derivative in the exterior.}
Denote the sum of \(X\) and \(L^\infty_t L^2_x\) norms restricted to
\(D\) by \(\mathcal W(D)\). The proof of \eqref{eq:weak} uses only compactness
and the local lifespan bound, so
\(\A(-t)v(t)\rightharpoonup0\) as \(t\uparrow T_*\).
The cone boundaries have speeds at most \(4\) in absolute value.
Choose a smooth high-frequency multiplier \(P\), equal to one for
large \(|\xi|\), with \(\inf_{\operatorname{supp}P}3\xi^2>4\).
Thus the frequencies selected by \(P\) travel to the left faster
than every boundary. We propagate them from the future endpoint.
First,
\[
 \|\partial_x(1-P)v\|_{\mathcal W(\Omega_2)}\lesssim1 .
\]
Indeed, split the Airy formula on \([0,L]\), \(L<T_*\), between
the speeds of \(\Omega_1\) and \(\Omega_2\). In the proof of
Lemma~\ref{lem:discard} insert the fixed compactly supported symbol
\(i\xi(1-P(\xi))\) in both propagators. The retained data are bounded
in \(L^2\) and the retained source in \(\N\) by \eqref{eq:smallrough}.
Apply \eqref{eq:linear} and let \(L\uparrow T_*\).

For \(-1<h<0\) set \(\Delta_h v=(v(t,x+h)-v(t,x))/h\). Put
\[
 a_k=2+\frac1{k+1},\qquad \delta_k=a_k-a_{k+1},\qquad
 D_k=\|\Delta_h v\|_{\mathcal W(\Omega_{a_k})}\quad(k\ge0).
\]
These quantities are finite and \(D_k\lesssim |h|^{-1}\), since a
negative shift stays inside each left half-line. We prove, with
constants independent of \(h,k\),
\begin{equation}
 D_k\le C\delta_k^{-N}+C\varepsilon^4 D_{k+1}
 \label{eq:diffiter}
\end{equation}
for one fixed large integer \(N\). For \(w=(1-P)v\), we have
\[
 \Delta_h w(t,x)=\int_0^1 w_x(t,x+\theta h)\dd\theta .
\]
Since \(h<0\), Minkowski's inequality and the bound on \(w_x\) in
\(\Omega_2\) control the low frequencies uniformly in \(h\) and \(k\).
For the high frequencies write
\[
 Pv(t)=\A(t-L)Pv(L)+
       \int_t^L\A(t-\tau)P\partial_x(v^5)(\tau)\dd\tau .
\]
Let \(\theta\) be a smooth cutoff supported in \(\Omega_{a_{k+1}}\),
equal to one at distance at least \(\delta_k/4\) to the left of
its boundary and satisfying \(|\theta_x|\lesssim\delta_k^{-1}\).
The sign of \(h\) ensures that \(x+h\) belongs to the input cone
whenever \(\theta(x)\ne0\) or \(\Delta_h\theta(x)\ne0\). Hence
\begin{align*}
 \Delta_h(\theta v^5)(x)
 &=\theta(x)\Delta_h(v^5)(x)+(\Delta_h\theta)(x)v(x+h)^5,\\
 \|\Delta_h(\theta v^5)\|_\N
 &\lesssim \varepsilon^4D_{k+1}+\delta_k^{-1}\varepsilon^5 .
\end{align*}
Estimate \eqref{eq:linear} controls this part of the integral.
For the discarded part we need only a polynomial loss in the inverse gap.
For \(x\in\Omega_{a_k}(t)\), \(y\) in the discarded region at
\(\tau\ge t\), put \(q=\tau-t,\ d=x-y\). Then
\[
 d\le-\tfrac34\delta_k(R+t)+(1+a_{k+1})q,\qquad
 |d-3q\xi^2|\gtrsim \delta_k(R+t)+|d|+(1+\xi^2)q
\]
on the support of \(P\). The same bound holds at every output point
between \(x+h\) and \(x\), with \(d\) adjusted accordingly.
For a dyadic band of frequency \(K\gtrsim1\), let \(\mathcal K_K\)
be the kernel of \(\A(-q)P\) on that band. Integration by parts in
\(\xi/K\), as in Lemma~\ref{lem:discard}, gives
\[
 |\partial_x^2\mathcal K_K(d)|
 \lesssim_N K^3
 \big[1+K\big(\delta_k(R+t)+|d|+K^2q\big)\big]^{-N}.
\]
The higher derivatives of the phase in that variable are
\(O(K^3q)\). Since \(R+t+\tau+|x|+|y|\lesssim R+t+q+|d|\) on the
discarded region, summing the bands bounds the kernel by
\[
 C_N\delta_k^{-N}(R+t+\tau+|x|+|y|)^{-N}.
\]
The two derivatives account for \(\partial_x\) in the source and
the mean value formula for \(\Delta_h\). Summing over the unit boxes
in \eqref{eq:unit} bounds the discarded difference by
\(C_N\delta_k^{-N}(R+t+|x|)^{2-N}\).
For \(N>3\) the dyadic sum converges and the last weight lies in
\(\mathcal W(\Omega_{a_k})\).

For fixed \(h\) the free term after taking differences tends to zero
in distributions on every compact time interval as \(L\uparrow T_*\),
by the weak endpoint limit. Weak lower semicontinuity in \(X\) and
weak-star lower semicontinuity in \(L_t^\infty L_x^2\), followed by
exhaustion, prove \eqref{eq:diffiter}.
With \(\omega=C\varepsilon^4<1\), iteration at fixed \(h\) gives
\[
 D_0\lesssim\sum_{k=0}^{m-1}\omega^k[(k+1)(k+2)]^N
          +\omega^m|h|^{-1}.
\]
First let \(m\to\infty\), then \(h\uparrow0\). The series converges
independently of \(h\), so
\(\|v_x\|_{\mathcal W(\Omega_3)}\lesssim1\).

Continuity in \(L^2\) and weak lower semicontinuity extend the
exterior derivative bound to \(t=0\) on \(x<-4R\).
Reflect in space and time for the right tail.
On any compact interval \(J\Subset I\) of starting times, both
\(\lambda(t_0)\) and \(|x_c(t_0)|\) are bounded, so one radius works
for all \(t_0\in J\). For some \(R_J<\infty\),
\[
 \sup_{t\in J}\int_{|x|>R_J}|u_x(t,x)|^2\dd x<\infty,\qquad
 \int_J\!\int_{|x|< R_J+1}|u_x(t,x)|^2\dd x\dd t<\infty ,
\]
where the second bound follows from \eqref{eq:rough}. The weak
derivatives agree on the overlap, so \(u(t)\in H^1\) for almost
every \(t\in J\). Since both critical norms are infinite,
Proposition~\ref{prop:Hone} at any such time identifies \(u(t)\)
as a solitary wave.
\end{proof}

\begin{proof}[Proof of Theorem~\ref{thm:threshold}]
If \(u_0\in\mathcal Q\), uniqueness identifies \(u(t)\) with the
corresponding solitary wave. Otherwise, Proposition~\ref{prop:Ltwo}
ensures that the critical norm is finite in at least one time
direction. By \eqref{eq:scattercriterion}, the solution scatters
in \(L^2\) in that direction. For \(H^1\) data the stronger conclusion
follows from Proposition~\ref{prop:Hone}.
\end{proof}

\subsection{From the minimal solution to the exit branch}\label{sec:transfer}
\paragraph{Forward scattering of \(S(t)\).}
Fix \(t_0>0\) and take \(S(t_0)\) as initial data. By \eqref{eq:introS}
and the derivative estimate \eqref{eq:dxsmall} on intervals of small \(X\) norm,
\[
 \lim_{t\downarrow0}\|S_x(t)\|_2=\infty
 \quad\Longrightarrow\quad \|S(t)\|_{X((0,t_0])}=\infty .
\]
Blowup at \(t=0\) rules out the solitary wave alternative.
Proposition~\ref{prop:Hone} therefore implies \eqref{eq:Ssc}.\footnote{For the
one-dimensional quintic NLS, finite-time blowup at the ground-state
mass likewise implies scattering in the opposite time direction
\cite{MerleNLS,Dthreshold}.}

Fix \(0<\alpha_0\ll\alpha^*\ll1\) as in \cite{Acta,MMR} and set
\begin{equation}\label{eq:class}
 \mathscr A_{\alpha_0}=
 \left\{Q+\varepsilon:\ \|\varepsilon\|_{H^1}<\alpha_0,\quad
                 \int_0^\infty x^{10}\varepsilon(x)^2\dd x<1\right\}.
\end{equation}
For \(u_0\in\mathscr A_{\alpha_0}\), let \(t^*\) be the first positive
time, if any, at which
\[
 \inf_{\lambda>0,\,z\in\R}\|u(t^*)-Q_{\lambda,z}\|_2=\alpha^* .
\]
By \eqref{eq:Ssc} and \cite[Corollary~1.5]{MMR}, every solution
on the exit branch scatters forward. We now prove a uniform bound
after exit and identify the limit of the rescaled scattering states
as \(\alpha_0\downarrow0\).

\begin{pro}\label{prop:exit}
For fixed \(\alpha^*\) and sufficiently small \(\alpha_0\), every
solution on the exit branch scatters forward in \(H^1\), with
\begin{equation}\label{eq:post}
 \|u\|_{X([t^*,\infty))}\le C(\alpha^*).
\end{equation}
\end{pro}
\begin{proof}
With the exit parameters \(\lambda^*>0\), \(x^*\in\R\) and
\(\sigma^*>0\) from \cite[Theorem~1.4]{MMR}, set
\[
 V(\tau,x)=(\lambda^*)^{1/2}u\big(t^*+(\lambda^*)^3\tau,x^*+\lambda^*x\big).
\]
Here \(\sigma^*=\sigma^*(\alpha^*)\) is independent of the initial data, and
\begin{equation}
 \|V(0)-S(\sigma^*)\|_2\le\delta_I(\alpha_0),
 \qquad \lim_{\alpha_0\downarrow0}\delta_I(\alpha_0)=0 .
 \label{eq:exitmatch}
\end{equation}
On \(J=[0,\infty)\), let \(W(\tau)=S(\sigma^*+\tau)\). By \eqref{eq:Ssc},
\(B_*=\|W\|_{X(J)}\) is finite and depends only on \(\alpha^*\).
If \(\delta_I(\alpha_0)<\delta(B_*)\), Lemma~\ref{lem:perturb} with
\(G=0\) extends \(V(\tau)\) to all of \(J\) with the stability bound
\begin{equation}
 \|V-W\|_{\mathcal Y(J)}\le C(B_*)\|V(0)-W(0)\|_2
 \le C(B_*)\delta_I(\alpha_0).
 \label{eq:exitstab}
\end{equation}
Invariance of \(X\) under scaling and translation gives
\[
 \|u\|_{X([t^*,\infty))}=\|V\|_{X(J)}
 \le B_*+C(B_*)\delta_I(\alpha_0).
\]
Since the norm is finite on \([0,t^*]\), the derivative estimates
in Section~\ref{sec:conclusion} also give forward scattering in
\(H^1\) for \(u(t)\), \(V(\tau)\) and \(W(\tau)\).

\Needspace{8\baselineskip}
Let \(V_+=\lim_{\tau\to\infty}\A(-\tau)V(\tau)\) be the scattering state
of \(V(\tau)\). For the time translate, \eqref{eq:Ssc} implies
\[
 \A(-\tau)W(\tau)
   =\A(\sigma^*)\A(-\tau-\sigma^*)S(\tau+\sigma^*)
           \longrightarrow \A(\sigma^*)S_+ .
\]
Unitarity transfers the bound in \eqref{eq:exitstab} to the scattering states, so
\begin{equation}
 \|V_+-\A(\sigma^*)S_+\|_2
   =\lim_{\tau\to\infty}\|V(\tau)-W(\tau)\|_2
     \le C(\alpha^*)\|V(0)-S(\sigma^*)\|_2 .
 \label{eq:exitstate}
\end{equation}
By \eqref{eq:exitmatch}, this bound tends to zero as
\(\alpha_0\downarrow0\), uniformly over all exit data,
including those with \(M(u_0)>M_*\).
\end{proof}

\paragraph{Classification in \(\mathscr A_{\alpha_0}\).}
For solutions that remain in the tube, the trichotomy
\cite[Theorems~1.1 and~1.2]{Acta} leaves two possibilities.
In the blowup case, for some nonzero \(u^*\in H^1\) and \(\ell_0>0\),
\[
 u(t)-Q_{\lambda(t),x(t)}\to u^*\quad\text{in }L^2,\qquad
 \lambda(t)\sim\ell_0(T-t),\qquad
 x(t)\sim\frac1{\ell_0^2(T-t)}
 \quad(t\uparrow T).
\]
In particular, \(\|u_x(t)\|_2\sim\|Q'\|_2/(\ell_0(T-t))\).
On the soliton branch, Martel, Merle, Nakanishi and Rapha\"el
\cite[Theorem~1.1]{MMNR} proved the following asymptotics, written
here in our scale convention. For some \(\lambda_\infty>0\),
\(x_\infty\in\R\) and \(w_+\in H^1\),
\[
 u(t)=P(t)+h(t)+o_{H^1}(1),\qquad
 P(t)=Q_{\lambda_\infty,x_\infty+t/\lambda_\infty^2},\qquad
 h(t)=\A(t)w_+ \quad(t\to\infty),
\]
where \(|\lambda_\infty-1|+\|w_+\|_{H^1}\to0\) as \(\alpha_0\downarrow0\).
In our convention the speed is \(\lambda_\infty^{-2}\), since
\(Q_{\lambda,0}''+Q_{\lambda,0}^5=\lambda^{-2}Q_{\lambda,0}\).
These precise asymptotics use the decay assumption in \eqref{eq:class}.

To see why scattering implies exit, fix \(R>0\) and write
\(D_R(t)=\{|x-x_\infty-t/\lambda_\infty^2|<R\}\).
If the soliton branch scattered to \(\A(t)u_+\), then
\eqref{eq:localdecay} would imply
\[
 0<\|Q\|_{L^2(|x|<R/\lambda_\infty)}
 =\|P(t)\|_{L^2(D_R(t))}
 \le\|\A(t)(u_+-w_+)\|_{L^2(D_R(t))}+o(1)\to0 .
\]
Finite-time blowup also precludes scattering. Thus, by
Proposition~\ref{prop:exit}, forward scattering is equivalent to exit.
Relative openness of the blowup set follows from \cite[Theorem~1.1(iii)]{Acta}.
For the scattering set, take \(B=\|u\|_{X([0,\infty))}<\infty\).
By Lemma~\ref{lem:perturb},
\[
 \|v_0-u_0\|_{H^1}<\delta(B)
 \ \Longrightarrow\
 \|v\|_{X([0,\infty))}\le B+C(B)\|v_0-u_0\|_2<\infty .
\]

At mass \(M_*\), every solution in \(\mathscr A_{\alpha_0}\)
scatters forward unless it is a solitary wave.
On the blowup branch, for \(\varphi\in C_c^\infty\),
\[
 |\langle Q_{\lambda(t),x(t)},\varphi\rangle|
 \le\sqrt{\lambda(t)}\|Q\|_1\|\varphi\|_\infty\to0 .
\]
By density, \(Q_{\lambda(t),x(t)}\rightharpoonup0\) in \(L^2\).
The cross term vanishes in the limit, so
\[
 M(u_0)=\lim_{t\uparrow T}\|Q_{\lambda(t),x(t)}+u^*\|_2^2
       =M_*+\|u^*\|_2^2>M_* .
\]

On the soliton branch, local decay \eqref{eq:localdecay} implies
\[
 \limsup_{t\to\infty}|\langle P(t),h(t)\rangle|
 \le \|Q_{\lambda_\infty,0}\|_{L^2(|x|\ge R)}\|w_+\|_2
 \longrightarrow0\qquad(R\to\infty).
\]
Thus \(M(u_0)=M_*+\|w_+\|_2^2\). At mass \(M_*\) the radiation vanishes,
so the \(H^1\) asymptotics and continuity of the energy imply
\[
 \|u(t)-P(t)\|_{H^1}\to0,\qquad
 \mathcal E(u_0)=\lim_{t\to\infty}\mathcal E(P(t))=0 .
\]
The equality case in the proof of Proposition~\ref{prop:Hone}
therefore gives \(u_0=\pm Q_{\lambda,y}\).
The negative sign is impossible in \eqref{eq:class}, since
\(\|Q+Q_{\lambda,y}\|_2^2\ge2M_*>\alpha_0^2\).

In the smaller weighted neighborhood of \cite[Theorem~1.5]{MMNR},
write \(u_0=(1+a)Q+\gamma\) with \(\langle\gamma,Q\rangle=0\).
In the global soliton regime, \(T_+=\infty\) and the solution has
the fixed-scale asymptotics described above as \(t\to+\infty\).
The \(C^1\) graph \(a=a_*(\gamma)\) separates the three regimes as follows.
\[
 \begin{array}{rcl}
 a>a_*(\gamma)&\Longleftrightarrow&\text{finite-time blowup},\\
 a=a_*(\gamma)&\Longleftrightarrow&\text{the global soliton regime},\\
 a<a_*(\gamma)&\Longleftrightarrow&\text{forward scattering}.
 \end{array}
\]

\begin{Remark}\label{rem:post}
By \eqref{eq:exitstab} and the reverse triangle inequality,
\[
 \left|\|u\|_{X([t^*,\infty))}-\|S(t)\|_{X([\sigma^*,\infty))}\right|
 \le C(\alpha^*)\delta_I(\alpha_0)\xrightarrow[\alpha_0\downarrow0]{}0 .
\]
The norm before exit can be arbitrarily large. Consider
\(u_\varepsilon(0)=(1-\varepsilon)Q\). For small \(\varepsilon>0\),
\[
 \varepsilon\|Q\|_{H^1}<\alpha_0
 \qquad\text{and}\qquad
 \varepsilon^2\int_0^\infty x^{10}Q^2\dd x<1 .
\]
Since \(M(u_\varepsilon)=(1-\varepsilon)^2M_*<M_*\),
Theorem~\ref{thm:main} implies forward scattering and hence exit.
On each fixed interval \([0,T]\),
however, continuous dependence ensures that
\[
 \sup_{0\le t\le T}\|u_\varepsilon(t)-Q(\cdot-t)\|_2
 +\|u_\varepsilon-Q(x-t)\|_{X([0,T])}\to0 .
\]
In particular \(t_\varepsilon^*>T\) for small \(\varepsilon\), and
\[
 \liminf_{\varepsilon\downarrow0}\|u_\varepsilon\|_{X([0,t_\varepsilon^*])}
 \ge\|Q(x-t)\|_{X([0,T])}\xrightarrow[T\to\infty]{}\infty .
\]
The same family forces \(C(M_0)\to\infty\) in \eqref{eq:main}
as \(M_0\uparrow M_*\).
\end{Remark}

\section{One-soliton resolution}\label{sec:resolution}

We now prove Theorem~\ref{thm:resolution}. Suppose the mass is
sufficiently close to \(M_*\) and forward scattering fails.
Combining Theorems~\ref{thm:main} and~\ref{thm:threshold} with
compactness, we show that \(u(t)\) stays near \(\mathcal Q\)
for all \(t\) sufficiently close to \(T_+\). We then prove that
the remainder after subtracting the soliton approaches a free
Airy wave in \(L^2\).

\subsection{Entry into the soliton neighborhood}\label{sec:resentry}
At each \(t\in I=(-T_-,T_+)\), consider the critical norms
on the two sides of \(t\). Set
\[
 F_-(t)=\|u\|_{X((-T_-,t])},\qquad
 F_+(t)=\|u\|_{X([t,T_+))} .
\]
We call an endpoint \emph{singular} if the corresponding norm is
infinite for some \(t\in I\). This condition is independent of
the choice of \(t\).

\begin{lem}\label{lem:rescompact}
For each \(\rho_0>0\) there are \(B<\infty\) and \(\delta_0>0\) such that
\begin{equation}\label{eq:rescore}
 M(u)\le M_*+\delta_0,\quad \min\{F_-(t),F_+(t)\}>B
 \quad\Longrightarrow\quad d(t)<\rho_0 .
\end{equation}
\end{lem}
\begin{proof}
Otherwise take \(M(u_n)\le M_*+1/n\) with \(d_n(t_n)\ge \rho_0\)
and \(\min\{F_{-,n}(t_n),F_{+,n}(t_n)\}\to\infty\).
If \(M(u_n)\le M_*-\epsilon\) along a subsequence for some
\(\epsilon>0\), Theorem~\ref{thm:main} would bound both norms.
Thus \(M(u_n)\to M_*\). The same theorem supplies the bounds on
\(\mathcal L(\nu)\) for \(\nu<M_*\), so Lemma~\ref{lem:endps} applies
with \(\mu=M_*\).
Thus, after extraction,
\[
 \lambda_n^{1/2}u_n(t_n,x_n+\lambda_n\,\cdot)\to f
 \quad\text{in }L^2,\qquad M(f)=M_* .
\]
If the solution from \(f\) had finite critical norm in one direction,
stability with that solution as reference would bound the norms of
the rescaled solutions in the same direction. Thus both ends are
singular, and Proposition~\ref{prop:Ltwo} implies \(f\in\mathcal Q\).
This contradicts \(d_n(t_n)\ge \rho_0\).
\end{proof}

If the forward end is singular, then \(F_+(t)=\infty\) at every time
and \(F_-(t)\to\infty\) as \(t\uparrow T_+\) by monotone convergence.
Hence \(d(t)<\rho_0\) on a full interval \([t_0,T_+)\). The past end
need not be singular. We first choose the tube radius \(\rho_0\)
small enough for the estimates below, then choose \(\delta_0\).

\paragraph{Two visits to the soliton orbit.}
There is also a useful consequence for a finite interval \([a,b]\subset I\).
For each sufficiently small \(\rho_0\) choose \(B,\delta_0\) as in
Lemma~\ref{lem:rescompact}. There exists \(0<\rho<\rho_0\) such that
\begin{equation}\label{eq:resvisits}
 M(u)\le M_*+\delta_0,\quad d(a),d(b)\le\rho
 \quad\Longrightarrow\quad
 \sup_{a\le t\le b}d(t)\le \rho_0 .
\end{equation}
For \(Q_{\rm tr}(t,x)=Q(x-t)\) choose \(L\) so that
\[
 \min\{\|Q_{\rm tr}\|_{X([-L,0])},\|Q_{\rm tr}\|_{X([0,L])}\}>2B .
\]
Normalize at \(a\) and \(b\) separately. For small \(\rho\), stability
on these fixed intervals and invariance of \(X\) imply
\[
 F_-(t)\ge F_-(a)>B,\qquad F_+(t)\ge F_+(b)>B\qquad(a\le t\le b).
\]
Now apply \eqref{eq:rescore}.
We strengthen \eqref{eq:resvisits} to a quantitative bound in \eqref{eq:resreturn}.

\subsection{An endpoint estimate near the soliton}\label{sec:restube}
A small \(L^2\) error at each time leaves open the possibility that
part of the remainder travels with the soliton. To exclude this,
we estimate the time integral of its local \(H^1\) norm squared
in the moving frame. On any interval where \(d(t)\) is sufficiently
small, take the minimizing parameters of Section~\ref{sec:motionL2}.
The sign \(\iota\) is constant, and the orthogonality conditions
\eqref{eq:minorth} hold. In rescaled time \(s\), write
\[
 u(t,x)=\iota\lambda^{-1/2}(Q+\varepsilon)(s,y),\qquad
 y=\frac{x-z}{\lambda},\qquad \frac{\dd s}{\dd t}=\lambda^{-3},
 \qquad \|\varepsilon(s)\|_2=d(t).
\]
Let \(t=t(s)\) denote the inverse change of time. When \(s\) is the
time variable, we abbreviate \(\lambda(t(s))\) and \(z(t(s))\) to
\(\lambda(s)\) and \(z(s)\), respectively.
Fix \(0<\mu<1/2\) and set \(w(y)=e^{-\mu|y|}\). We measure the
local mass and the local \(H^1\) norm by
\[
 h(s)^2=\int_\R w\varepsilon^2\dd y,\qquad
 k(s)=\int_\R w(\varepsilon^2+\varepsilon_y^2)\dd y.
\]
\begin{lem}[Endpoint control]\label{lem:restube}
There exist \(\eta_*=\eta_*(\mu)>0\) and \(C=C(\mu)<\infty\)
such that on every interval \([a,b]\) with
\(\sup_{a\le s\le b}\|\varepsilon(s)\|_2\le\eta_*\),
\begin{equation}\label{eq:restube}
 \int_a^b k(s)\dd s\le C\big(\|\varepsilon(a)\|_2^2+\|\varepsilon(b)\|_2^2\big).
\end{equation}
\end{lem}
The estimate is uniform in the length of the interval and the variation
of the scale. It holds on either side of \(M_*\). Throughout the rest of
this section implicit constants may depend on \(\mu\).

\begin{proof}
We first work with \(H^3\) data. A localized virial estimate controls
the derivative up to a term involving \(h^2\). If that term were too
large, rescaling the error on a suitable time interval would produce
a nonzero localized solution of the linearized equation. We exclude
this limit by a second virial argument and then pass to \(L^2\) data.

Set \(\eta=\sup_{[a,b]}\|\varepsilon(s)\|_2\ll1\) and
\(L=-\partial_y^2+1-5Q^4,\ A=\partial_y L\).
All integrations by parts can first be performed with an additional
cutoff \(\zeta(y/R')\) equal to one near zero. In the dilation term,
\(y\partial_y\zeta(y/R')\) is bounded and supported on a receding
annulus. We may therefore let \(R'\to\infty\) without a moment assumption.

If \(\alpha=\lambda_s/\lambda,\ \beta=z_s/\lambda-1\) and
\(N=(Q+\varepsilon)^5-Q^5-5Q^4\varepsilon\), then
\begin{equation}\label{eq:resmod}
 \varepsilon_s=A\varepsilon+\alpha\Lambda Q+\beta Q'+\alpha\Lambda\varepsilon+\beta\varepsilon_y-\partial_y N.
\end{equation}
Let \(T_1=\Lambda Q,T_2=Q'\) and \(D_1=\Lambda,D_2=\partial_y\).
Testing against \(T_i\) gives
\[
 \sum_{j=1}^2\big[(T_j,T_i)-(\varepsilon,D_j T_i)\big]p_j
 =-(\varepsilon,A^*T_i)-(N,T_i'),\qquad (p_1,p_2)=(\alpha,\beta).
\]
This matrix is a perturbation of size \(O(\eta)\) of the Gram
matrix. On each unit interval \(U\), we interpolate to obtain
\[
 \int_U|\varepsilon|^j\dd y
 \lesssim\|\varepsilon\|_{L^2(U)}^{(j+2)/2}
          \|\varepsilon\|_{H^1(U)}^{(j-2)/2}
 \le\eta^{j-2}\|\varepsilon\|_{H^1(U)}^2,\qquad 2\le j\le6 .
\]
We may sum this estimate against any positive weight whose ratio
of maximum to minimum on unit intervals is uniformly bounded.
By the decay of \(Q\) and its derivatives,
\[
 |(\varepsilon,A^*T_i)|\lesssim h,\qquad
 |(N,T_i')|\lesssim h^2+\eta k .
\]
Inverting the matrix and using \(h\le\eta\), we obtain
\begin{equation}\label{eq:resparam}
 |\alpha|+|\beta|\lesssim h+\eta k.
\end{equation}

\paragraph{Virial estimates away from the soliton.}
To control both tails, translate the same multiplier to the right and
to the left. Fix \(\tau=3\mu/4\), so that \(\mu/2<\tau<\mu\), and set
\[
 \Phi(y)=\int_{-\infty}^y\operatorname{sech}(\tau z)\dd z,\qquad
 \varphi(y)=\pm\Phi(\pm y-R)\qquad(R\ge0)
\]
with matching signs.
Writing \(V=5Q^4\), we test \eqref{eq:resmod} against
\(2\varphi\varepsilon\) and integrate by parts to obtain
\begin{align*}
 \frac{\dd}{\dd s}\int\varphi\varepsilon^2
 &= -\int\varphi'(3\varepsilon_y^2+\varepsilon^2)+\int\varphi'''\varepsilon^2
   +\int(\varphi' V-\varphi V')\varepsilon^2\\
 &\quad+2\int\varphi\varepsilon(\alpha\Lambda Q+\beta Q')
 -\int(\alpha y+\beta)\varphi'\varepsilon^2-2\int\varphi\varepsilon\,\partial_yN .
\end{align*}
Unmarked integrals are in \(y\). Both multipliers satisfy
\[
 |\varphi'''|\le\tau^2\varphi',\qquad
 |\varphi|+\varphi'\lesssim e^{-\tau R+\tau|y|},\qquad
 (1+|y|)\varphi'\lesssim_R \sqrt w .
\]
The last bound uses \(\tau>\mu/2\).
Since \(\tau+\mu/2<1\), the exponential decay of \(Q\) and
\eqref{eq:resparam} imply
\begin{align*}
 \left|\int(\varphi' V-\varphi V')\varepsilon^2\right|
 &\lesssim e^{-\tau R}h^2,\\
 \left|\int\varphi\varepsilon(\alpha\Lambda Q+\beta Q')\right|
 &\lesssim e^{-\tau R}h(h+\eta k),\\
 \left|\int(\alpha y+\beta)\varphi'\varepsilon^2\right|
 &\lesssim_R(h+\eta k)\eta h .
\end{align*}
In the last line we used \(\int\sqrt w\,\varepsilon^2\le\eta h\).
For a monomial \(c_j(y)\varepsilon^j\) in \(N\),
\[
 -2\int\varphi\varepsilon\,\partial_y(c_j\varepsilon^j)
 =\frac{2}{j+1}\int(j\varphi'c_j-\varphi c_j')\varepsilon^{j+1}.
\]
For \(j<5\) the coefficients decay exponentially, so the right side
is \(O(\eta k)\). For \(j=5\) it is
\[
 \tfrac53\int\varphi'\varepsilon^6
 \lesssim\eta^4\int\varphi'(\varepsilon^2+\varepsilon_y^2).
\]
The ratio of the values of \(\varphi'\) on a unit interval is bounded
independently of \(R\). Thus a single choice of \(\eta\) absorbs the
quintic term for all \(R\). Write
\[
 D_{\partial}=\|\varepsilon(a)\|_2^2+\|\varepsilon(b)\|_2^2,\qquad
 H=\int_a^b h^2\dd s .
\]
Integrating in time and using \(h\le\eta\) and \(h^2\le k\), we find
\begin{equation}\label{eq:resstrip}
 \int_a^b\!\int\varphi'(\varepsilon^2+\varepsilon_y^2)\dd y\dd s
 \le C D_{\partial}+Ce^{-\tau R}H+C_R\eta\int_a^b k\dd s .
\end{equation}
At \(R=0\), \(\varphi'\asymp e^{-\tau|y|}\gtrsim w\) since
\(\tau<\mu\). Absorbing the last term only at \(R=0\), we obtain
\[
 \int_a^b k\dd s\lesssim
 \int_a^b\!\!\int e^{-\tau|y|}(\varepsilon^2+\varepsilon_y^2)\dd y\dd s
 \lesssim D_{\partial}+H .
\]

\paragraph{Selection of a time interval.}
Suppose \eqref{eq:restube} fails. Choose a sequence of intervals
\([a_n,b_n]\) and remainders with \(\eta_n\to0\) such that
\(K_n=\int_{a_n}^{b_n}k_n\dd s>0\) and \(D_{\partial,n}=o(K_n)\).
The preceding estimate implies \(K_n\lesssim H_n\), so
\(D_{\partial,n}/H_n\to0\). Passing to a subsequence, we may assume
\(nD_{\partial,n}\le H_n\).
For \(G_n=\varepsilon_n^2+|\partial_y\varepsilon_n|^2\), the two
choices of sign in \eqref{eq:resstrip} imply, at each fixed integer \(R\ge0\),
\[
 \limsup_{n\to\infty}\frac1{H_n}
 \int_{a_n}^{b_n}\!\!\int_{\{\big||y|-R\big|\le1\}}G_n\dd y\dd s
 \lesssim e^{-\tau R}.
\]
By a diagonal choice, the same bound up to a fixed factor holds
before taking the limit for all integers \(0\le R\le R_n+1\),
where \(R_n\to\infty\). Summing with weights \(e^{\tau R/2}\)
and using the estimate at \(R=0\), we obtain
\begin{equation}\label{eq:restwo}
 \int_{a_n}^{b_n}\!\int_\R W_n G_n\dd y\dd s\lesssim H_n,\qquad
 W_n=e^{-\tau |y|}+\mathbf 1_{\{|y|\le R_n\}}e^{\tau |y|/2}.
\end{equation}
Extend \(\varepsilon_n\) by zero outside \([a_n,b_n]\). We select
a unit interval on which the normalization preserves local mass
while the two jumps from this extension vanish in the limit.
For \(U_j=[j,j+1)\), set
\[
 A_j=\int_{U_j}h_n^2\dd s,\qquad
 B_j=\int_{U_j}\!\!\int W_nG_n\dd y\dd s
     +n\sum_{e\in\{a_n,b_n\}\cap U_j}\|\varepsilon_n(e)\|_2^2 .
\]
By \eqref{eq:restwo} and \(nD_{\partial,n}\le H_n\),
\[
 \sum_{m\in\mathbb Z}\sum_j\frac{B_j}{(1+|j-m|)^2}
 \lesssim\sum_j B_j\lesssim H_n=\sum_m A_m .
\]
Hence for some \(j_n\) with \(A_{j_n}>0\),
\(\sum_j B_j/(1+|j-j_n|)^2\lesssim A_{j_n}\).
Put \(\gamma_n=\sqrt{A_{j_n}}\le\eta_n\) and
\(v_n(s,y)=\varepsilon_n(s+j_n,y)/\gamma_n\). Then
\begin{equation}\label{eq:rescell}
 \int_{U_j}\!\int W_n(v_n^2+|\partial_y v_n|^2)\dd y\dd s
 \lesssim(1+|j|)^2,\qquad \int_0^1\!\int w v_n^2\dd y\dd s=1.
\end{equation}
On any bounded time interval the jumps at \(e-j_n\), \(e=a_n,b_n\),
have \(L^2_y\) norm \(O(n^{-1/2})\) by the endpoint terms in \(B_j\).

\paragraph{The limiting linear equation.}
For the rest of this argument we replace \(s\) by \(s+j_n\) in
\(\varepsilon_n,h_n,k_n,\alpha_n,\beta_n,N_n\), keeping the same
notation. We extend these functions by zero outside
\([a_n-j_n,b_n-j_n]\), so that \(\varepsilon_n=\gamma_n v_n\).
On each bounded time interval \(J\), \eqref{eq:rescell} implies
\(\int_J k_n\dd s\lesssim_J\gamma_n^2\) and
\(\int_J h_n\dd s\lesssim_J\gamma_n\).
By \eqref{eq:resparam} we can split
\[
 \gamma_n^{-1}(\alpha_n,\beta_n)=P_n+R_n^*,\qquad
 \|P_n\|_{L^2(J)}\lesssim_J 1,\quad
 \|R_n^*\|_{L^1(J)}\lesssim_J\eta_n\gamma_n ,
\]
by dividing the vector in proportion to \(h_n\) and \(\eta_n k_n\), taking
both parts zero if the sum vanishes. The nonlinear terms satisfy, on
\(J\times(-K,K)\),
\begin{align*}
 \gamma_n^{-1}\|\alpha_n\Lambda\varepsilon_n+\beta_n\partial_y\varepsilon_n\|_{L^1_sH^{-3}_y}
 &\lesssim_K\eta_n\gamma_n^{-1}\int_J(|\alpha_n|+|\beta_n|)\dd s
 \lesssim_{J,K}\eta_n,\\
 \gamma_n^{-1}\|\partial_yN_n\|_{L^1_sH^{-3}_y}
 &\lesssim_K\gamma_n^{-1}\int_J k_n\dd s\lesssim_{J,K}\gamma_n .
\end{align*}
Here the derivatives fall on the test functions. By \eqref{eq:rescell},
\(Av_n\) is bounded in \(L^2(J;H^{-3}(-K,K))\). The equation for
\(v_n\) also contains the two endpoint atoms from the zero extension.
Their total variation on \(J\) is \(O_J(n^{-1/2})\). Thus
the \(H^{-3}(-K,K)\)-valued measures \(\partial_s v_n\) have
uniformly bounded total variation on \(J\).

Let \(\zeta\in C_c^\infty(-K,K)\) and denote the Fourier coefficients
of \(\zeta v_n\) on \((-K,K)\) by \(c_{n,m}(s)\).
Testing the measure bound against \(\zeta(y)e^{-i\pi my/K}\)
bounds the variation of each fixed mode in time, while
\eqref{eq:rescell} controls its \(L^2(J)\) norm.
For the high frequencies, we apply Parseval's identity to
\(\partial_y(\zeta v_n)\) and use \eqref{eq:rescell} again. Hence
\[
 \sup_n\|c_{n,m}\|_{BV(J)}<\infty\quad(m\text{ fixed}),\qquad
 \sup_n\sum_{|m|>N}\|c_{n,m}\|_{L^2(J)}^2\lesssim_{J,K,\zeta}N^{-2}.
\]
For each fixed mode, compactness in \(L^1(J)\) and the uniform
\(L^\infty(J)\) bound give convergence in \(L^2(J)\) along a subsequence.
The uniform tail estimate and a diagonal argument on expanding
rectangles then yield \(v_n\to v\) strongly in \(L^2_{\rm loc}\).
The normalization passes to the limit since
\[
 \int_J\!\int_{|y|>K} w v_n^2\dd y\dd s\lesssim_J e^{-(\mu-\tau)K}.
\]
The same tail argument applies to pairings with \(Q',\Lambda Q\).
Passing to the weak \(L^2_{\rm loc}\) limit of \(P_n\), and using lower
semicontinuity on fixed spatial boxes before exhaustion, we obtain
\begin{gather*}
 v_s=Av+a_1(s)\Lambda Q+a_2(s)Q',\qquad v\perp\{\Lambda Q,Q'\},\qquad
 \int_0^1\!\int w v^2\dd y\dd s=1,\\
 \int_{U_j}\!\int e^{\tau|y|/2}(v^2+v_y^2)\dd y\dd s\lesssim (1+|j|)^2 .
\end{gather*}

\paragraph{Rigidity of the linear limit.}
To eliminate the two forcing terms, mollify \(v\) in time and
apply \(L\) followed by projection onto \(Q^\perp\).
For the mollified solution \(v_0\), set
\[
 W=Lv_0-\frac{(Lv_0,Q)}{M_*}Q .
\]
All time derivatives of \(v_0\) satisfy the preceding weighted
\(H^1\) bound with at most polynomial growth in time. Testing against
\(\Lambda Q,Q'\) bounds the mollified coefficients in the same way.
Writing \(a_{i,0}\) for the mollified coefficients, we have
\[
 \partial_y^3v_0=-\partial_sv_0+(1-5Q^4)\partial_yv_0
 -(5Q^4)'v_0+a_{1,0}\Lambda Q+a_{2,0}Q'.
\]
On unit spatial intervals the exponential weight varies by a
bounded factor. Interpolation on these intervals and summation
give the same weighted \(H^3\) bound for \(v_0\) and its time
derivatives. A second application gives the \(H^5\) regularity
needed for the integrations by parts below.
Since \(LQ'=0\) and \(L\Lambda Q=-2Q\), we have
\[
 (W,Q)=(W,Q')=0,\qquad
 W_s=L W_y+c(s)Q,\qquad c(s)=\frac{(W,(LQ)')}{M_*}.
\]
The coefficient \(c(s)\) follows by differentiating \((W,Q)=0\).
For \(I_\omega=\int\omega W^2\), integration by parts gives
\begin{equation}\label{eq:resdualvir}
 I_\omega'=-3\int\omega' W_y^2+
 \int\big(\omega'''-\omega'+(\omega V)'\big)W^2+2c(s)(W,\omega Q),
 \qquad V=5Q^4 .
\end{equation}
Following the linearized virial approach of \cite{MartelLinear,MMLiou},
we choose the weight to remove the unknown coefficient \(c(s)\).
Since \(W\perp Q'\), we take \(\phi=-Q'/Q=\tanh(2y)\).
The same choice makes \(Q\) a positive null solution of the symmetric
operator in the virial identity. Indeed,
\[
 -I_\phi'=D(W):=(W,\mathcal D_\phi W),\qquad
 \mathcal D_\phi=\partial_y L(\phi\,\cdot)-\phi L\partial_y
       =-3\partial_y(\phi'\partial_y)+U_\phi ,
 \qquad \mathcal D_\phi Q=0 ,
\]
where \(U_\phi=\phi'-\phi'''-(\phi V)'\). The last equality follows
from \(LQ'=0\).

Factoring out \(Q\) as in \eqref{eq:introsine}, we obtain
\[
 D(W)=3\int_\R\phi' Q^2\left|\partial_y\!\left(\frac{W}{Q}\right)\right|^2
 \dd y\ge0 .
\]
For \(W\in C_c^\infty\), this follows by testing
\(\mathcal D_\phi Q=0\) against \(W^2/Q\). Since
\(Q\partial_y(W/Q)=W_y+\phi W\) and \(\phi,\phi'\) are bounded,
the identity extends to \(H^1\) by density.
Equality holds exactly when \(W\in\R Q\), as \(\phi'>0\).

Since \(\phi'\) decays, we need a second weight to control the tails.
For \(0<\nu<\tau/2\) take \(\psi(y)=\sinh(\nu y)\) and set
\[
 B(W)=\int\cosh(\nu y)(W^2+W_y^2).
\]
As \(\psi'''=\nu^2\psi'\), \((\psi V)'\in L^\infty\) and
\(\psi Q,(LQ)'\in L^2\), \eqref{eq:resdualvir} implies
\[
 I_\psi'\le-c_\nu B(W)+C_\nu\|W\|_2^2 .
\]
The set \(B(W)\le1\) is precompact in \(L^2\) by local compactness
and exponential decay of the tails. Since \(D\) has no nonzero
null vector in \(Q^\perp\), for every \(\epsilon>0\),
\[
 \|W\|_2^2\le\epsilon B(W)+C_\epsilon D(W)\qquad(W\perp Q).
\]
Otherwise a sequence with \(B(W_n)=1\), \(\|W_n\|_2^2\ge\epsilon\) and
\(D(W_n)\to0\) would converge along a subsequence to a nonzero
\(W\perp Q\) with \(D(W)=0\) by lower semicontinuity.
Choose \(\epsilon\) small and then \(\gamma>0\) small.
For \(I=I_\phi+\gamma I_\psi\) we now have
\[
 I'\le-c_* B(W),\qquad |I|\le C_* B(W).
\]
Thus \(I'\le-\kappa |I|\) for some \(\kappa>0\).
A nonzero value at \(s_0\) would force exponential growth,
\[
 |I(s)|\ge |I(s_0)|e^{\kappa|s-s_0|}
 \quad\text{whenever } (s-s_0)I(s_0)<0 .
\]
Polynomial growth excludes this possibility. Hence \(I=0\) and
\(B(W)=0\). Since \(\ker_{L^2}L=\R Q'\) by the Wronskian criterion,
\[
 Lv_0\in\R Q
 \quad\Longrightarrow\quad
 v_0\in\operatorname{span}\{\Lambda Q,Q'\}\cap\{\Lambda Q,Q'\}^{\perp}
 =\{0\}.
\]
Letting the mollification scale tend to zero contradicts the normalization of \(v\).

\paragraph{Passage to \(L^2\) data.}
On a compact physical interval \([t_a,t_b]\) in the tube,
approximate \(u(t_a)\) in \(L^2\) by \(H^3\) data. Stability
and persistence of regularity (Lemma~\ref{lem:perturb} and
\cite{KPV,KKSV}) ensure that
\[
 u_n\in C([t_a,t_b];H^3),\qquad
 \|u_n-u\|_{C_tL_x^2}+\|u_n-u\|_X\to0 .
\]
Shrink \(\eta_*\) once to provide room for approximation. Write
\(e_n(t)=\iota T_{\lambda_n(t),z_n(t)}u_n(t)-Q\) with the same sign for large \(n\).
The parameters converge uniformly and the scales stay in a compact subset
of \((0,\infty)\). The group action is strongly continuous uniformly on
the compact image of \(u\), so \(e_n\to e=\varepsilon(s(t))\) in \(C_tL_y^2\).
In the original time variable the proved estimate reads
\[
 \int_{t_a}^{t_b}\lambda_n^{-3}\int w(e_n^2+|\partial_y e_n|^2)\dd y\dd t
 \le C\big(\|e_n(t_a)\|_2^2+\|e_n(t_b)\|_2^2\big).
\]
On each fixed spatial box the gradients converge weakly in spacetime
\(L^2\) along a subsequence, with limit \(\partial_y e\) by testing against
smooth functions. Lower semicontinuity and then exhaustion of the line
prove \eqref{eq:restube} since \(\dd s=\lambda^{-3}\dd t\).
\end{proof}

\subsection{Geometry of a singular end}\label{sec:resgeom}
Fix the sign by replacing \(u\) by \(-u\) if necessary and take \(s(t_0)=0\).
Choose \(\rho_0\le\eta_*(\mu)\) as in Lemma~\ref{lem:restube} and set
\(\eta=\sup_{t_0\le t<T_+}d(t)\le\rho_0\).
\paragraph{Regularity of the parameters.}
For \(p=(\log\lambda,z)\) set
\(\psi_i(p,x)=\lambda^{-1/2}T_i((x-z)/\lambda)\), \(i=1,2\), where \(T_i\)
are the two tangent vectors in \eqref{eq:minorth}.
Since \((Q,T_i)=0\), the defining equations are
\((u,\psi_i(p))=0\). On a compact physical interval the \(H^3\)
approximants satisfy
\[
 \sum_{k=1}^2(u_n,\partial_{p_k}\psi_i(p_n))\dot p_{n,k}
 =-(u_n,\partial_x^3\psi_i(p_n))-(u_n^5,\partial_x\psi_i(p_n)).
\]
The parameter matrices converge uniformly and have uniformly bounded
inverses. Since the parameters stay in a compact set, the test functions
and their derivatives have common Schwartz envelopes. Moreover,
\[
 \|u_n^5-u^5\|_{L_t^2L_x^1}
 \le \|u_n^5-u^5\|_\N
 \lesssim(\|u_n\|_X+\|u\|_X)^4\|u_n-u\|_X\to0 .
\]
It follows that \(p_n\to p\) in \(W^{1,2}_{\rm loc}\). Consequently
\eqref{eq:resmod} holds in distributions, and testing against \(T_i\)
recovers \eqref{eq:resparam} almost everywhere.

\paragraph{The scale.}
Take \(g_2=Ch\), \(g_1=C\eta k\). By \eqref{eq:restube} and
\eqref{eq:resparam}, on the whole rescaled interval,
\begin{equation}\label{eq:resbudget}
 \int k\dd s\lesssim\eta^2,\qquad
 |\alpha|+|\beta|\le g_2+g_1,\qquad
 \|g_2\|_{L^2_s}\lesssim\eta,\quad \|g_1\|_{L^1_s}\lesssim\eta^3 .
\end{equation}
If the rescaled time interval had a finite upper endpoint,
\eqref{eq:resbudget} would imply \(\alpha\in L^1_s\). Hence
\[
 \lambda(t(s))=\lambda(t_0)
 \exp\!\left(\int_0^s\alpha(\sigma)\dd\sigma\right)
\]
would tend to a finite positive limit. Since \(\dd t=\lambda^3\dd s\),
we would have \(T_+<\infty\). Stability near \(Q\) in rescaled
coordinates would then extend the solution beyond \(T_+\).
Thus \(s(t)\to\infty\) as \(t\uparrow T_+\).

For fixed \(L_0>0\), \(\int_{s-L_0}^{s+L_0}(|\alpha|+|\beta|)(s')\dd s'\to0\)
by \eqref{eq:resbudget}. Integrating \(\lambda_s=\alpha\lambda\)
and \(z_s=\lambda(1+\beta)\), we obtain
\begin{equation}\label{eq:resslow}
 \sup_{|h_0|\le L_0}\left(
 \left|\frac{\lambda(s+h_0)}{\lambda(s)}-1\right|+
 \left|\frac{z(s+h_0)-z(s)}{\lambda(s)}-h_0\right|\right)\longrightarrow0 .
\end{equation}
In particular,
\[
 \frac{t(s+L_0)-t(s)}{\lambda(s)^3}\to L_0,\qquad
 \frac{t(s)-t(s-L_0)}{\lambda(s)^3}\to L_0 .
\]
The first numerator is at most \(T_+-t(s)\) for finite \(T_+\).
For \(T_+=\infty\), the second is at most \(t(s)\) for large \(s\).
Letting \(L_0\to\infty\) proves \eqref{eq:resscales}.

\paragraph{The center.}
By \eqref{eq:resslow}, \(z(n+1)-z(n)\sim\lambda(n)>0\), while the fluctuations
on \([n,n+1]\) are \(O(\lambda(n))\). If \(\sum_n\lambda(n)<\infty\), the center
has a finite limit. Otherwise \(z(n)\to+\infty\) and
\(\lambda(n)=o(z(n))\), by summing over any fixed number of preceding steps
and using \eqref{eq:resslow}. Hence \(z(s)\to+\infty\) in this case.
A global forward end necessarily has \(\sum_n\lambda(n)=\infty\), since
\(\int_0^\infty\lambda^3\dd s=\infty\).

\paragraph{Mass of the remainder.}
Set \(q(s)=\|\varepsilon(s)\|_2^2\). For \(L^2\) data, we differentiate
the scalar pairing \((\varepsilon,Q)\) and use mass conservation
to recover \(q_s\).
In \eqref{eq:resmod} the linear and modulation terms vanish against \(Q\)
by \(LQ'=0\) and the two orthogonality conditions. Hence
\begin{equation}\label{eq:resmass}
 M(u)-M_*=q+2(\varepsilon,Q),\qquad
 q_s=-2(N,Q'),\qquad |q_s|\lesssim k .
\end{equation}
The last estimate follows from the unit-interval interpolation in
Lemma~\ref{lem:restube}.

On the forward tail, \eqref{eq:resbudget} and \eqref{eq:resmass}
imply \(q_s\in L^1(0,\infty)\), so \(q\) has a limit.
Since \(h^2\le k\), there are \(s_n\to\infty\) with \(h(s_n)\to0\)
and
\(|(\varepsilon(s_n),Q)|\lesssim h(s_n)\). Thus
\begin{equation}\label{eq:resmasslimit}
 \lim_{s\to\infty}q(s)=M(u)-M_* .
\end{equation}

\paragraph{Control between two visits to the soliton orbit.}
Under the hypotheses of \eqref{eq:resvisits}, \(u(t)\) stays in
the soliton neighborhood throughout \([a,b]\), so \eqref{eq:resmass}
holds on this interval as well. Set \(s(t)=\int_a^t\lambda(v)^{-3}\dd v\)
and write \(s_a=s(a)\), \(s_b=s(b)\). Since
\(d(t)^2=q(s(t))\le q(s_a)+\int_{s_a}^{s_b}|q_s|\dd s\),
\eqref{eq:resmass} and \eqref{eq:restube} imply
\begin{equation}\label{eq:resreturn}
 \sup_{a\le t\le b}d(t)^2+
 \int_{s_a}^{s_b}\big(k+|q_s|\big)\dd s
 \lesssim d(a)^2+d(b)^2 .
\end{equation}
We return to the forward tail and identify the free Airy wave
that carries the excess mass in \eqref{eq:resmasslimit}.

\subsection{Airy estimates in the soliton frame}\label{sec:resdual}
We shall estimate the interaction by pairing it with an arbitrary
free wave \(v(t)=\A(t)f\). To sum over time, we need the analogue
of \eqref{eq:restube} for \(v(t)\) in the same moving frame.
Set \(V(s,y)=\lambda^{1/2}v(t,z+\lambda y)\). Then
\[
 V_s=-V_{yyy}+V_y+\alpha\Lambda V+\beta V_y .
\]
For Schwartz data, the multiplier \(\Psi\) with
\(\Psi'=\operatorname{sech}(\mu y)\) and \(\Psi(-\infty)=0\)
leads to the identity
\[
 \frac{\dd}{\dd s}\int\Psi |V|^2
 =-\int\Psi'(3|V_y|^2+|V|^2)+\int\Psi'''|V|^2
  -\int(\alpha y+\beta)\Psi' |V|^2 .
\]
With \(m_v=\|f\|_2\) and \(H_v^2=\int\Psi'|V|^2\), split the drift
according to \eqref{eq:resbudget}. Since
\((1+|y|)\Psi'\lesssim\sqrt{\Psi'}\),
\[
 \left|\int(\alpha y+\beta)\Psi'|V|^2\right|
 \lesssim g_2m_v H_v+g_1m_v^2 .
\]
Use Young's inequality and \(|\Psi'''|\le\mu^2\Psi'\) to absorb
the \(H_v^2\) term. Integrating in \(s\), then passing to \(L^2\)
data by density along the same path, we conclude that
\begin{equation}\label{eq:resfree}
 \int_0^\infty\!\!\int w(y)(|V|^2+|V_y|^2)\dd y\dd s
 \lesssim m_v^2(1+\|g_2\|_2^2+\|g_1\|_1)\lesssim\|f\|_2^2 .
\end{equation}

\paragraph{Local coordinates and the equation for the remainder.}
Let \(W(t)=Q_{\lambda(t),z(t)}\), \(r=u-W\). In physical variables
\begin{align}
 (\partial_t+\partial_x^3)r&=-\partial_x(r^5+G)+H, \qquad
 G=(W+r)^5-W^5-r^5,\label{eq:resr}\\
 H(t,x)&=\lambda^{-7/2}\big(\alpha\Lambda Q+\beta Q'\big)((x-z)/\lambda).\nonumber
\end{align}
Indeed, \(W_t+\partial_x(W_{xx}+W^5)=-H\) by \(Q''+Q^5=Q\).
Both \(G\) and \(H\) contain a localized soliton factor. We estimate
them on intervals where the scale stays nearly constant, leaving
\(r^5\) for a global small-data argument.

Partition rescaled time at \(s_j=j\ell\), \(j\ge0\), with \(0<\ell\le1\).
Set \(t_j=t(s_j)\), \(\lambda_j=\lambda(t_j)\), \(z_j=z(t_j)\) and
\(I_j=[t_j,t_{j+1}]\), \(I_j^*=I_{j-1}\cup I_j\) with \(I_{-1}=\varnothing\).
On \(I_j^*\) use the fixed coordinates
\[
 t=t_j+\lambda_j^3\theta,\qquad x=z_j+\lambda_j\xi,\qquad
 b_j(\theta,\xi)=\lambda_j^{1/2}b(t,x)\quad (b=u,W,r,v).
\]
For the sources write \(G_j=\lambda_j^{5/2}G(t,x)\), \(H_j=\lambda_j^{7/2}H(t,x)\).
Denote the corresponding \(\theta\) intervals by \(J_j,J_j^*\). With
\(a=\lambda/\lambda_j\) and \(d_j=(z-z_j)/\lambda_j\) we have
\[
 \xi=d_j+ay,\quad \dd\theta=a^3\dd s,\quad
 |\log a|\le \sqrt{2\ell}\|g_2\|_2+\|g_1\|_1,\quad
 \partial_s d_j=a(1+\beta).
\]
As in the proof of Lemma~\ref{lem:restube}, set \(\tau=3\mu/4\).
Choose \(\kappa>1\) close enough to one that
\[
 \kappa\mu<2\tau,\qquad 2\kappa\mu<1 .
\]
The first inequality allows us to transfer the weighted bounds to
the fixed coordinates. The second leaves exponential decay for the
soliton after removing two weights. By \eqref{eq:resbudget}, for
small \(\rho_0\),
\begin{equation}\label{eq:resblock}
 \kappa^{-1}\le a\le\kappa,\qquad |d_j|\lesssim1,\qquad
 |J_j|\asymp\ell,\qquad |J_j^*|\lesssim\ell .
\end{equation}
In particular \(|W_j|\lesssim e^{-|\xi|/\kappa}\).
Write \(P(\theta,\xi)=Q(\xi-\theta)\). By \eqref{eq:resblock},
\[
 \|W_j\|_{X(J_j^*)}+\|P\|_{X(J_j^*)}\lesssim_\kappa\ell^{1/10}.
\]
Since \(\|u_j(0)-P(0)\|_2\le \rho_0\), stability in both time
directions gives \(\|u_j-P\|_{X(J_j^*)}\lesssim \rho_0\), uniformly
in \(j\). Thus, given \(\epsilon_1>0\), we choose \(\ell\) small
and then \(\rho_0\) small. Using \(r_j=u_j-W_j\), we obtain
\begin{equation}\label{eq:resshort}
 \|u_j\|_{X(J_j^*)}+\|W_j\|_{X(J_j^*)}+\|r_j\|_{X(J_j^*)}\le\epsilon_1 .
\end{equation}

Put \(\chi(\xi)=e^{-\mu\langle\xi\rangle}\), where
\(\langle\xi\rangle=(1+\xi^2)^{1/2}\), and let \(m_r=\eta\).
For \(b=v,r\) set
\[
 D_j(b)^2=\int_{J_j^*}\int_\R e^{-2\tau|\xi|}
 (|b_j|^2+|\partial_\xi b_j|^2)\dd\xi\dd\theta,\qquad
 a_j=\int_{s_{\max(0,j-1)}}^{s_{j+1}}(|\alpha|+|\beta|)\dd s .
\]
The choices above ensure that
\[
 e^{-2\tau|d_j+ay|}\lesssim w(y),\qquad
 \chi(d_j+ay)^{-1}\lesssim e^{\kappa\mu|y|},\qquad
 |\chi^{-2}W_j|\lesssim e^{-(\kappa^{-1}-2\mu)|\xi|}.
\]
Each \(s\) lies in at most two enlarged intervals up to endpoints.
Thus \eqref{eq:resbudget}, \eqref{eq:resfree} and the formula for \(H\)
in \eqref{eq:resr} imply
\begin{equation}\label{eq:resdj}
 \sum_j D_j(b)^2\lesssim m_b^2,\qquad
 \sum_j a_j^2\lesssim\ell\|g_2\|_2^2+\|g_1\|_1^2\lesssim\eta^2,\qquad
 \|\chi^{-1}H_j\|_{L_\theta^1L_\xi^2(J_j^*)}\lesssim a_j .
\end{equation}

\paragraph{Summable local estimates.}
We use the Airy estimate \eqref{eq:reskpv} in the fixed coordinates
\((\theta,\xi)\). To treat a source \(D\in\N(J)\) without a derivative,
write
\(D=P_0-\partial_\xi P_0\), where
\(P_0=(e^\xi\mathbf1_{\xi\le0})*_\xi D\).
By Young's inequality and \(L_\xi^1L_\theta^2\subset L_\theta^2L_\xi^1\),
\[
 \|P_0\|_\N+\|P_0\|_{L_\theta^1L_\xi^2}
 \lesssim(1+|J|^{1/2})\|D\|_\N .
\]
This permits such a source in \eqref{eq:reskpv} on bounded intervals.

\begin{lem}\label{lem:reslocal}
With constants independent of the number of intervals,
\begin{align}
 \sum_{j\ge0}\big(\|\chi v_j\|_{\mathcal Z(J_j)}^2+
   \|\chi\partial_\xi v_j\|_{L_\xi^\infty L_\theta^2(J_j)}^2\big)
 &\lesssim_\ell \|f\|_2^2,\label{eq:reslocfree}\\
 \sum_{j\ge0}\big(\|\chi r_j\|_{\mathcal Z(J_j)}^2+
  \|\chi^{-1}G_j\|_{\N(J_j)}^2\big)&\lesssim_\ell\eta^2.\label{eq:reslocr}
\end{align}
\end{lem}
\begin{proof}
For \(j>0\) choose \(\theta_0\) in the preceding interval in \(J_j^*\)
such that \(\|\chi b_j(\theta_0)\|_2\lesssim \ell^{-1/2}D_j(b)\).
This follows by averaging since \(|J_j^*\setminus J_j|\gtrsim\ell\)
and \(\chi^2\le e^{-2\tau|\xi|}\).
For \(j=0\) use \(\theta_0=0\) and the bound \(m_b\).
Set \(J'=[\theta_0,\sup J_j]\) so \(J_j\subset J'\subset J_j^*\).
The commutator has the convenient divergence form
\[
 [\partial_\xi^3,\chi]b_j=\partial_\xi(3\chi'\partial_\xi b_j)+\chi'''b_j .
\]
Since \(\tau<\mu\), Cauchy--Schwarz gives
\[
 \|\chi'\partial_\xi b_j\|_\N
 \le \|\chi'e^{\tau|\xi|}\|_{L_\xi^2}D_j(b),\qquad
 \|\chi'''b_j\|_{L_\theta^1 L_\xi^2}\lesssim |J'|^{1/2}D_j(b).
\]
Applying \eqref{eq:reskpv} on \(J'\) to \(\chi v_j\), we obtain
\(\|\chi v_j\|_{\mathcal Z(J')}\lesssim_\ell D_j(v)+\mathbf1_{\{j=0\}}m_v\).
To recover \(\chi\partial_\xi v_j\) use
\(\chi\partial_\xi v_j=\partial_\xi(\chi v_j)-\chi'v_j\).
The last term is bounded in \(L^\infty_\xi L^2_\theta\) by \(CD_j(v)\)
using the spatial Sobolev embedding at each time.

For \(r\) the additional nonlinear expression is
\[
 -\partial_\xi(\chi B_j)+\chi'B_j+\chi H_j,\qquad
 B_j=(W_j+r_j)^5-W_j^5 .
\]
The factorization of \(B_j\), H\"older and \eqref{eq:resshort} imply
\[
 \|\chi B_j\|_{\N(J')}+\|\chi' B_j\|_{\N(J')}
 \lesssim\epsilon_1^4\|\chi r_j\|_{X(J')}.
\]
We use the decomposition \(D=P_0-\partial_\xi P_0\) above for \(D=\chi'B_j\).
These distributional identities hold in Duhamel form by uniqueness
for the homogeneous Airy equation in \(C_\theta L_\xi^2\).
Using \eqref{eq:resdj} and \eqref{eq:reskpv} on all of \(J'\), we find
\[
 \|\chi r_j\|_{\mathcal Z(J')}\le C_\ell D_j(r)
 +C\big(a_j+\mathbf1_{\{j=0\}}\eta\big)
 +C\epsilon_1^4\|\chi r_j\|_{X(J')}.
\]
The coefficient of the last term is uniform for \(|J'|\le1\).
Take \(C\epsilon_1^4<1/2\) before choosing \(\ell\).
Absorb on \(J'\) and only then restrict to \(J_j\).
Finally \(G_j\) contains at least one factor of \(W_j\) and one of \(r_j\).
We may place \(\chi\) on one \(r_j\) and \(\chi^{-2}\) on one \(W_j\).
Thus
\[
 \|\chi^{-1}G_j\|_\N\lesssim
 \|\chi r_j\|_X\|\chi^{-2}W_j\|_X
 \big(\|W_j\|_X+\|r_j\|_X\big)^3
 \lesssim\|\chi r_j\|_X .
\]
Squaring and summing over \(j\) proves both bounds by \eqref{eq:resdj}.
\end{proof}

\paragraph{Duhamel estimates.}
Let \(F=-\partial_xG+H\) and set
\[
 b_j^*=\|\chi^{-1}G_j\|_{\N(J_j)}
       +\|\chi^{-1}H_j\|_{L_\theta^1 L_\xi^2(J_j)},\qquad
 B(E)=\left(\sum_{j\in E}(b_j^*)^2\right)^{1/2}.
\]
By \eqref{eq:resdj} and \eqref{eq:reslocr}, \(B(\mathbb N_0)\lesssim_\ell\eta\).
The next lemma controls the interaction term in two norms.
The \(L^2\) estimate gives convergence of the interaction integral,
while the \(X\) estimate allows us to control the quintic term \(r^5\).

\begin{lem}\label{lem:resdualsum}
For any finite set \(E\) and subintervals \(K_j\subset I_j\),
\begin{equation}\label{eq:resdualsum}
 \left\|\sum_{j\in E}\int_{K_j}\A(-t)F(t)\dd t\right\|_2
 \lesssim_\ell B(E).
\end{equation}
On the full tail we also have
\begin{equation}\label{eq:resretar}
 \left\|\int_{t_0}^{t}\A(t-t')F(t')\dd t'\right\|_{X([t_0,T_+))}
 \lesssim_\ell B(\mathbb N_0).
\end{equation}
\end{lem}
\begin{proof}
The integrated source is defined by duality. We do not require
\(\partial_x G(t)\in L^2\) at individual times. For Schwartz \(f\) and
\(v=\A(t)f\) the pairing over \(K_j\) is
\[
 \int_{K_j}\!\!\int(G\,\overline{v_x}+H\,\overline v)\dd x\dd t
 =\int_{\widehat K_j}\!\!\int
 (G_j\overline{\partial_\xi v_j}+H_j\overline{v_j})\dd\xi\dd\theta ,
\]
where \(\widehat K_j\) denotes the corresponding times in \(J_j\).
Both pairings are invariant under the rescaling. In particular,
the same test wave occurs on every interval. By Cauchy--Schwarz
and \eqref{eq:reslocfree},
\begin{align*}
 \left|\sum_{j\in E}\int_{K_j}\langle F(t),\A(t)f\rangle\dd t\right|
 &\le\sum_{j\in E} b_j^*
 \big(\|\chi\partial_\xi v_j\|_{L^\infty_\xi L^2_\theta(J_j)}
      +\|\chi v_j\|_{L^\infty_\theta L^2_\xi(J_j)}\big)\\
 &\lesssim_\ell B(E)\|f\|_2 .
\end{align*}
This proves \eqref{eq:resdualsum} by density.

For the retarded integral, the upper limit \(t\) varies within each
\(I_j\). The contribution from \(I_j\) itself has \(X(I_j)\) norm at
most \(Cb_j^*\) by \eqref{eq:reskpv}. For disjoint \(K_i\),
\begin{equation}\label{eq:respower}
 \|g\|_{X(\cup K_i)}^5\le\sum_i\|g\|_{X(K_i)}^5
\end{equation}
by subadditivity of the square root. Thus these terms together cost
at most \(C\|(b_j^*)\|_{\ell^5}\le C B(\mathbb N_0)\).

It remains to sum contributions from strictly earlier intervals.
For a finite consecutive set \(E\) define
\[
 L(E)=\sum_{j\in E}\int_{I_j}\A(-t')F(t')\dd t',\qquad
 U_E(t)=\sum_{j\in E}\mathbf1_{I_j}(t)\A(t)L(\{i\in E:i<j\}).
\]
Choose a weighted median \(m\in E\), so that for
\(E_-=\{i\in E:i<m\}\) and \(E_+=\{i\in E:i>m\}\),
\[
 B(E_-)^2,\ B(E_+)^2\le\tfrac12 B(E)^2 .
\]
Writing \(I(E)=\bigcup_{i\in E}I_i\), we have almost everywhere
\[
 U_E=U_{E_-}+U_{E_+}
 +\mathbf1_{I_m\cup I(E_+)}\A(t)L(E_-)
 +\mathbf1_{I(E_+)}\A(t)L(\{m\}).
\]
By \eqref{eq:resdualsum} and the homogeneous Airy estimate, the last
two terms have combined norm at most \(C_\ell B(E)\).
The first two have disjoint time supports. Thus induction on \(|E|\)
with the bound \(\|U_E\|_X\le K B(E)\) closes by \eqref{eq:respower},
\[
 \|U_E\|_X
 \le K\big(B(E_-)^5+B(E_+)^5\big)^{1/5}+C_\ell B(E)
 \le\big(2^{-3/10}K+C_\ell\big)B(E).
\]
Indeed, the fifth powers sum to at most
\(\max_\pm B(E_\pm)^3\sum_\pm B(E_\pm)^2\).
Take \(K\ge C_\ell/(1-2^{-3/10})\) and exhaust the tail by finite
initial segments. Monotone convergence proves \eqref{eq:resretar}.
\end{proof}

\subsection{Soliton resolution and its consequences}\label{sec:resrad}

\begin{proof}[Proof of Theorem~\ref{thm:resolution}]
If \(F_+(0)<\infty\), then \eqref{eq:scattercriterion} proves \textup{(i)}.
Otherwise Lemma~\ref{lem:rescompact} places the whole forward tail
in the tube, with \(\rho_0\) chosen below. By changing the sign of the
solution, we may take \(\iota=1\). The scale laws are \eqref{eq:resscales},
proved in Section~\ref{sec:resgeom}. It remains to identify the radiation.

\paragraph{Closing the quintic term.}
Set \(Y(b)=\|r\|_{X([t_0,b])}\) for \(t_0\le b<T_+\).
Since \(r\in X([t_0,b])\) for each such \(b\), dominated convergence
implies that \(Y\) is continuous, with \(Y(t_0)=0\).
Duhamel's formula, \eqref{eq:resretar}, \eqref{eq:reskpv} and
\(\|r^5\|_\N=\|r\|_X^5\) imply
\[
 Y(b)\le C_\ell\eta+C Y(b)^5 ,
\]
with constants independent of \(b\). Fix the absorption threshold
\(\epsilon_1\), then the block length \(\ell\), and finally \(\rho_0\le\eta_*\)
small enough for \eqref{eq:resblock}, \eqref{eq:resshort} and
\(C(2C_\ell \rho_0)^4<1/2\). Since \(\eta\le \rho_0\), this inequality
precludes a first \(b\) with \(Y(b)=2C_\ell\eta\) if \(\eta>0\).
If \(\eta=0\), the remainder vanishes. Thus
\begin{equation}\label{eq:restail}
 \|r\|_{X([t_0,T_+))}\le 2C_\ell\eta .
\end{equation}
We now pass from the spacetime bound to the radiation state.
For \(t_a\in I_j\), \(j\ge1\), dual Airy smoothing for \(r^5\) and
\eqref{eq:resdualsum} for \(F\) imply
\[
 \sup_{t_a<t_b<T_+}
 \|\A(-t_b)r(t_b)-\A(-t_a)r(t_a)\|_2
 \lesssim_\ell
 \left(\sum_{i\ge j-1}(b_i^*)^2\right)^{1/2}
 +\|r\|_{X([t_a,T_+))}^5\longrightarrow0
\]
as \(t_a\uparrow T_+\), by square summability and \eqref{eq:restail}.
Thus \(\A(-t)r(t)\to f_+\) strongly in \(L^2\), with
\(\|f_+\|_2^2=M(u)-M_*\) by \eqref{eq:resmasslimit}.

For any parameters satisfying \eqref{eq:resscales},
\(\A(-t)Q_{\lambda(t),z(t)}\rightharpoonup0\) in \(L^2\).
At a finite endpoint this follows from \(\lambda(t)\to0\)
and strong continuity of \(\A\). At infinity, dispersion gives
\[
 |(Q_{\lambda,z},\A(t)g)|\lesssim\sqrt\lambda\,t^{-1/3}\|Q\|_1\|g\|_1
 \longrightarrow0\qquad(g\in\mathcal S(\R)).
\]
By density, \(f_+=\mathrm{w}\!-\!\lim_{t\uparrow T_+}\A(-t)u(t)\)
is unique. In particular, at an infinite endpoint scattering would
imply strong convergence to this same limit, whereas
\(\|u(t)-\A(t)f_+\|_2\to\|Q\|_2>0\). At a finite endpoint scattering
is excluded by definition. This proves the \(L^2\) dichotomy.

\paragraph{Control from the initial time.}
For the chosen \(\rho_0\), take \(\rho\) from \eqref{eq:resvisits}
and decrease \(\delta_0\) so that \(\delta_0<\rho^2\).
In case~\textup{(ii)}, \(d(b)^2\to M(u_0)-M_*<\rho^2\) by
\eqref{eq:resmasslimit}. If \(d(0)\le\rho\), we may therefore
apply \eqref{eq:resreturn} on \([0,b]\) for \(b\) close to \(T_+\).
Letting \(b\uparrow T_+\), we obtain
\[
 \sup_{0\le t<T_+}d(t)^2\lesssim d(0)^2+M(u_0)-M_* .
\]
Return to the original sign of \(u(t)\). For \(u_0\) sufficiently
close to \(Q\) in \(L^2\), the preceding bound ensures that
\(\sup_{0\le t<T_+}d(t)<\min\{\rho_0,\alpha^*\}\).
The minimizing sign is positive at \(t=0\) and remains constant
by continuity (Section~\ref{sec:motionL2}). Consequently,
\[
 \inf_{\lambda>0,\,z\in\R}\|u(t)-Q_{\lambda,z}\|_2
 =d(t)<\alpha^*\qquad(0\le t<T_+).
\]
Thus the solution cannot exit the neighborhood of the positive
soliton orbit defined in Section~\ref{sec:transfer}.
Applying the forward result to \(u(-t,-x)\) proves the backward statement.
\end{proof}

\begin{proof}[Proof of Remark~\ref{rem:energyspace}]
For case~\textup{(i)}, the differentiated estimates in
Section~\ref{sec:conclusion} apply on the forward half-line.
In case~\textup{(ii)}, we may again take \(\iota=1\).
Write \(W=Q_{\lambda,z}\), \(r=u-W\), and set
\[
 a(t)=\min\{1,\lambda(t)\},\qquad
 m(t)=\sup_{y\in\R}\int_y^{y+a(t)}|r(t,x)|^2\dd x .
\]
We first show that \(m(t)\to0\) as \(t\uparrow T_+\).
For \(T_+=\infty\) this follows from \eqref{eq:resolution}
and the local decay \eqref{eq:localdecay} of \(\A(t)f_+\).
For \(T_+<\infty\), we have \(a(t)\to0\) by \eqref{eq:resscales}
and \(r(t)\to\A(T_+)f_+\) in \(L^2\), so the same conclusion
follows by absolute continuity of the integral.

\paragraph{Gradient asymptotics.}
Set \(L=1+\lambda^{-2}+\|r_x\|_2^2\).
On each interval of length \(a\), the fundamental theorem of
calculus applied to \(r^2\) gives
\[
 \|r\|_\infty^2\le a^{-1}m+2m^{1/2}\|r_x\|_2,\qquad
 \|r\|_6^6\le\|r\|_2^2\|r\|_\infty^4=o(L).
\]
Since \(\|W\|_6^6=\lambda^{-2}\|Q\|_6^6\), H\"older's inequality implies
\[
 \int_\R |W|^{6-j}|r|^j\dd x
 \le \|W\|_6^{6-j}\|r\|_6^j=o(L)
 \qquad(1\le j\le5).
\]
By \eqref{eq:resolution}, \(2(W,r)=M(u_0)-M_*-\|r\|_2^2=o(1)\).
Using \(W_{xx}=\lambda^{-2}W-W^5\), we obtain
\[
 (W_x,r_x)=-\lambda^{-2}(W,r)+(W^5,r)=o(L).
\]
As \(\mathcal E(W)=0\), energy conservation now reads
\[
 2\mathcal E(u_0)=\|r_x\|_2^2+o(L).
\]
Absorbing the term \(o(1)\|r_x\|_2^2\) shows that
\(L=O(1+\lambda^{-2})\). Consequently,
\[
 \|r_x\|_2^2=2\mathcal E(u_0)+o(1+\lambda^{-2}),\qquad
 \|u_x\|_2^2=\lambda^{-2}\|Q'\|_2^2+2\mathcal E(u_0)+o(1+\lambda^{-2}).
\]
These estimates hold as \(t\uparrow T_+\) without any assumption
on the limit of \(\lambda(t)\). In particular, \(\|u_x(t)\|_2\)
stays bounded wherever \(\lambda(t)\) is bounded below.
Whenever \(\lambda(t)\to0\), multiplication by \(\lambda(t)^2\)
proves both rescaled limits.

\paragraph{Strong convergence for bounded gradients.}
Suppose \(K=\sup_{0\le t<T_+}\|u_x(t)\|_2<\infty\).
The preceding argument shows that \(T_+=\infty\) and, for large \(t\),
\(\lambda(t)\ge c_K>0\). Choose \(j_0\) so that \(t_{j_0}\ge0\)
and \(\lambda(t)\ge c_K\) for \(t\ge t_{j_0}\). We restrict
to \(j\ge j_0\), so \(\lambda_j^{-1}\le c_K^{-1}\).
We show that the source \(\partial_x F\) satisfies the same
summability condition as \(F\) in
Lemma~\ref{lem:resdualsum}. In the coordinates of \(I_j\), each
spatial derivative costs a factor \(\lambda_j^{-1}\). Put
\[
 b_{j,1}=\lambda_j^{-1}\left(
 \|\chi^{-1}\partial_\xi G_j\|_{\N(J_j)}
 +\|\chi^{-1}\partial_\xi H_j\|_{L^1_\theta L^2_\xi(J_j)}\right),
 \qquad c_j=\|\chi r_j\|_{X(J_j)} .
\]
Since \(\|u_j\|_{X(J_j)}\le\epsilon_1\) by \eqref{eq:resshort},
\eqref{eq:dxsmall} and the scaling of the derivative imply
\[
 \|\partial_\xi u_j\|_{X(J_j)}\lesssim\|\partial_\xi u_j(0)\|_2\le
  \lambda_j K .
\]
This estimate and the explicit profile of \(W_j\) imply
\(\lambda_j^{-1}\|\partial_\xi r_j\|_X\lesssim_K1\).

Every term in \(\partial_\xi G_j\) contains a factor \(r_j\)
except \(5W_j^4\partial_\xi r_j\). For this term,
\[
 \|\chi^{-1}W_j^4\partial_\xi r_j\|_{\N}
 \le \|\chi^{-1}e^{\tau|\xi|}W_j^4\|_{L^2_\xi L^\infty_\theta}D_j(r)
 \lesssim D_j(r).
\]
In every other term we put the weight \(\chi\) on \(r_j\)
and \(\chi^{-2}\) on \(W_j\) or \(\partial_\xi W_j\).
Both weighted soliton factors are bounded in \(X\) by exponential
decay and \eqref{eq:resblock}. H\"older's inequality and
\eqref{eq:resshort} now give
\[
 \|\chi^{-1}(\partial_\xi G_j-5W_j^4\partial_\xi r_j)\|_{\N}
 \lesssim c_j(1+\|\partial_\xi r_j\|_X).
\]
Differentiating the profiles in \(H_j\) preserves their exponential
decay, so \(\|\chi^{-1}\partial_\xi H_j\|_{L^1_\theta L^2_\xi}
\lesssim a_j\) as in \eqref{eq:resdj}. Thus
\[
 b_{j,1}\lesssim_K D_j(r)+c_j+a_j,\qquad
 B_N:=\left(\sum_{j\ge N} b_{j,1}^2\right)^{1/2}\to0
\]
by \eqref{eq:resdj} and \eqref{eq:reslocr}.

The proof of Lemma~\ref{lem:resdualsum} uses only these source
norms, so \eqref{eq:resdualsum} and \eqref{eq:resretar} apply to
\(\partial_xF\) with \(b_j^*\) replaced by \(b_{j,1}\).
For \(N\ge j_0\) and \(J=[t_N,b]\) with \(b>t_N\), the differentiated Duhamel formula
for \eqref{eq:resr} implies
\[
 \|r_x\|_{X(J)}
 \lesssim_\ell\|r_x(t_N)\|_2+B_N+
 \|r\|_{X([t_N,\infty))}^4\|r_x\|_{X(J)} .
\]
By \eqref{eq:restail} we can absorb the last term for large \(N\),
uniformly in \(b\). Hence \(r_x\in X([t_N,\infty))\). For
\(t_N\le a<b\), dual smoothing gives
\[
 \|\A(-b)r_x(b)-\A(-a)r_x(a)\|_2
 \lesssim_\ell B_N+\|r\|_{X([t_N,\infty))}^4
                    \|r_x\|_{X([t_N,\infty))}\to0
 \quad(N\to\infty).
\]
Together with the \(L^2\) limit, this proves
\(\A(-t)r(t)\to f_+\) in \(H^1\). The same proof applies backward
in time by reflection.
\end{proof}

\paragraph{Bounds on the soliton scale.}
The spacetime bound on the radiation improves the scale estimate
\eqref{eq:resscales}. We use the modulation parameters
\(\lambda(t),z(t)\) of Section~\ref{sec:motionL2} and write
\(\eta=\sup_{t_0\le t<T_+}d(t)\).

\begin{cor}\label{cor:scaleintegral}
In alternative~\textup{(ii)} of Theorem~\ref{thm:resolution},
let \(\lambda(t)\) be the minimizing scale of Section~\ref{sec:motionL2}. Then
\[
 \int_{t_0}^{T_+}\left|\partial_t\big(\lambda^{3/2}\big)\right|^2\dd t
 \lesssim_\ell \eta^2 .
\]
If \(T_+<\infty\), then
\[
 \int_{t_0}^{T_+}\frac{\lambda(t)^3}{(T_+-t)^2}\dd t
 \lesssim_\ell\eta^2,\qquad
 \liminf_{t\uparrow T_+}
 \frac{\lambda(t)^3}{T_+-t}\log\frac{T_+-t_0}{T_+-t}=0 .
\]
If \(T_+=\infty\), then
\(\int_{t_1}^\infty \lambda(t)^3t^{-2}\dd t<\infty\)
for every \(t_1>\max\{0,t_0\}\).
\end{cor}
\begin{proof}
The modulation equations preceding \eqref{eq:resparam} and
\(|N|\lesssim Q^3|\varepsilon|^2+|\varepsilon|^5\) imply
\[
 |\alpha|\lesssim h+h^2+\|\varepsilon\|_5^5 .
\]
Here \(\alpha=\lambda_s/\lambda\), \(h\le\eta\) and
\(\int_0^\infty h^2\dd s\lesssim\eta^2\) by \eqref{eq:restube}.
For the remainder \(r=u-\iota Q_{\lambda,z}\), scaling, Minkowski's
inequality and \eqref{eq:restail} give
\[
 \int_0^\infty\|\varepsilon(s)\|_5^{10}\dd s
 =\int_{t_0}^{T_+}\|r(t)\|_5^{10}\dd t
 \le\|r\|_{X([t_0,T_+))}^{10}\lesssim_\ell\eta^{10}.
\]
Since \(\dd t=\lambda^3\dd s\), the function \(w(t)=\lambda(t)^{3/2}\)
satisfies
\[
 \int_{t_0}^{T_+}|w'(t)|^2\dd t
 =\frac94\int_0^\infty|\alpha(s)|^2\dd s\lesssim_\ell\eta^2 .
\]
At a finite endpoint, \(w(T_+)=0\) by \eqref{eq:resscales}.
Hardy's inequality therefore yields
\[
 \int_{t_0}^{T_+}\frac{w(t)^2}{(T_+-t)^2}\dd t
 \le4\int_{t_0}^{T_+}|w'(t)|^2\dd t .
\]
With \(y=\log((T_+-t_0)/(T_+-t))\), the left side is the integral
of \(\lambda(t)^3/(T_+-t)\) against \(\dd y\). If the stated
limit inferior were positive, the integrand would be bounded below
by \(c/y\) for all large \(y\), a contradiction.
At an infinite endpoint, apply Hardy's inequality to \(w(t)-w(t_1)\)
with weight \((t-t_1)^{-2}\) and use
\(\int_{t_1}^\infty t^{-2}\dd t<\infty\).
\end{proof}

\paragraph{Two singular ends.}
If both ends are singular, Lemma~\ref{lem:rescompact} puts the whole
orbit in the tube. Uniqueness of the minimizing parameters makes
them consistent on overlapping intervals. By \eqref{eq:resmasslimit},
\(d(t)^2\to e:=M(u)-M_*\) at each end.
Apply \eqref{eq:resreturn} on compact intervals with endpoints
sufficiently close to the ends of \(I\), then exhaust \(I\).
Together with \eqref{eq:restail} forward and backward from zero,
this yields
\begin{equation}\label{eq:restwoends}
 \sup_{t\in I} d(t)^2+\int_{\R}\big(k+|q_s|\big)\dd s
 +\|u-\iota Q_{\lambda(t),z(t)}\|_{X(I)}^2\lesssim e .
\end{equation}
Here \(s(0)=0\), and \(s\) ranges over \(\R\) by Section~\ref{sec:resgeom}
in each time direction.

\paragraph{Mass quantization.}
We return to alternative~\textup{(ii)} of Theorem~\ref{thm:resolution}.
For any fixed \(R>0\), \eqref{eq:resblock} and \eqref{eq:reslocr} imply
\[
 \sup_{t\in I_j}\int_{|x-z(t)|\le R\lambda(t)}|r(t,x)|^2\dd x
 \lesssim_R\|\chi r_j\|_{L^\infty_\theta L^2_\xi(J_j)}^2\to0 .
\]
The rescaled profiles thus converge to \(\iota Q\) in \(L^2(-R,R)\).
Letting \(R\to\infty\), we conclude that
\begin{equation}\label{eq:resquant}
 \lim_{R\to\infty}\lim_{t\uparrow T_+}
 \int_{|x-z(t)|\le R\lambda(t)}|u(t,x)|^2\dd x=M_* .
\end{equation}
Suppose now that \(T_+<\infty\) and set \(u^*=\A(T_+)f_+\).
By Section~\ref{sec:resgeom}, \(z(t)\to z_*\in\R\cup\{+\infty\}\).
For \(\varphi\in C_c(\R)\), set \(\varphi(+\infty)=0\). Then
\[
 \lim_{t\uparrow T_+}\int_\R\varphi(x)|u(t,x)|^2\dd x
 =M_*\varphi(z_*)+\int_\R\varphi(x)|u^*(x)|^2\dd x .
\]
Indeed, \(\lambda(t)\to0\) by \eqref{eq:resscales}, while
\eqref{eq:resolution} and strong continuity of the Airy group imply
\(r(t)\to u^*\) in \(L^2\). The soliton contribution follows by
dominated convergence after the change of variables \(x=z(t)+\lambda(t)y\).
The cross term tends to zero in \(L^1\) by truncating \(Q\) and using
absolute continuity of the integral of \(|u^*|^2\).

\paragraph{Absence of compact sequences above the threshold.}
If \(0<M(u)-M_*\le\delta_0\), no sequence \(t_n\uparrow T_+\) at a singular end
can yield a strongly convergent \(L^2\) subsequence of the full solution
modulo translations and dilations. Indeed, parameters escaping relative
to the core make the transformed \(Q\) weakly zero. The weak limit could
then have norm at most \(\sqrt{M(u)-M_*}\). For parameters remaining compact
relative to the core, \eqref{eq:resquant} and local convergence force the
limit to be a signed soliton of mass \(M_*\). Strong \(L^2\) convergence
would preserve the full mass, whereas both possible weak limits have
strictly smaller mass.

\appendix
\section{Construction of the local flux}\label{sec:build}
We prove Proposition~\ref{prop:flux}. Throughout this appendix \(m<\pi\), so \((s,r)\) takes values in the compact square \(K_m=[\delta,\pi-\delta]^2\subset(0,\pi)^2\).

\subsection{Currents for the interior ranks}
For \(u\in C_tH^5_x\cap C_t^1H^2_x\), the factors \(u,z\) are
differentiable in \(L^2\) and the currents vanish at spatial infinity.
With \(s_x=u^2\) and \(r_x=z^2\), the two conservation laws read
\begin{align}
 s_t=-j,\qquad j&=2uz_x-z^2+2hu^3z+(1+h^2)u^6/4,\notag\\
 r_t=-j_z,\qquad j_z&=2zz_{xx}-z_x^2-3u^4z^2/4+6huz^3 .
 \label{eq:currents}
\end{align}
Set \(a_1=3hu^2/2\) and \(d=(1+h^2)u^5/4\). Since
\(u_x=z+hu^3/2\) and \(h_x=-(1+h^2)u^2\),
\[
 \mathcal R=u_{xx}+3u^5/4=z_x+a_1z+d .
\]
The mass current thus takes the form
\[
 j=2u\mathcal R-u_x^2-u^6/4=2uz_x-z^2+2hu^3z+ud .
\]
For the second current we differentiate once more to obtain
\[
 \mathcal R_x=z_{xx}+a_1z_x+3huz^2
        +\tfrac14(5h^2-1)u^4z+\tfrac12 hu^2d .
\]
Recall from Section~\ref{sec:monotone} that
\((u_x^2-u^6/4)_t=-\partial_x(2u_x\mathcal R_x-\mathcal R^2)\).
We now differentiate \eqref{eq:primitive} in time. Substituting
\(h_t=-(1+h^2)s_t=(1+h^2)j\), we arrive at
\begin{align*}
 j_z&=2u_x\mathcal R_x-\mathcal R^2+\tfrac14(hu^4)_t\\
    &=2z\mathcal R_x-\mathcal R^2+\tfrac14(1+h^2)u^4j\\
    &=2zz_{xx}-z_x^2+6huz^3+
    \left(\tfrac{5h^2-1}{2}-\tfrac{9h^2}{4}-\tfrac{1+h^2}{4}\right)u^4z^2.
\end{align*}
The coefficient in parentheses reduces to \(-3/4\).

\subsection{Tangent line to the sine curve}
\begin{lem}\label{lem:range}
The functions in \eqref{eq:bp} are smooth on the open square, with \(b>0\). Write
\[
 T=15b^2,\qquad W=(1+b)^2(1+5b^2),\qquad Y=T/W .
\]
Then \(0\le y\le Y<7/9\) and \((1+b)^2y<3\).
\end{lem}
\begin{proof}
Let \(d=|r-s|>0\). If \(r>s\), then \(s<\pi-d\), so
\(\cot s>-\cot d\). If \(r<s\), then \(s>d\) and \(\cot s<\cot d\).
In either case,
\[
 b^{-2}\ge1-d\cot d\ge\frac{5d^2}{15-d^2}.
\]
For the second inequality, set
\[
 f(d)=(15-6d^2)\sin d-(15d-d^3)\cos d,\qquad
 g(d)=(3-d^2)\sin d-3d\cos d .
\]
Since \(g(0)=0\) and \(g'(d)=d\int_0^d t\sin t\dd t>0\)
on \((0,\pi)\), we have \(f'(d)=d g(d)>0\). As \(f(0)=0\),
\[
 1-d\cot d-\frac{5d^2}{15-d^2}
 =\frac{f(d)}{(15-d^2)\sin d}>0 .
\]
Consequently \((1+5b^2)d^2\le15\), so
\[
 y=\frac{b^2d^2}{(1+b)^2}\le\frac{15b^2}{W}=Y.
\]
At \(d=0\) the same bound holds since \(p=0\).
The arithmetic--geometric mean inequality gives
\[
 \frac{15}{Y}=6+(b^{-2}+5b^2)+(2b^{-1}+10b)
 \ge 6(1+\sqrt5)>\frac{135}{7}.
\]
Finally, \((1+b)^2Y=15b^2/(1+5b^2)<3\).
\end{proof}

\subsection{Completing the square}\label{sec:uncorrected}
Expanding the divergence in \eqref{eq:production} and setting
\(K=\widehat K+n_s\), \(C=\widehat C+n_r\), we can write the flux as
\begin{equation}
 \F=2nzz_x+3H+Juz+A_0u^4+Ku^2z^2+Cz^4 .
 \label{eq:reflux}
\end{equation}
Write \(a=\B_s\). The term \(-2nzz_{xx}\) in \(aj-nj_z\) cancels against the first term in
\[
 (2nzz_x)_x=2nzz_{xx}+2nz_x^2+2(n_su^2+n_rz^2)zz_x.
\]
Similarly,
\((A_0u^4)_x=((A_0)_s+2hA_0)u^6+4A_0u^3z+(A_0)_ru^4z^2\).
The \(u^6\) term cancels precisely when
\[
 (A_0)_s+2hA_0=-\tfrac14(1+h^2)a .
\]
Since \(\partial_s\sin^2s=2h\sin^2s\), we can use an integrating factor to obtain
\[
 \partial_s(A_0\sin^2s)=-\tfrac14\B_s,\qquad
 A_0=-\tfrac14(1+h^2)\B ,
\]
where we set the integration constant to zero. After adding \(Cz^4\)
and completing the square in \(z_x\), we find that the coefficient of \(z^6\) is
\[
 C_r-\frac{(n_r+2C)^2}{3n}
 \ \stackrel{C=n_r}{=}\ n_{rr}-\frac{3n_r^2}{n}
 =-\tfrac12 n^3(n^{-2})_{rr}.
\]
For \(n=b\) it vanishes since \(b^{-2}=1+(r-s)\cot s\) is affine in \(r\).
This fixes the leading terms in \eqref{eq:weight} and \(C\).

For the moment leave \(H,J,K,C\) arbitrary. The coefficients of
the square in \(z_x\) are
\[
 V=(2a+J)/6,\qquad \mathfrak m=(n_s+K)/3,\qquad \gamma=(n_r+2C)/3.
\]
To express the remainder, put
\[
 X_0=V+(1+h\B/2-a)/3,\qquad P_0=(K-hn)/3,\qquad I_0=\mathfrak m-hn/2 .
\]
For column vectors and matrices, the superscript \(\mathsf T\) denotes
transpose. Define the two symmetric matrices by
\begin{equation}
 A=n\partial_s\mat{H&X_0\\X_0&P_0}
                -\mat{V\\I_0}\mat{V&I_0}
 \label{eq:Araw}
\end{equation}
and
\begin{equation}
 B_1=\mat{
 n(H_r-a+2V)&n(V_r+I_0-nh/2)-V\gamma\\
 *&n(C_s+K_r)/3-2\mathfrak m\gamma}.
 \label{eq:Braw}
\end{equation}
The remaining scalar coefficient is \(F_1=n C_r/3-\gamma^2\).
In fact, for \(w=(1,uz)\tr\),
\begin{align}
 \frac n3\Phi={}&(nz_x+Vu+\mathfrak m u^2z+\gamma z^3)^2\notag\\
 &\quad+u^2w\tr A w+z^2w\tr B_1w+ F_1 z^6 .
 \label{eq:square}
\end{align}
To verify \eqref{eq:square}, set \(L=Vu+\mathfrak m u^2z+\gamma z^3\).
In particular, the terms in \(u^2zz_x\) from \((2nzz_x+Ku^2z^2)_x\)
have coefficient \(2(n_s+K)=6\mathfrak m\).
All \(z_x\)-terms in \(aj-nj_z+\F_x\) combine to
\[
 3nz_x^2+6Lz_x=\frac3n(nz_x+L)^2-\frac3nL^2.
\]
With \(s_x=u^2,\ r_x=z^2,\ u_x=z+hu^3/2\), the next two coefficients satisfy
\[
 \begin{gathered}
 2ha+J_s+hJ/2+4A_0=6(X_0)_s+3hV,\\
 3n/4+K_s+hK+(A_0)_r=3(P_0)_s+3h\mathfrak m-3h^2n/4 .
 \end{gathered}
\]
For the terms involving \(B_1\) and \(F_1\), the coefficients
before subtracting \(3L^2/n\) are
\[
 \begin{array}{c|cccc}
 \text{monomial}&z^2&uz^3&u^2z^4&z^6\\ \hline
 \text{coefficient}&3H_r-a+J&-6hn+J_r+2K&C_s+K_r&C_r .
 \end{array}
\]
Subtracting \(3L^2/n\) and multiplying by \(n/3\) recovers
\eqref{eq:Araw}--\eqref{eq:Braw}.

\paragraph{Conditions on the diagonal.}
Positivity determines several coefficients of the flux. Retain
\mbox{\(\B=-2p+O(p^3)\)} and \(H(s,s)=0\). On the diagonal \(a=n=1\), and
\[
 A_{11}+(B_1)_{11}=-(1-V)^2 .
\]
If \(A,B_1\ge0\), both first diagonal entries vanish. By
\eqref{eq:Araw}--\eqref{eq:Braw},
\[
 V=1,\qquad H_s=-H_r=1,\qquad J=4,
\]
and the off-diagonal entries must vanish as well,
\[
 |A_{12}|^2\le A_{11}A_{22}=0,\quad |(B_1)_{12}|^2\le(B_1)_{11}(B_1)_{22}=0 .
\]
On \(r=s\), \(n_s=-n_r=a_s=h/2\) and \(V_s+V_r=0\). Hence
\[
 0=A_{12}+(B_1)_{12}=V_s+V_r-h/2-\gamma,
 \qquad \gamma=C=-h/2 .
\]
Choosing \(V_r=h/2\) makes \(0=A_{12}=V_s-I_0=-\mathfrak m\), so \(K=-h/2\).
The quadratic part of \(\Phi\) is then \(3(z_x+u)^2\).

\paragraph{Why a correction is needed.}
Start with \(\B=-2p\), so \(n=b\). Choose
\[
 C=b_r,\qquad K=-b_s,\qquad V=1/b,\qquad J=6/b-2a .
\]
In particular \(\mathfrak m=0\).
We integrate \(H_r=a-2V\) subject to \(H(s,s)=0\) and obtain
\mbox{\(H=-2p/b^2-2p^3/3\)}. With these choices, \(C_s+K_r=0\) and
\[
 (B_1)_{12}=b\big((1/b)_r-hb\big)-b_r/b
 =-2b_r/b-hb^2=0 .
\]
Thus \(B_1=0\), while \((b^{-2})_{rr}=0\) implies \(F_1=0\).
It remains to examine \(A_{22}\). Substituting
\(b_s/b=(h+b^2(r-s))/2\), we find
\[
 \frac3b A_{22}
 =-b_{ss}-h b_s+(1+h^2/4)b
 =b^3\left(2-\tfrac34 b^2(r-s)^2\right).
\]
Along \(s\downarrow0,\ 0<r=o(s^3)\),
\[
 b^{-2}=1-s\cot s+r\cot s\sim s^2/3,\qquad
 2-\tfrac34 b^2(r-s)^2\longrightarrow-\tfrac14 .
\]
This choice therefore fails near the endpoint.

\subsection{Choosing the correction}\label{sec:cubic}
We seek positivity throughout the larger region \(0\le y\le Y(b)\)
from Lemma~\ref{lem:range}. The failure of \(A_{22}\) near the boundary
leads us to examine the upper edge \(y=Y(b)\) as \(b\to\infty\).

\paragraph{Cubic term.}
For \(\tau>0\) set
\[
 \B_\tau=-2p(1+\tau p^2/3),\qquad n_\tau=-\partial_r\B_\tau=b(1+\tau p^2).
\]
Set \(C_\tau=b_r+\tau b^2p\,w(b)\) and evaluate
\(F^{(\tau)}=36F_1/b^4\) with \(n=n_\tau\) and \(C=C_\tau\).
For \(p\ne0\), the identities \(2p_r=b\) and \(2pb_r=b^2(b-1)\)
give
\[
 \gamma=b_r+\frac{\tau b^2p}{6}\big(b+1+4w(b)\big),\qquad
 (b^2p\,w(b))_r=\frac{b^3}{2}\big((2b-1)w+b(b-1)w'\big).
\]
For polynomial \(w\), substitution into \(F_1=nC_r/3-\gamma^2\)
shows that \(F^{(\tau)}\) is polynomial in \(b,y\) and affine in \(y\).
We evaluate this polynomial at \(y=0\) with \(b\) free, although
\(p=0\) forces \(b=1\) in the original variables. For quadratic
\(w\) the cubic terms in \(b\) cancel in
\[
 \frac{F^{(\tau)}(b,0)}{3\tau}
 =2b(b-1)w'+(6-4b)w+b^2-6b+5 .
\]
Prescribing \(\tfrac12(b^2+(1-b)^2)\) on the right fixes
\(w=(2b^2+2b-3)/4\). With this choice,
\[
 F^{(\tau)}=\frac{\tau}{2}
 \left[3\big(b^2+(1-b)^2\big)-\tau(8b^4+2b^2+6b-1)y\right].
\]
At \(y=Y\), we use \(b^2Y\to3\) as \(b\to\infty\) to compute
\[
 \lim_{b\to\infty}b^{-2}F^{(\tau)}(b,Y)=3\tau(1-4\tau).
\]
The same limit holds along \(s\downarrow0\), \(0<r=o(s^3)\).
Indeed, \(b^{-2}\sim s^2/3\) and \(y=b^2(r-s)^2/(1+b)^2\) imply
\(b^2y\to3\). We take \(\tau=1/4\), the largest value allowed by
this limit in the above family. This recovers
\eqref{eq:weight}. To see why it works on the whole region, put
\(F=F^{(1/4)}\) and \(Y_0=3/(1+b)^2\). Then
\begin{equation}
 \frac{32}{3}(1+b)^2 F(b,Y_0)
 =(8b+1)(b-1)^2+(3b-2)^2>0 .
 \label{eq:Fsquare}
\end{equation}
Since \(F\) is affine in \(y\) and \(Y<Y_0\), we have \(F>0\) on \(0\le y\le Y\).

\paragraph{Matrix terms.}
On \(r=s\) both forms vanish on the first coordinate axis.
To quantify this~\mbox{degeneracy},~set
\[
 b^2 A=\mathsf D P\mathsf D,\qquad B_1=\mathsf D N\mathsf D,
 \qquad \mathsf D=\operatorname{diag}(p,b/6).
\]
We first take \(p\ne0\). The formulas in Appendix~\ref{sec:sign}
extend \(P,N\) across \(p=0\).

Consider \(H=p(-2+y h_*(b))/b^2\), \(J=8/b-4+y j_*(b)/b\)
and \(K=-bh/2+(k_0+k_1 b)p\), where \(h_*,j_*\) are quadratic.
For a polynomial \(f\), write \([b^k]f\) for the coefficient of
\(b^k\) (and analogously for other variables). Write \(j_2=[b^2]j_*\). Along \(y=Y\) as \(b\to\infty\),
\[
 P_{11}=O(b^3),\qquad P_{12}=-2(1+j_2)b^3+O(b^2),\qquad
 P_{22}=O(b^2).
\]
Thus positivity on the enlarged region requires \(j_2=-1\), since
otherwise \(P_{12}^2\) would grow faster than \(P_{11}P_{22}\).
The coefficient of \(b^2\)
in \(P_{22}\) is \(24(9/10-k_1)\). Setting it to zero leaves
\(P_{22}=O(b)\).

For \(\sigma>0\) put \(\alpha=1+\sigma\). We take
\begin{equation}
 \begin{gathered}
 H=\frac p{b^2}\left[-2+
 \left(\frac14+\frac{2\alpha^2}3 b+
             \left(1-\frac{\alpha}3\right)b^2\right)y\right],\\
 J=\frac8b-4-\frac{y}{b}\left(\frac14+3\alpha b+b^2\right),
 \qquad K=-\frac{bh}{2}+\left(\frac{2-\alpha}{3}+\frac9{10}b\right)p .
 \end{gathered}
 \label{eq:aux}
\end{equation}
With \(A_0=-(1+h^2)\B/4\) as before, the scalar correction fixes
\[
 C=b_r+\frac{b^2p}{16}(2b^2+2b-3),\qquad
 \gamma=b_r+\frac{b^2p}{24}(b+2)(2b-1) .
\]
\needspace{8\baselineskip}
At the origin the determinant factors as
\[
 \det P(0,0)=\left(\frac78+\frac{\sigma}3\right)
                      \left(\frac14-\frac{4\sigma}3\right).
\]
On the upper boundary the rescaled entries satisfy
\[
 \lim_{b\to\infty}
 \mat{P_{11}/b^3&P_{12}/b^2\\ P_{12}/b^2&P_{22}/b}_{y=Y}
 =\mat{\sigma&9\sigma-7/3\\ 9\sigma-7/3&12(\sigma+1/5)} .
\]
For this limit, substitute \(Y=3b^{-2}-6b^{-3}+\tfrac{42}{5}b^{-4}
-\tfrac{54}{5}b^{-5}+O(b^{-6})\) into \eqref{eq:Araw} and use \eqref{eq:deriv}.
The limiting determinant \(12\sigma(\sigma+1/5)-(9\sigma-7/3)^2\)
is increasing but negative on \(0\le\sigma\le1/7\). Positivity of both
determinants requires \(1/7<\sigma<3/16\). The only reciprocal integer in this range is
\[
 \sigma=1/6,\qquad \alpha=7/6 .
\]
We fix these values for the rest of the proof. Appendix~\ref{sec:sign}
establishes positivity between the endpoints.

\paragraph{Bounds at the endpoints.}
For \(0<s\le s_0<\pi/2\),
\[
 b^{-2}=1-s\cot s+r\cot s\asymp s^2+r/s,\qquad
 p=(b^{-1}-1)\tan s .
\]
In particular \(b\gtrsim\sqrt{s}\). By Lemma~\ref{lem:range},
\[
 |p|\le b|r-s|,\qquad |p|\lesssim s(1+b^{-1}),\qquad b^2p^2<3 .
\]
In \eqref{eq:aux} and \eqref{eq:weight}, the bound
\(p^2(1+b+b^2)\lesssim1\) ensures that
\(|J|\lesssim1+b^{-1}\) and \(n=b(1+p^2/4)\lesssim b\). Moreover,
\begin{gather*}
 |H|\lesssim b^{-2}|p|\lesssim b^{-1}|r-s|,\\
 |A_0|\lesssim s^{-2}|p|\lesssim(1+b^{-1})/s .
\end{gather*}
For the derivatives, we use \(b^2|r-s|\lesssim s^{-1}\) in \eqref{eq:deriv} to deduce
\[
 |b_s|=\tfrac b2|h+b^2(r-s)|\lesssim b/s,\qquad
 |p_s|\lesssim 1+b^{-1}.
\]
In particular,
\[
 |\widehat K|\le |K|+|n_s|
 \lesssim b/s+(1+b)|p|+|b_s|+b|p p_s|\lesssim b/s .
\]
For the last coefficient,
\[
 \widehat C=C-n_r=b^2p(2b^2-5)/16,\qquad
 |\widehat C|\lesssim s(b+b^4).
\]
Reflection \((s,r)\mapsto(\pi-s,\pi-r)\) sends
\((b,h,p)\) to \((b,-h,-p)\) and preserves these bounds.

\paragraph{Interior coercivity.}
For \eqref{eq:aux} with \(\alpha=7/6\) we have
\begin{equation}
 b^2 A=\mathsf D\,P\,\mathsf D,\qquad B_1=\mathsf D\,N\,\mathsf D,\qquad
 F_1=b^4F/36 .
 \label{eq:normalizedform}
\end{equation}
All factors extend smoothly across \(p=0\). On \(J_0\times[0,\pi]\),
strict concavity of \(\sin\) and compactness imply
\(b\asymp_{J_0} n\asymp_{J_0}1\) and \(|p|\asymp_{J_0}|s-r|\).
By Lemma~\ref{lem:algebra} and the scalar bound \eqref{eq:Fsquare},
\[
 \min\{\lambda_{\min}(P),\lambda_{\min}(N),F\}\ge c(J_0)>0 .
\]
Recall that \(w=(1,uz)\tr\). Discarding the square in \eqref{eq:square}
leaves the lower bound
\begin{align*}
 \Phi&\gtrsim_{J_0}(u^2+z^2)|\mathsf D w|^2+z^6
  =(u^2+z^2)\big(p^2+b^2u^2z^2/36\big)+z^6\\
 &\gtrsim_{J_0}(s-r)^2u^2+u^4z^2+z^6 .
\end{align*}
This proves \eqref{eq:positive} and completes the proof of
Proposition~\ref{prop:flux}.\hfill\(\square\)

\section{Positivity of the two quadratic forms}\label{sec:sign}

\begin{lem}\label{lem:algebra}
For \eqref{eq:aux} with \(\alpha=7/6\), the matrices \(P,N\) in
\eqref{eq:normalizedform} extend polynomially in \(b,y\). Both
are positive definite for \(b>0\) and \(0\le y\le Y(b)\).
\end{lem}

\begin{proof}
For symmetric matrices, \(P>0\) means positive definiteness. For the first matrix we exploit a rank-one identity and concavity in \(y\).
For the second, we bound the two parts of the off-diagonal entry separately.

\paragraph{Rank-one term.}
For \(p\ne0\), the definitions in \eqref{eq:bp} imply \(bph=1-b\). Differentiating, we obtain
\begin{align}
 2p b_s&=1-b+b^2(1+b)y,& 2b p_s&=1-2b+b^2y,\notag\\
 2p b_r&=b^2(b-1),& 2p_r&=b .
 \label{eq:deriv}
\end{align}
Write \(d=(d_1,d_2)\tr\), where
\[
 bV=c+yd_1,\qquad 6\mathfrak m=pd_2 .
\]
The terms linear in flux derivatives in \eqref{eq:Araw} define a symmetric matrix \(D\) by
\begin{equation}
 \begin{aligned}
 yD_{11}&=b^3H_s-c-2yd_1,\\
 pD_{12}&=b^2(2ha+J_s+hJ/2+4A_0)-pd_2,\\
 D_{22}&=12b(3n/4+K_s+hK+(A_0)_r).
 \end{aligned}
 \label{eq:D}
\end{equation}
In the first entry of \(b^2A\), the constant and linear terms in
\(yd_1\) cancel,
\[
 b^2 A_{11}=c(c+2yd_1+yD_{11})-(c+yd_1)^2
            =y(cD_{11}-yd_1^2).
\]
The same correction occurs in the other entries. Factoring as in \eqref{eq:normalizedform}, we find
\begin{equation}
 P=cD-ydd\tr .
 \label{eq:gram}
\end{equation}

To track the dependence on \(y\), set \(\xi=2bp_s\), \(\eta=2pb_s\).
In terms of the polynomials \(h_*,j_*\) from~\eqref{eq:aux},
\[
 H=p(-2+yh_*)/b^2,\qquad J=(8-4b+yj_*)/b .
\]
If \(k=(2-\alpha)/3+9b/10\), then \(K=-bh/2+pk\).
For any differentiable function \(f\) of \(b\),
\[
 2b\,\partial_s(p^\ell f(b))
   =p^{\ell-1}\big(\ell\xi f+b\eta f'\big).
\]
For the two components of the vector, this rule gives
\[
 d_1=\frac{j_*-2+b-2cb^2}{6},\qquad
 d_2=b^2(1+b)c+\frac{1-b}{4}+\frac{\xi}{2}+2k .
\]
For the entries in \eqref{eq:D}, the same rule leads to
\begin{align*}
 D_{11}&=b^2(1+2b)-\tfrac14-2d_1
      +(\tfrac32\xi-\eta)h_*+\tfrac12b\eta h_*',\\
 D_{12}&=\tfrac12 b\eta j_*'+\big(\xi-\tfrac12 b^2(1+b)y\big)j_*-d_2\\
       &\qquad+\tfrac16\big(b^2(3b-2)y-12b^3-29b^2+7b-2\big),\\
 D_{22}&=6b\eta k'+6(\xi+2-2b)k
       +\tfrac34(4b^4+4b^2 y+21b^2-2b+1).
\end{align*}
Thus \(D=D_0+yD_1\) and \(d=v_0+yv_1\), with both \(D_1\) and
\(v_1\) divisible by \(b^2\). These formulas extend to \(p=0\).

\paragraph{Determinant of the first matrix.}
Let \(\sym(D)\) denote the adjugate of \(D\).
By \eqref{eq:gram} and the linearity of the adjugate in dimension two, we obtain
\begin{equation}
 \frac{\det P}{c}
 =c\det D-yd\tr\sym(D)d=:\Delta(y)=\sum_{j=0}^4\delta_j y^j .
 \label{eq:detlemma}
\end{equation}
For \(J_i=\sym(D_i)\), we have \(\delta_0=\det D_0\) and \(\delta_4=-v_1\tr J_1v_1\).
The intermediate coefficients are
\begin{align*}
 \delta_1&=\operatorname{tr}(J_0D_1)+\delta_0/4-v_0\tr J_0v_0,\\*
 \delta_2&=\det D_1+\tfrac14\operatorname{tr}(J_0D_1)
           -2v_0\tr J_0v_1-v_0\tr J_1v_0,\\*
 \delta_3&=\tfrac14\det D_1-v_1\tr J_0v_1-2v_0\tr J_1v_1 .
\end{align*}
Write \(f\pos g\) if every coefficient of \(f-g\) is nonnegative.
Substituting \(v_1=\tfrac{b^2}{12}(-1,3(b+3))\tr\) and
\(J_1=\sym(D_1)\) into \(-\delta_4=v_1\tr J_1v_1\), we find
\[
 -\delta_4=\frac{b^6}{17280}
 \big(785+1956b+4233b^2+1550b^3+140b^4\big)\pos0 .
\]
We seek a cubic lower bound
\[
 \psi(y)=\Delta(y)-y^3(K_*+y\delta_4).
\]
At \(Y=T/W\) the last term in \(W^3\Delta(Y)\) is \(T^3Y\delta_4\).
Since \(b^6\) divides \(\delta_4\), the bound
\(3T^3|\delta_4|/(1+b)^2\) for this term starts at order \(b^{12}\).
We therefore split off the terms of degree at least twelve.
Starting with \(\mathcal P_0=\delta_0\), set
\(\mathcal P_i=W\mathcal P_{i-1}+T^i\delta_i\) for \(1\le i\le3\).
Define \(K_*\) by polynomial division,
\begin{equation}
 \mathcal P_3=R(2b)+T^3K_*,
 \qquad \deg R<12,\quad b^6\mid K_* .
 \label{eq:splitpoly}
\end{equation}
The endpoint behavior in Appendix~\ref{sec:build}
explains the cancellation of the highest powers. Indeed, on \(y=Y\),
the entries of \(P\) have orders \(O(b^3),O(b^2),O(b)\), so
\[
 \mathcal P_3=W^3\det P(b,Y)/c-T^3Y\delta_4=O(b^{16})
 \qquad (b\to\infty).
\]
Here we used \(\deg\delta_4=10\).
Thus only powers \(b^6,\ldots,b^{10}\) can occur in \(K_*\).

Write \(a_{i,k}=[b^k]\mathcal P_i\), taking coefficients of negative
index to be zero. Since \(T=15b^2\), the recurrence for \(1\le i\le3\) reads
\[
 a_{i,k}=\sum_{j=0}^4 w_j a_{i-1,k-j}+15^i[b^{k-2i}]\delta_i,
 \qquad (w_0,\ldots,w_4)=(1,2,6,10,5).
\]
Combining \(-\delta_4\pos0\) with the five coefficients
\([b^j]K_*=15^{-3}a_{3,j+6}\), \(6\le j\le10\), we obtain
\[
 (1+b)^2K_*+3\delta_4\pos b^6/12 .
\]
As \((1+b)^2y<3\), we conclude that \(K_*+y\delta_4\ge0\), so
\(\psi\le\Delta\). To prove concavity, put
\mbox{\(Z=(1-3b)^2(1+3b/2+2b^2)/14\)}. Comparing coefficients in the
expressions for \(\delta_2,\delta_3\), we find
\begin{equation}
 -\delta_2\pos b^2Z,\qquad -\delta_2-3(\delta_3-K_*)\pos b^2Z .
 \label{eq:concavity}
\end{equation}
Since \(0\le y<1\), we can take a convex combination of these bounds to obtain
\[
 \tfrac12\psi''=(1-y)\delta_2+y\big(\delta_2+3(\delta_3-K_*)\big)
 \le-b^2Z .
\]
At the lower endpoint,
\[
 \psi(0)=\det D_0\pos
 \frac{(1-7b/2)^2(1+10b/3)}{40}
       +\frac94 b^3(1-9b/10)^2>0 .
\]
Write \(r_j=[x^j]R=2^{-j}[b^j]\mathcal P_3\) for \(0\le j\le11\)
and \(r_j=0\) otherwise. For \(s_j=\max\{-r_j,0\}\), the recurrence implies
\[
 \{j:s_j>0\}=\{2,8,10\},\qquad
 2r_j\ge s_{j-1}+s_{j+1}\quad(j=1,3,\ldots,11).
\]
Each negative coefficient of even degree can therefore be paired with
its two odd neighbors. At \(j=9\) the two pairs share \(x^9\). Equivalently,
\begin{equation}
 R(x)\pos R(0)+\tfrac12(1-x)^2
    \big(s_2 x+s_8 x^7+s_{10}x^9\big),\qquad R(0)=\det D_0(0)>0 .
 \label{eq:oneendpoint}
\end{equation}
At the upper endpoint, \eqref{eq:splitpoly} and \eqref{eq:oneendpoint}
give \(W^3\psi(Y)=\mathcal P_3-T^3K_*=R(2b)>0\).
By concavity,
\[
 \det P\ge c \psi(y)\ge c\big[(1-y/Y)\psi(0)+(y/Y)\psi(Y)\big]>0 .
\]
At \(y=0\), \(P=D_0\) and
\[
 (D_0)_{11}=\frac58+\frac{67}{54}b+\frac{35}{54}b^2+\frac16 b^3>0 .
\]
Since \(\det P>0\) throughout the interval, \(P\) remains positive
definite by continuity.

\paragraph{Second quadratic form.}
In \eqref{eq:Braw} the corresponding identities are
\begin{align*}
 3y N_{11}&=n(-a+3H_r+J),\\
 bp N_{12}&=n(-6hn+J_r+2K)-6\gamma V,\\
 b^2 N_{22}/12&=n(C_s+K_r)-6\gamma \mathfrak m.
\end{align*}
At \(b=y=0\) the form takes the value \(1/12\) on \((3,1)\tr\).
We use this vector as our second basis vector and write
\[
 S=\mat{1&3\\0&1},\qquad S\tr N S=(n_{ij})_{1\le i,j\le2}.
\]
In this basis the low and high powers of \(b\) in \(n_{12}\)
have opposite signs. With \(\theta=y/4=c-1\), we have
\[
 n_{12}=-(\beta_0+b\beta_1)+b^2g,\qquad
 \beta_0=\frac{5-22\theta}{72},\qquad \beta_1=\frac{46-29\theta}{180}.
\]
Since \(0\le\theta\le7/36\), both coefficients are positive and
\begin{align*}
 g&=\frac5{36}+\frac{25}{18}\theta+\frac{\theta^2}{3}
   +\left(1+\frac{17}{6}\theta+\theta^2\right)b
   +\theta\left(1+\frac23\theta\right)b^2\\
 &\le\frac12+b\left(1+\frac45y+\frac3{10}yb\right).
\end{align*}
As \(g\ge0\), it suffices to bound \(\beta_0+b\beta_1\) and \(b^2g\)
separately by \(\sqrt{n_{11}n_{22}}\).

By \eqref{eq:deriv}, the first diagonal entry satisfies
\[
 n_{11}=c\left(\frac58+\frac{25}{54}b(b+1/2)+\frac{\theta}{3}b^2\right)
 \ge\frac{5c}{8}+\frac49 b^2 .
\]
To estimate \(n_{22}\), we isolate a quadratic in \(b\) with coefficients
affine in \(y\). Set
\[
 q(b)=\frac1{12}-\frac{5\theta}{18}
       +\left(\frac{3\theta}{4}-\frac{13}{20}\right)b
       +\left(\frac{53}{30}+3\theta\right)b^2 .
\]
The remaining terms satisfy
\begin{align*}
 n_{22}-q(b)
 &=b^2\theta\left(\frac{49}{90}-\frac52\theta\right)
    +b^3\left(\frac32-\frac7{10}\theta-5\theta^2\right)\\
 &\qquad +b^4\left(3+23\theta+10\theta^2+8c\theta b\right)\\
 &\ge b^4\left(3+\frac{23}4 y+2cyb\right).
\end{align*}

To bound \(\beta_0+b\beta_1\), treat \(1\) and \(b\) as independent coordinates.
Let the symmetric matrix \(Q_y\) represent the quadratic \(q(b)\) on \((1,b)\tr\) and set
\[
 G_y=\mat{5c/8&-w\tr\\-w&Q_y},\qquad w=(\beta_0,\beta_1)\tr .
\]
The matrix is affine in \(y\) with negative off-diagonal entries.
At the endpoints, componentwise,
\[
 G_0\mat{15\\75\\16}>0
 \qquad\text{and}\qquad
 G_{7/9}\mat{3\\53\\6}>0 .
\]
Let \(G\) be either endpoint matrix and \(v\) the indicated positive vector.
For any real vector \(\xi\),
\[
 \xi\tr G\xi
 =\sum_i\frac{(Gv)_i}{v_i}\xi_i^2
   +\sum_{i<j}(-G_{ij})v_iv_j
      \left(\frac{\xi_i}{v_i}-\frac{\xi_j}{v_j}\right)^2 .
\]
For a nonzero vector the first sum is positive and the second nonnegative.
Convexity gives \(G_y>0\) throughout. Minimizing on \((t,1,b)\tr\) over \(t\) yields
\[
 q(b)>\frac{8}{5c}(\beta_0+b\beta_1)^2 .
\]
In particular \(n_{22}\ge q(b)>0\) and \((\beta_0+b\beta_1)^2<n_{11}n_{22}\).

For the higher powers, set \(\mu=1+4y/5\). The bounds \(b^2y<3\) and
\(0\le y\le7/9\) imply
\[
 (\mu+3yb/10)^2\le \mu^2+\frac{27}{100}y+\frac35 \mu yb
 \le 1+\frac52 y+\frac89 cyb .
\]
\Needspace{8\baselineskip}
The weighted Cauchy--Schwarz inequality now yields
\begin{align*}
 \frac{b^4g^2}{n_{11}}
 &\le b^4\left[\frac25+\frac94(\mu+3yb/10)^2\right]\\*
 &< b^4\left(3+\frac{23}4 y+2cyb\right)\le n_{22} .
\end{align*}
Since the two contributions have opposite signs,
\[
 |n_{12}|\le\max\{\beta_0+b\beta_1,b^2g\}<\sqrt{n_{11}n_{22}}.
\]
Thus \(S\tr N S>0\), and hence \(N>0\).
\end{proof}

\Needspace{10\baselineskip}
\paragraph*{Use of artificial intelligence.}
The author used OpenAI Codex to help develop and check parts of
the proofs and to revise the prose. The author takes full
responsibility for the content of this paper.

\paragraph*{Related work.}
The recent preprint \href{https://arxiv.org/abs/2612.38846}{arXiv:2612.38846}
by Lei Zhang, Bin Liu and Xiuting Li was first submitted on December~23, 2026.
Their main results largely coincide with our Theorems~\ref{thm:main}
and~\ref{thm:threshold}, and both papers use similar nonlinear virial weights.
We declare that the authors of both papers obtained these results
independently before submission.

\par\vfill
\noindent\begin{minipage}{\linewidth}
\small
\hypersetup{urlcolor=black}
School of Mathematical Sciences, Fudan University, Shanghai 200433, P.R. China\\[2pt]
\emph{Email}\enspace
\href{mailto:wangjunmath1996@163.com}{\texttt{wangjunmath1996@163.com}}
\end{minipage}
\end{document}